\PassOptionsToPackage{hyphens}{url}
\documentclass[12pt,letterpaper]{article}
\ifdefined\pdfminorversion\pdfminorversion=7\relax\fi
\usepackage[T1]{fontenc}
\usepackage[utf8]{inputenc}
\usepackage{textcomp,lmodern}
\usepackage[english]{babel}
\usepackage{amsmath,amssymb,amsthm,bm,stmaryrd}
\usepackage{microtype}
\UseMicrotypeSet[protrusion]{basicmath}
\usepackage[margin=1in]{geometry}
\usepackage{indentfirst,setspace,titlesec,needspace}
\usepackage{graphicx,caption,subcaption,float,placeins}
\usepackage{booktabs,array,enumitem,etoolbox}
\usepackage{algorithm,algpseudocode}
\usepackage{natbib,xcolor}
\usepackage[unicode,hypertexnames=false]{hyperref}
\usepackage{bookmark,xurl}
\titleformat{\section}{\normalfont\fontsize{14}{17.5}\selectfont\bfseries\raggedright}{\thesection}{.6em}{}
\titleformat{\subsection}{\normalfont\fontsize{13}{16}\selectfont\bfseries\raggedright}{\thesubsection}{.6em}{}
\AtBeginEnvironment{algorithmic}{\small\setstretch{1.08}\raggedright}
\BeforeBeginEnvironment{theorem}{\Needspace{7\baselineskip}}
\BeforeBeginEnvironment{corollary}{\Needspace{4\baselineskip}}
\BeforeBeginEnvironment{proposition}{\Needspace{4\baselineskip}}

\newtheorem{theorem}{Theorem}[section]
\newtheorem{corollary}{Corollary}[section]
\newtheorem{remark}{Remark}
\newtheorem{proposition}{Proposition}
\newtheorem{assumption}{Assumption}
\newtheorem{definition}{Definition}

\newcommand{\tucker}[1]{\llbracket #1 \rrbracket}
\newcommand{\F}{\mathrm{F}}
\newcommand{\rank}{\operatorname{rank}}
\newcommand{\col}{\operatorname{col}}
\newcommand{\Proj}{\mathcal{P}}

\newcommand{\simkey}[2]{\textcolor[HTML]{#1}{\rule{1.05em}{.7em}}\,#2}
\newcommand{\simline}[2]{\textcolor[HTML]{#1}{\raisebox{.25em}{\rule{1.4em}{1.1pt}}}\,#2}
\newcommand{\simlegend}[1]{{\footnotesize #1\par}\medskip}

\newcommand{\suppref}[1]{\textcolor{blue}{\ref*{#1}}}
\newcommand{\papertitle}{SORHA: Semi-parametric Multi-Order Random Hypernetworks with Attributes}
\hypersetup{
  pdftitle={\papertitle},
  pdfkeywords={Directed hypernetworks, Nodal attributes, Multi-order interactions, Semi-parametric estimation, Sieve approximation, Tucker decomposition},
  colorlinks=true,allcolors=blue,allbordercolors=blue,bookmarksnumbered=true,bookmarksdepth=2
}
\hypersetup{pdfauthor={Zhaoyu Xing, Yuefeng Han and Xiufan Yu}}
\title{\bfseries \papertitle}
\author{Zhaoyu~Xing\qquad Yuefeng~Han\qquad Xiufan~Yu\\[1em]
  \small Department of Applied and Computational Mathematics and Statistics\\
  \small University of Notre Dame}
\date{}

\begin{document}
\maketitle

\begin{abstract}
Higher-order interactions, a natural generalization of pairwise relationships, are prevalent in relational data. However, a unified statistical framework for modeling multiple weighted directed hypernetworks with nodal attributes is still lacking. Three features make this task non-trivial: nodal heterogeneity, the coexistence and dependence of hyperedges of different orders, and variation in the types of hyperedge weights. To address these challenges, we propose SORHA, a semi-parametric framework for multi-order random hypernetworks. We represent the hypernetworks by tensors of different orders, characterize the nodal heterogeneity via nodal attributes and sieve approximation, and capture the cross-order dependence by coupling the orders through shared loadings in low-rank Tucker decompositions. We develop sieve-projected gradient descent algorithms for single and joint estimation, and establish non-asymptotic error bounds for both. For a single hypernetwork, the statistical error is governed by the sieve dimension rather than the number of nodes. To quantify the benefit of coupling, we derive a minimax lower bound for single hypernetwork estimation and show that joint estimation attains a strictly faster rate. For Bernoulli, Poisson, and Beta hypernetworks, we design initialization procedures and obtain explicit error bounds. Simulation studies and an analysis of scoring partnerships in the National Hockey League corroborate the theory.

\end{abstract}


\doublespacing

\newpage

\section{Introduction}
\label{sec:intro}

\begin{figure}[h]
    \centering
    \includegraphics[width=0.94\linewidth]{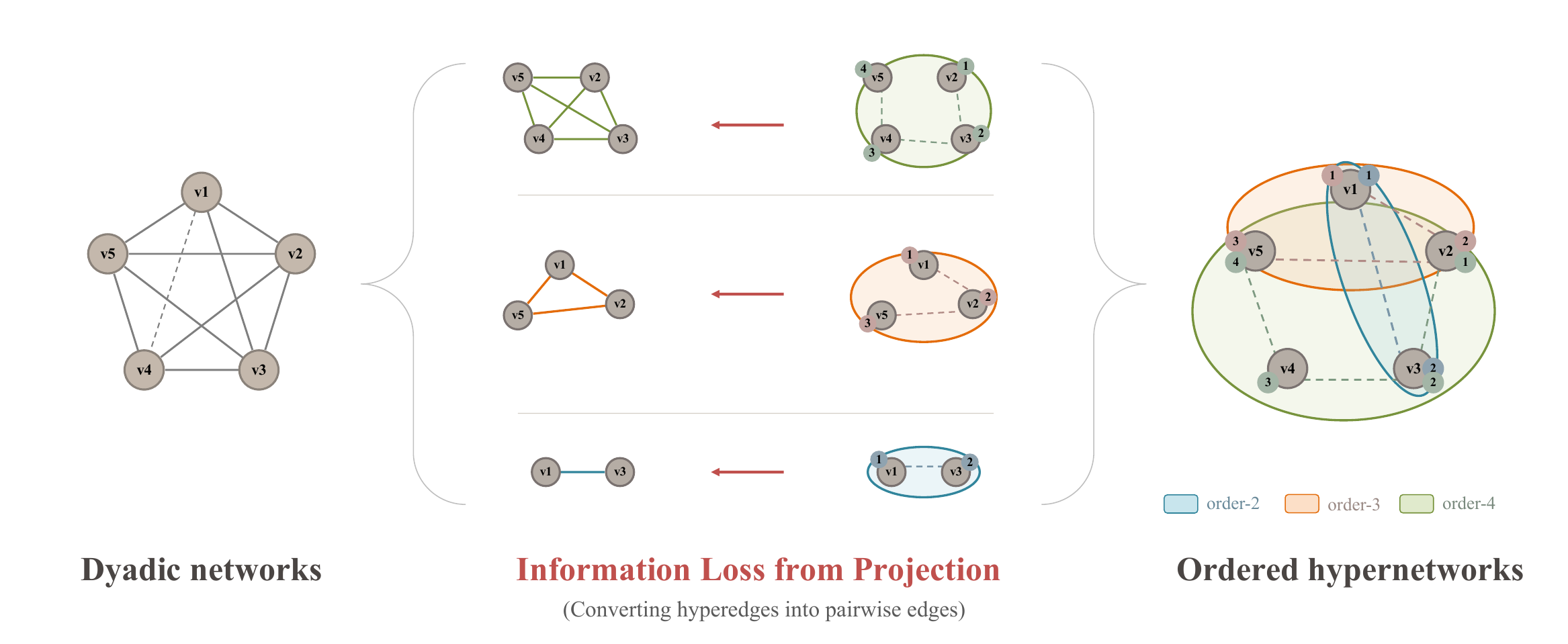}
    \caption{Projection of directed hypernetworks onto a dyadic network and the resulting loss of information. Right: hyperedges of orders 2, 3 and 4 on five nodes. Each shaded region is a hyperedge, and the small numbered circles give the positions of its nodes. Middle: each hyperedge is converted into pairwise edges among its nodes. Left: the dyadic network formed by the union of these edges.}
    \label{fig:hypernetwork_vs_dyadic}
\end{figure}

Many relational data sets record interactions among more than two units. A paper is written by a group of authors, an e-mail is sent from one account to several recipients, and a passenger travels from an origin to a destination through a connecting airport.
Such higher-order interactions carry two types of information that pairwise edges cannot represent. The first is the group: a joint interaction among three units is not the same as three pairwise interactions. The second is the role of each unit in the interaction, such as the sender and the recipients of a message, or the origin, the connection and the destination of a trip. A common practice is to project each interaction onto the pairs of units that it contains and to analyze the resulting dyadic network \citep{newman2001structure, JinJiashun2016AOAS}. As illustrated in Figure~\ref{fig:hypernetwork_vs_dyadic}, this projection discards both types of information.

To retain this information, we represent an interaction among $m$ units by a directed hyperedge, that is, an $m$-tuple of nodes $(i_1,\ldots,i_m)$ in which the position of a node records its role. The number of nodes $m$, also known as the cardinality of the hyperedge, is called its order. A hypernetwork of order $m$ is a collection of such hyperedges on a common set of nodes, possibly with weights, and a directed network is the special case $m=2$. All hyperedges in this paper are directed in this sense.

Statistical modeling of hypernetworks faces three challenges. The first is that hyperedges have different orders, so that the same nodes form several hypernetworks, one for each order. These hypernetworks are dependent and informative about each other, and should be modeled jointly. Many existing methods rely on pairwise adjacency matrices converted from the hyperedges, and suffer from the loss of information described above \citep{ghoshdastidar2017consistency, kumar2020hypergraph, zhou2006learning}. Others require all hyperedges to have the same order \citep{lee2020robust, ghoshdastidar2015provable, yuan2024community, luo2022tensor, lee2025statistical}, and cannot handle non-uniform hypernetworks commonly encountered in practice \citep{chodrow2023nonbacktracking, ghoshdastidar2017consistency, turnbull2024latent, zhen2023community, deng2023strong}. \citet{yuan2023high} jointly embed pairwise links and hyperlinks and achieve faster convergence than either link type alone, for binary and undirected hyperlinks without nodal attributes.

The second challenge is nodal heterogeneity. The nodes differ in how they take part in interactions, and these differences affect the hyperedges of all orders. Existing models describe the heterogeneity through degree parameters \citep{nandy2024degree} or latent positions \citep{turnbull2024latent, wu2026general, yu2025modeling, lyu2023latent}. While nodal attributes are widely used for this purpose in dyadic networks \citep{xing2026networknet, xing2025regularization, wang2024variable}, to our knowledge, their use in hypernetwork models remains unexplored, even in the single-order setting.

The third challenge is the type of the weights, which may be binary, count-valued, or continuous. Most existing methods are designed for binary hyperedges and for specific tasks such as link prediction and community detection \citep{yuan2023high, zhen2023community, yuan2022testing, ke2019community, dumitriu2026optimal}.

In summary, there is no statistical model for the joint distribution of weighted directed hypernetworks of multiple orders that accounts for the nodal heterogeneity and the dependence across orders, with non-asymptotic guarantees for its estimation.

In this paper, we propose \textbf{S}emi-parametric Multi-\textbf{O}rder \textbf{R}andom \textbf{H}ypernetworks with \textbf{A}ttributes (\textbf{SORHA}), a unified statistical framework that addresses the three challenges simultaneously. We represent the order-$m$ hypernetwork on $n$ nodes by an order-$m$ tensor with $n^m$ entries, whose entry indexed by $(i_1,\ldots,i_m)$ is the weight of the hyperedge $(i_1,\ldots,i_m)$. This keeps both the hyperedges and the positions of their nodes, and represents hypernetworks of multiple orders by tensors of different orders. Given the nodal attributes, the entries are independent, with distributions indexed by the entries of a latent tensor of low Tucker rank, whose mode-$k$ loading matrix describes the nodes in the $k$-th position of a hyperedge. Binary, count-valued, and continuous weights are thus covered by the same model.

SORHA rests on two ideas. First,
we capture nodal heterogeneity by modeling the loadings as unknown smooth functions of nodal attributes and estimate these functions by sieve approximation.
This reduces the number of unknown parameters in each loading matrix from the order of $n$ to the order of the sieve dimension $J$. Second, hypernetworks of different orders are coupled through shared loadings. The loading of the $k$-th position is common to all orders $m\ge k$, whereas each order has its own core tensor.
This coupling not only captures the dependence across orders but also enables information sharing among them.
In particular, for two orders $m_1<m_2$, the $n^{m_2}$ entries of the higher-order hypernetwork are informative about the loadings of the lower-order one. By exploiting the low-dimensional structure of the shared loadings, SORHA leverages these entries for accurate estimation of the loadings across orders. The first idea alone yields a new model and a new estimator for a single hypernetwork, and the combination of the two ideas constitutes the central innovation of SORHA.

SORHA builds on low-rank tensor estimation \citep{zhou2013tensor, xia2021statistically, han2022optimal, hu2022generalized,xu2025statistical, chen2024high,cui2026estimation} and on factor models for tensors \citep{chen2022factor, han2024tensor, chen2025distributed}, in particular on the estimation of covariate-dependent loadings by sieve projection \citep{fan2016projected, chen2024semi}. These earlier works are limited to a single tensor or to tensors of the same order. Even within this setting, the methods with covariates assume loadings that are linear in the covariates \citep{hu2022generalized} or factor models with additive noise \citep{fan2016projected, chen2024semi}. In contrast, SORHA accommodates unknown smooth loading functions together with binary, count-valued, and continuous weights, and it links tensors of different orders, which have different numbers of entries and different signal strengths, through attribute-dependent loadings.
Our theory quantifies the statistical gains from coupling information across orders.

\subsection{Our Contributions}
The main contributions of this paper are as follows.

First, we introduce SORHA for a single weighted directed hypernetwork with nodal attributes. The model is new in its own right, and it covers directed networks with attribute-dependent sender and receiver loadings as the special case $m=2$.
We develop a sieve-projected gradient descent algorithm with a tailored initialization procedure for nonlinear links.
We establish an error bound for the resulting estimator (Theorem~\ref{Thm1:LocalConvergence}), which
holds for every realization of the data and separates the effects of the sieve-restricted score, the sieve approximation and the initial value, the last of which decays geometrically.

Second, we couple hypernetworks of multiple orders through shared loadings and estimate them jointly, updating the shared loadings using gradients pooled across orders (Algorithm~\ref{Alg:JointPGD}). We establish a non-asymptotic error bound for joint estimation (Theorem~\ref{Thm3:Joint_m1_m2}).
We then quantify the statistical gain from coupling for two orders $m_1<m_2$ in the dense regime of Section~\ref{S3.3:Coupling}. We derive a minimax lower bound for all estimators based on the lower-order hypernetwork alone (Theorem~\ref{prop:NG:single-lower}), and show that the risk of the joint SORHA estimator is of strictly smaller order, for both the shared loading spaces and the lower-order latent tensor (Theorem~\ref{cor:NG:separation} and Corollary~\ref{cor:CouplingBenefit}). The gain comes entirely from the shared loadings, which are estimated with the accuracy of the higher-order hypernetwork.

Third, we demonstrate the versatility of SORHA by applying the general theory to Bernoulli, Poisson, and Beta hypernetworks, covering binary, count-valued, and bounded continuous weights. For each model, we develop a joint initialization procedure with a finite-sample error bound, and derive an explicit error bound for the joint estimator, proportional to the number of fitted parameters up to the sieve approximation error (Theorems~\ref{Thm:JointInitBinary}--\ref{Thm:JointFinalBeta}). Simulation studies and an analysis of scoring partnerships in the National Hockey League confirm the gains from the attributes and from the cross-order coupling.

\subsection{Notation and Organization}
\label{sec:notation}
The following notation is used throughout the paper.
We use $x$ or $X$ for scalars, bold letters for vectors and matrices, and $\mathcal{X}$ for tensors, and write $[N]=\{1,\ldots,N\}$. For any set $\mathcal{Q}$, we denote its maximum element by $|\mathcal{Q}|_{\mathrm{max}}$. For positive sequences, $a_n\lesssim b_n$ means $a_n=O(b_n)$,
and $a_n\asymp b_n$ means $a_n\lesssim b_n$ and
$b_n\lesssim a_n$.
For a matrix $\bm{Z}$, we denote its $i$-th row by $\bm{z}_{i\cdot}$. The singular values of $\mathbf{A} \in \mathbb{R}^{p_1 \times p_2}$ are $\sigma_1(\mathbf{A}) \geq \cdots \geq \sigma_{\min\{p_1,p_2\}}(\mathbf{A}) \geq 0$, and its spectral norm and Frobenius norm are $\|\mathbf{A}\| = \sigma_1(\mathbf{A})$ and $\|\mathbf{A}\|_\mathrm{F} = \sqrt{\sum_{i,j} A_{ij}^2}$, respectively.

For tensors $\mathcal{X},\mathcal{Y}\in
\mathbb{R}^{p_1\times\cdots\times p_m}$, let $\mathcal{X}_\omega$
denote the entry indexed by $\omega=(i_1,\ldots,i_m)$.
Define the inner product, Frobenius norm, and infinity norm by
$\langle\mathcal{X},\mathcal{Y}\rangle
=\sum_\omega\mathcal{X}_\omega\mathcal{Y}_\omega$,
$\|\mathcal{X}\|_{\mathrm{F}}
=\sqrt{\langle\mathcal{X},\mathcal{X}\rangle}$, and
$\|\mathcal{X}\|_\infty=\max_\omega|\mathcal{X}_\omega|$,
respectively. The mode-$k$ matricization
$\mathcal{M}_k(\mathcal{X})\in\mathbb{R}^{p_k\times p_{-k}}$
arranges the mode-$k$ fibers as columns, where
$p_{-k}=\prod_{j\neq k}p_j$. For
$\mathbf{U}\in\mathbb{R}^{q\times p_k}$, the mode-$k$ product
$\mathcal{X}\times_k\mathbf{U}$ is defined by
$\mathcal{M}_k(\mathcal{X}\times_k\mathbf{U})
=\mathbf{U}\mathcal{M}_k(\mathcal{X})$.
We refer to \citet{kolda2009tensor} for more details on tensor algebra. The Tucker rank of a tensor $\mathcal{X} \in \mathbb{R}^{p_1 \times \cdots \times p_m}$ is $(\rank\{\mathcal M_1(\mathcal X)\},\ldots,\rank\{\mathcal M_m(\mathcal X)\})$. When these ranks are $(r_1,\ldots,r_m)$, it admits the decomposition
$\mathcal{X} = \mathcal{S} \times_1 \mathbf{A}_1 \times_2 \cdots \times_m \mathbf{A}_m =: \llbracket \mathcal{S}; \mathbf{A}_1, \ldots, \mathbf{A}_m \rrbracket,$
where $\mathcal{S} \in \mathbb{R}^{r_1 \times \cdots \times r_m}$ is the core tensor and $\mathbf{A}_k \in \mathbb{R}^{p_k \times r_k}$ are the factor loading matrices.

The rest of the paper is organized as follows. Section~\ref{S2:ModelSettings} presents the model, the estimation algorithms and their initialization. Section~\ref{S3:ThroreticalResults} establishes the error bounds for single and joint estimation and quantifies the benefit of coupling. Section~\ref{S4:Initialization} applies the theory to Bernoulli, Poisson, and Beta hypernetworks. Section~\ref{S5:Simulation} reports simulation studies, Section~\ref{sec:nhl-forecast} analyzes scoring partnerships in the National Hockey League, and Section~\ref{S6:Conclusion&Discussion} concludes. Appendices~\ref{app:SamplingFamily}--\ref{app:nhl} contain the details of the regularity conditions in Assumption~\ref{as:SamplingFamily}, the initialization algorithms, additional simulation results, and the details of the data analysis.

\FloatBarrier
\section{Model and Estimation}
\label{S2:ModelSettings}
This section presents the SORHA model and its estimation. The central innovation of SORHA is the exploitation of two sources of information: nodal attributes and shared latent structure across hypernetwork orders.  We first introduce the model for a single hypernetwork that incorporates nodal attributes through smooth loading functions, and subsequently extend the framework to multiple hypernetworks by coupling their latent structures across orders. We then develop the sieve-projected gradient descent algorithms and their initialization.

\subsection{Model Settings} We observe directed weighted hypernetworks of potentially different orders on a common set $\mathcal{V}$ of $n$ nodes. Let $\mathcal{M}$ be the set of observed orders, with maximum $|\mathcal{M}|_{\mathrm{max}}$. For $m\in\mathcal{M}$, the order-$m$ hypernetwork is denoted by $\{\mathcal{V}, \mathcal{H}^{(m)},\mathcal{W}^{(m)}\}$, where $\mathcal{H}^{(m)}$ is the set of hyperedges and $\mathcal{W}^{(m)}$ is the set of their weights. Each hyperedge in $\mathcal{H}^{(m)}$ is directed, that is, an $m$-tuple of nodes $(i_1, i_2, \dots, i_m)$ in which the positions matter. The hypernetwork can be naturally represented by an order-$m$ tensor $\mathcal{Y}^{(m)} \in \mathbb{R}^{n^m}$ with entries
\begin{align*}
\mathcal{Y}^{(m)}_{i_1 i_2 \dots i_m} &=
\begin{cases}
w_{i_1 i_2 \dots i_m}, & (i_1, i_2, \dots, i_m) \in \mathcal H^{(m)}, \\
0, & (i_1, i_2, \dots, i_m) \notin \mathcal H^{(m)} \text{ or } i_1=i_2=\cdots=i_m,
\end{cases}
\end{align*}
where $w_{i_1 i_2 \dots i_m} \in \mathbb{R}$ is the weight of the hyperedge $(i_1, i_2, \dots, i_m)$. We also observe a nodal attribute matrix $\bm{Z}\in\mathbb{R}^{n\times p}$, whose $i$-th row $\bm{z}_{i\cdot}$ collects the $p$ attributes of node $i$.

\begin{figure}[!bp]
    \centering
    \includegraphics[width=0.91\linewidth]{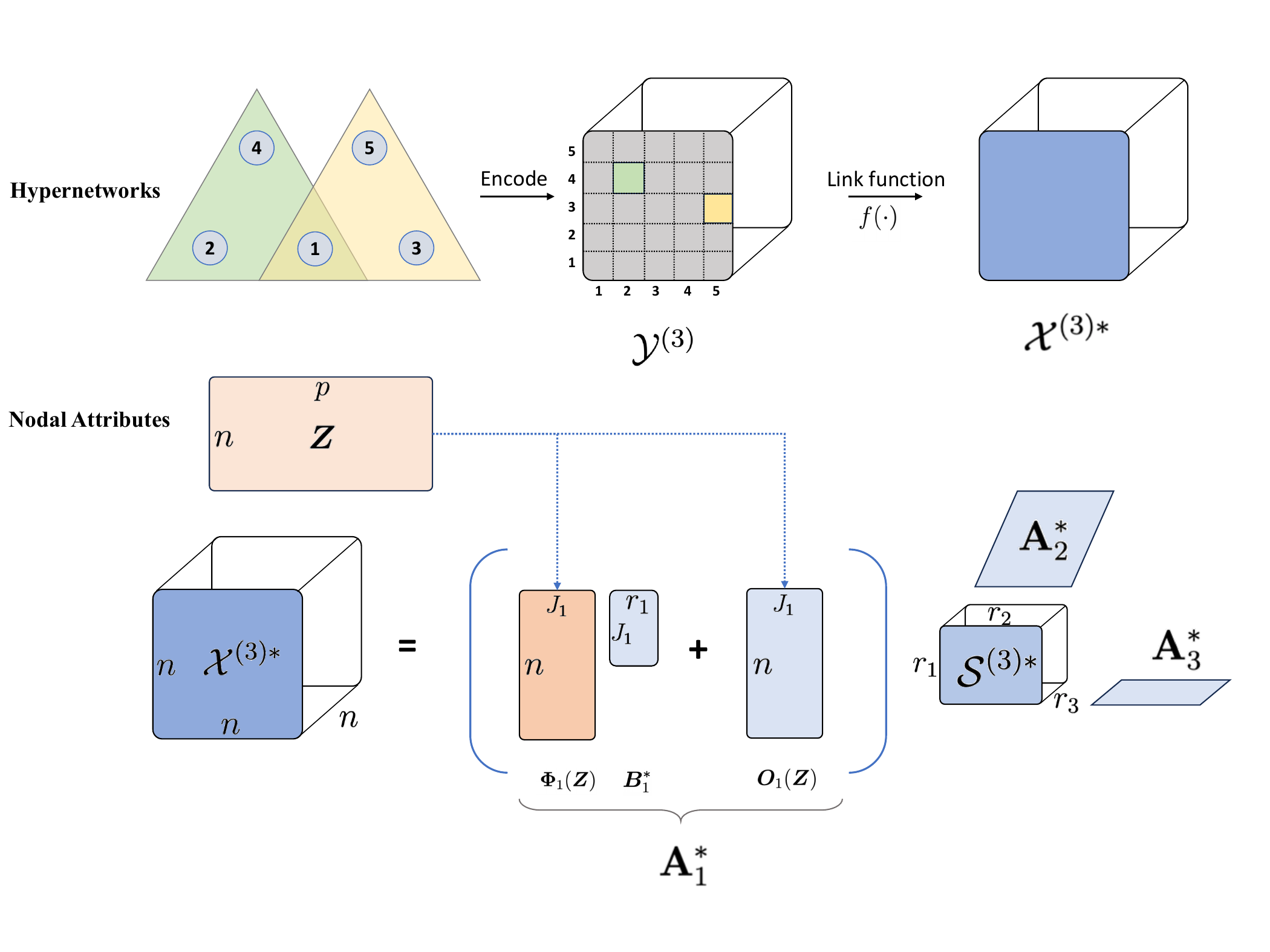}
    \caption{SORHA model with smooth attribute-based loadings and finite-sieve approximation.}
    \label{fig:ModelSetting}
\end{figure}

\noindent \textbf{Attribute-dependent latent structure.} We first consider a single hypernetwork of order $m$, as illustrated in Figure~\ref{fig:ModelSetting}.
One distinctive feature of SORHA is the incorporation of heterogeneous nodal attributes.
Conditional on the nodal attributes and latent parameters, observations on the index set $\Omega_m=[n]^m\setminus\{(i,\ldots,i):i\in[n]\}$ are independent, and $\mathcal{Y}^{(m)}_{\omega}$, $\omega\in\Omega_m$, follows a distribution indexed by the entry $\mathcal X^{(m)*}_{\omega}$ of a latent tensor $\mathcal X^{(m)*}\in\mathbb{R}^{n^m}$. We model the latent tensor using a Tucker structure
with smooth attribute-dependent loadings:
\begin{equation}\label{eq:FullModelSetting}
\mathcal X^{(m)*}
=\mathcal S^{(m)*}\times_1\mathbf A_1^*\cdots\times_m\mathbf A_m^*,
\qquad \mathbf A_k^*=\bm G_k(\bm Z),\qquad k\le|\mathcal{M}|_{\mathrm{max}},
\end{equation}
where $\mathbf A_k^*\in\mathbb R^{n\times r_k}$ is the mode-$k$ loading matrix, associated with the $k$-th position in a hyperedge, and $\mathcal S^{(m)*}\in\mathbb R^{r_1\times\cdots\times r_m}$ is the core tensor governing the interactions among the $m$ positions. The $(i,r)$-th entry of $\bm G_k(\bm Z)$ is $g_{k,r}(\bm z_{i\cdot})$ for an unknown smooth function $g_{k,r}$.
A key feature of~\eqref{eq:FullModelSetting} is that
the loadings of all nodes in a given position are governed
by a common collection of smooth functions, which allows information to be borrowed across nodes with similar attributes while accommodating distinct attribute effects across positions.

Even in the single-order setting, model~\eqref{eq:FullModelSetting} introduces a novel approach to modeling nodal heterogeneity for hypernetworks, and at the same time, extends
generalized low-rank tensor models by incorporating nodal
attributes directly into the latent factor structure.
Removing the functional restrictions on the loading matrices
recovers the generalized low-rank tensor estimation framework
of \citet{han2022optimal}. When $m=2$, the proposed model
specializes to a directed network model with attribute-dependent
sender and receiver loadings, as discussed in
Remark~\ref{rem:dyadic-case}. The model also
accommodates a broad class of weight distributions, including
the Bernoulli, Poisson, and Beta distributions considered in
Section~\ref{S4:Initialization}.

\noindent \textbf{Coupling across hypernetwork orders.} When hypernetworks of multiple orders are observed on the
same set of nodes, estimating each hypernetwork separately
leaves potentially valuable information about their common
latent structure unexploited. In particular, the latent
characteristics of a node associated with a given role may
persist across hyperedges of different orders, even though
the interactions among participating nodes may vary with
the order. Motivated by this observation, we couple the models
in~\eqref{eq:FullModelSetting} across orders by sharing
the mode-$k$ loading matrix $\mathbf{A}_k^*=\bm{G}_k(\bm{Z})$
among all hypernetworks with $m\geq k$, while allowing each order to have
its own core tensor $\mathcal{S}^{(m)*}$. This formulation
separates the nodal characteristics common across orders
from the interaction mechanisms specific to each order.

\begin{figure}[h]
    \centering
    \includegraphics[width=0.94\linewidth]{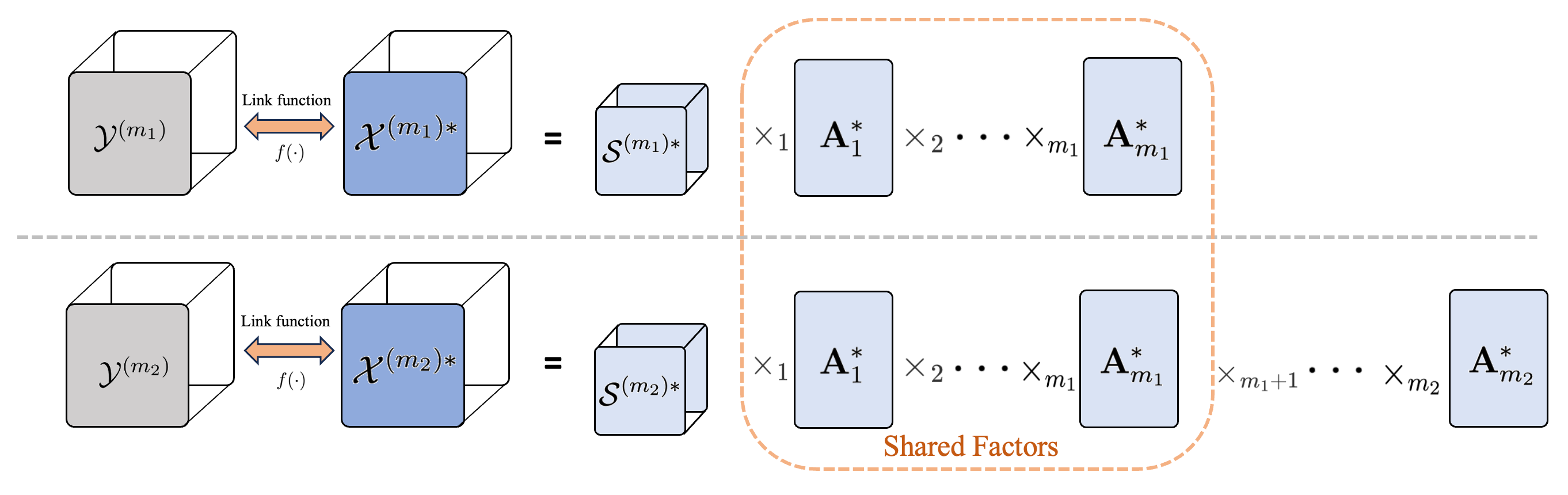}
    \caption{Structure of factor sharing and information pooling in SORHA.}
    \label{fig:SharedFactorPlot}
\end{figure}

Figure~\ref{fig:SharedFactorPlot} illustrates the coupling
for two hypernetworks of orders $m_1<m_2$. The two
hypernetworks share the loading matrices
$\mathbf{A}_1^*,\ldots,\mathbf{A}_{m_1}^*$, whereas the
additional loading matrices
$\mathbf{A}_{m_1+1}^*,\ldots,\mathbf{A}_{m_2}^*$
are specific to the higher-order hypernetwork. Consequently,
the $n^{m_2}-n$ observations from the higher-order
hypernetwork provide additional information for estimating
the shared loadings and, in turn, the lower-order latent
tensor. The statistical benefit of such coupling is
formalized in Corollary~\ref{cor:CouplingBenefit}, which
establishes that, under its stated conditions, the joint
estimator achieves a worst-case risk of strictly smaller order than
any estimator based solely on the order-$m_1$ hypernetwork.

\subsection{Estimation Procedures}
\label{S3:EstimationAlgo}
For each mode $k$, we choose a finite sieve basis $\{\phi_j^{(k)}\}_{j=1}^{J_k}$ and approximate the unknown $g_{k,r}(\bm z)$ by $\sum_{j=1}^{J_k}b_{k,r,j}^{*}\phi_j^{(k)}(\bm z)$ for $r\le r_k$. In matrix form,
\begin{equation}\label{eq:SieveApproximed_simused}
\mathbf A_k^*=\bm G_k(\bm Z)=\bm\Phi_k(\bm{Z})\bm B_k^{*}+\bm O_k(\bm{Z}),
\end{equation}
where $\bm\Phi_k=\bm\Phi_k(\bm Z)$ has entries $(\bm\Phi_k)_{ij}=\phi_j^{(k)}(\bm z_{i\cdot})$, $\bm B_k^{*}\in\mathbb R^{J_k\times r_k}$ collects the sieve coefficients, and $\bm O_k\in\mathbb R^{n\times r_k}$ is the approximation residual. Define
$
\mathbf P_k=\bm\Phi_k(\bm\Phi_k^\top\bm\Phi_k)^{-1}\bm\Phi_k^\top,
$
the projection matrix onto the column space of $\bm\Phi_k$, called the sieve space. We impose no requirement that $\bm O_k$ be orthogonal to the sieve space. Since $(\mathbf I-\mathbf P_k)\mathbf A_k^*=(\mathbf I-\mathbf P_k)\bm O_k$, the true tensor can lie outside the fitted tensor-product sieve space even though all loadings are functions of the observed attributes.

The fitted parameters are the order-specific cores and shared sieve coefficients,
\[
\{ \mathcal S^{(m)}:m\in\mathcal M\}
\cup\{ \bm B_k:k\le|\mathcal{M}|_{\mathrm{max}}\},
\qquad  \mathbf A_k=\bm\Phi_k  \bm B_k.
\]
Unlike the true parameters, they carry no star. The residuals $\bm O_k$ enter the error analysis and are not separate fitted blocks. Let $\mathcal L^{(m)}$ be a general differentiable loss for the order-$m$ hypernetwork, for example a negative log-likelihood; see Section~\ref{S4:Initialization}. We estimate the cores and the sieve coefficients from all orders jointly by solving the coupled problem
\begin{equation}\label{eq:JointObjective}
\min_{\{\mathcal S^{(m)}\},\,\{\bm B_k\}}\ \sum_{m\in\mathcal M}\mathcal L^{(m)}\bigl(\tucker{\mathcal S^{(m)};\mathbf A_1,\ldots,\mathbf A_m}\bigr)
+\frac{a}{4}\sum_{k\le|\mathcal{M}|_{\mathrm{max}}}\bigl\|\mathbf A_k^\top\mathbf A_k-b^2\mathbf I_{r_k}\bigr\|_\F^2,
\end{equation}
where $a,b>0$ are tuning parameters. The second term is a balancing penalty, which fixes the relative scale of the cores and the loadings. The losses are coupled only through the shared coefficients, since $\bm B_k$ enters $\mathcal L^{(m)}$ for every $m\ge k$.

Problem~\eqref{eq:JointObjective} is nonconvex, and we solve it by sieve-projected gradient descent. Algorithm~\ref{alg:SievePGD1dim} gives the procedure for a single order, $\mathcal M=\{m\}$, with the superscript $(m)$ suppressed. Each iteration has three steps, with all gradients evaluated at the current iterate. First, each loading $\mathbf A_k$ takes a gradient step on the penalized loss. Second, the result is projected onto the sieve space by $\mathbf P_k$, so that the fitted loadings remain functions of the attributes. Third, the core takes a gradient step. After $T$ iterations, the sieve coefficients are recovered from $\mathbf A_k^{(T)}$ by least squares. Since the iterates stay in the sieve space, the first two steps amount to a gradient step on the sieve coefficients $\bm B_k$, preconditioned by $(\bm\Phi_k^\top\bm\Phi_k)^{-1}$. Each iteration thus updates $J_kr_k$ coefficients in mode $k$ instead of $nr_k$ loading entries.

\begin{algorithm}[htbp]
\caption{Sieve-projected Gradient Descent for a Single Hypernetwork}
\label{alg:SievePGD1dim}
\begin{algorithmic}[1]
\Require Initialization $\left(\mathcal{S}^{(0)}, \{\mathbf{A}_k^{(0)}\}_{k=1}^m\right)$, $\mathcal Y^{(m)}$, $\bm{Z}$,  $\{\bm{\Phi}_k\}_{k=1}^m$,  $(r_1,\cdots,r_m)$,  $a, b $,  $\eta$, $T$.
\For{all $t = 0$ to $T - 1$}
    \For{all $k = 1, 2,\cdots,m$}
        \State $\tilde{\mathbf{A}}_k^{(t+1)} = \mathbf{A}_k^{(t)} - \eta \left( \nabla_{\mathbf{A}_k} \mathcal{L}(\mathcal{S}^{(t)}, \{\mathbf{A}_{j}^{(t)}\}_{j=1}^m) + a \mathbf{A}_k^{(t)} (\mathbf{A}_k^{(t)\top} \mathbf{A}_k^{(t)} - b^2 \mathbf{I}) \right)$
        \State $\mathbf{A}_k^{(t+1)} =  \mathbf{P}_{k}\tilde{\mathbf{A}}_k^{(t+1)}$
    \EndFor
    \State $\mathcal{S}^{(t+1)} = \mathcal{S}^{(t)} - \eta \nabla_{\mathcal{S}} \mathcal{L}(\mathcal{S}^{(t)}, \{\mathbf{A}_{j}^{(t)}\}_{j=1}^m )$
\EndFor
\State Calculate $\mathcal{X}^{(T)} = \mathcal{S}^{(T)} \times_1 \mathbf{A}_1^{(T)} \cdots \times_m \mathbf{A}_m^{(T)}$
\State $\widehat{\bm B}_k=(\bm\Phi_k^\top\bm\Phi_k)^{-1}\bm\Phi_k^\top\mathbf A_k^{(T)}$ for $k\in[m]$.
\State \textbf{Return} $\mathcal X^{(T)}$, $\mathcal S^{(T)}$, $\{\mathbf A_k^{(T)},\widehat{\bm B}_k\}_{k=1}^m$.
\end{algorithmic}
\end{algorithm}

Algorithm~\ref{Alg:JointPGD} is our main algorithm. It applies sieve-projected gradient descent to the coupled problem~\eqref{eq:JointObjective} with two orders $\mathcal M=\{m_1,m_2\}$, $2\le m_1<m_2$. As in Algorithm~\ref{alg:SievePGD1dim}, all gradients are evaluated at the current iterate. The projection and core steps are unchanged, with each core updated by its own loss and step size $\eta_{S,m}$. The coupling enters only through the loading step, which uses the pooled gradient $\mathbf G_k^{(t)}$, the sum of the gradients of all losses involving $\mathbf A_k$. Hence the shared loadings $\mathbf A_1,\ldots,\mathbf A_{m_1}$ are updated by both hypernetworks, while $\mathbf A_{m_1+1},\ldots,\mathbf A_{m_2}$ are updated by the order-$m_2$ hypernetwork alone. This is how the higher-order hypernetwork assists the lower-order one. The same algorithm applies to more than two orders, with the pooled gradient taken over all observed orders $m\ge k$.

\begin{algorithm}[htbp]
\caption{Sieve-projected Gradient Descent for Multiple Hypernetworks}
\label{Alg:JointPGD}
\begin{algorithmic}[1]
\Require Initialization $\left(\{\mathcal S^{(m,0)}\}_{m\in\mathcal M},\{\mathbf A_k^{(0)}\}_{k=1}^{m_2}\right)$, $\{\mathcal Y^{(m)}\}_{m\in\mathcal M}$, $\bm Z$, $\{\bm\Phi_k\}_{k=1}^{m_2}$, $(r_1,\cdots,r_{m_2})$, $a, b$, $\eta_A$, $\{\eta_{S,m}\}_{m\in\mathcal M}$, $T$.
\For{all $t=0$ to $T-1$}
    \For{all $k=1,2,\cdots,m_2$}
        \State $\mathbf G_k^{(t)}=\sum_{m\in\mathcal M:m\ge k}\nabla_{\mathbf A_k}\mathcal L^{(m)}(\mathcal S^{(m,t)},\{\mathbf A_j^{(t)}\}_{j=1}^m)$
        \State $\tilde{\mathbf A}_k^{(t+1)}=\mathbf A_k^{(t)}-\eta_A\left(\mathbf G_k^{(t)}+a\mathbf A_k^{(t)}(\mathbf A_k^{(t)\top}\mathbf A_k^{(t)}-b^2\mathbf I)\right)$
        \State $\mathbf A_k^{(t+1)}= \mathbf P_k\tilde{\mathbf A}_k^{(t+1)}$
    \EndFor
    \For{all $m\in\mathcal M$}
        \State $\mathcal S^{(m,t+1)}=\mathcal S^{(m,t)}-\eta_{S,m}\nabla_{\mathcal S^{(m)}}\mathcal L^{(m)}(\mathcal S^{(m,t)},\{\mathbf A_j^{(t)}\}_{j=1}^m)$
    \EndFor
\EndFor
\State Calculate $\mathcal X^{(m,T)}=\mathcal S^{(m,T)}\times_1\mathbf A_1^{(T)}\cdots\times_m\mathbf A_m^{(T)}$ for $m\in\mathcal M$.
\State $\widehat{\bm B}_k=(\bm\Phi_k^\top\bm\Phi_k)^{-1}\bm\Phi_k^\top\mathbf A_k^{(T)}$ for $k\in[m_2]$.
\State \textbf{Return} $\{\mathcal X^{(m,T)},\mathcal S^{(m,T)}\}_{m\in\mathcal M}$ and $\{\mathbf A_k^{(T)},\widehat{\bm B}_k\}_{k=1}^{m_2}$.
\end{algorithmic}
\end{algorithm}

\subsection{Initialization and Implementation}
\label{sec:init-implementation}
Both algorithms need an initial value close to the truth. This requires care, because the mean of $\mathcal Y^{(m)}$ is a nonlinear function of the low-rank tensor $\mathcal X^{(m)*}$, so that spectral methods cannot be applied to $\mathcal Y^{(m)}$ directly. We construct the initial value in four steps. (i) The observations are transformed into bounded pseudo-observations with mean $h_m(\mathcal X^{(m)*}_\omega)$, $\omega\in\Omega_m$, for a known increasing function $h_m$. (ii) The resulting tensor is projected onto the sieve space, which confines the noise to a space of dimension $\prod_{k\le m}J_k$. (iii) The function $h_m^{-1}$ is applied entrywise after truncation, and the result is projected again. (iv) The loadings and the cores are extracted by the higher-order singular value decomposition (HOSVD) for a single hypernetwork, and by a joint version (JointHOSVD) for two orders, which computes the shared loadings from the concatenated unfoldings of both tensors. Section~\ref{S4:Initialization} gives $h_m$ and the error bounds of the initial values for Bernoulli, Poisson, and Beta hypernetworks, and Appendices~\ref{Ssec1:SHI} and~\ref{Ssec2:JHI} give the algorithms, whose outputs initialize Algorithms~\ref{alg:SievePGD1dim} and~\ref{Alg:JointPGD}.

For both algorithms, $\mathcal X^{(m,t)}=\tucker{\mathcal S^{(m,t)};\mathbf A_1^{(t)},\ldots,\mathbf A_m^{(t)}}$ denotes the fitted order-$m$ tensor after $t$ iterations. The tuning parameters $(a,b)$ and the step sizes are specified in Theorems~\ref{Thm1:LocalConvergence} and~\ref{Thm3:Joint_m1_m2}. The ranks and the sieve bases are taken as given in the theory. In the application of Section~\ref{sec:nhl-forecast}, we select the sieve basis and the tuning parameters by out-of-sample prediction.

\FloatBarrier
\section{Theoretical Properties}
\label{S3:ThroreticalResults}
In this section, we establish the theoretical properties of SORHA. We first give non-asymptotic error bounds for the single hypernetwork and joint estimators. These bounds hold for each data realization and separate the effects of the sieve-restricted score, the sieve approximation and the initial value. We then quantify the benefit of coupling.

We first state the assumptions for the estimators in Algorithms~\ref{alg:SievePGD1dim} and~\ref{Alg:JointPGD}. The first two concern the sieve.

\begin{assumption}[Identification for Sieve and Normalization] \label{as:SieveIdentify}
Conditional on the nodal attributes, the sieve spaces are fixed, $r_k\le J_k\le n$, and
\[
\bm\Phi_k^\top\bm\Phi_k/n=\mathbf I_{J_k},\qquad
\mathbf A_k^{*\top}\mathbf A_k^*/n=\mathbf I_{r_k}.
\]
\end{assumption}

The two identities in Assumption~\ref{as:SieveIdentify} are normalizations for identification, since the sieve basis and the loadings are determined only up to nonsingular linear transformations.

\begin{assumption}[Finite-sieve Approximation]
    \label{as:Smoothsieve}
There are constants $C_{\mathrm{bias}}<\infty$ and $\tau\ge2$ such that
\begin{equation}\label{eq:red:loading-approximation}
\max_{i\le n}|(\bm O_k)_{ir}|^2
=\max_{i\le n}\left|g_{k,r}(\bm z_{i\cdot})-
\sum_{j=1}^{J_k}b_{k,r,j}^{*}\phi_j^{(k)}(\bm z_{i\cdot})\right|^2
\le C_{\mathrm{bias}}^2J_k^{-\tau},\qquad r\le r_k.
\end{equation}
\end{assumption}
Assumption~\ref{as:Smoothsieve} controls the sieve approximation error at the observed nodal attributes. A sufficient condition is that the loading functions belong to a H\"older class or a Sobolev ball of sufficiently high smoothness.

The iterates of Algorithms~\ref{alg:SievePGD1dim} and~\ref{Alg:JointPGD} lie in the tensor-product sieve space. The reference point of our analysis is therefore the projection of $\mathcal X^{(m)*}$ onto this space, that is, the finite-sieve projected tensor
\begin{equation}\label{eq:red:sieve-target}
\mathcal X_J^{(m)*}
:=\Proj(\mathcal X^{(m)*})
=\mathcal X^{(m)*}\times_1\mathbf P_1\cdots\times_m\mathbf P_m.
\end{equation}
For the convergence results, we require $C_{\mathrm{bias}}^2r_kJ_k^{-\tau}\le1/2$ in every mode, so that the projection preserves the loading ranks. Define the largest and smallest nonzero singular values across all unfoldings of $\mathcal X_J^{(m)*}$ by
\begin{align*}
\bar\lambda_m
&:=\max_{k\le m}
\sigma_1\{\mathcal M_k(\mathcal X_J^{(m)*})\},  ~~~~~~
\underline\lambda_m:=\min_{k\le m}
\sigma_{r_k}\{\mathcal M_k(\mathcal X_J^{(m)*})\},
\end{align*}
and let $\kappa_m:=\bar\lambda_m/\underline\lambda_m.$ Similarly, define the quantities $\bar\lambda_m^*:=\allowbreak\max_{k\le m}\|\mathcal M_k(\mathcal X^{(m)*})\|$, $\underline\lambda_m^*:=\allowbreak\min_{k\le m}\sigma_{r_k}\{\mathcal M_k(\mathcal X^{(m)*})\}$ and $\kappa_m^*:=\bar\lambda_m^*/\underline\lambda_m^*$ for the true tensor $\mathcal X^{(m)*}$.

The last assumption concerns the curvature of the loss around $\mathcal X_J^{(m)*}$.

\begin{definition}[Restricted Correlated Gradient]
A differentiable function $f$ satisfies the $\mathrm{RCG}(\alpha,\beta,\mathcal C)$ condition relative to $x^*\in\mathcal C$ with parameters $\alpha,\beta>0$ and domain $\mathcal C$  if for any $x\in\mathcal C$,
\[
\langle\nabla f(x)-\nabla f(x^*),x-x^*\rangle
\ge\alpha\|x-x^*\|_2^2+\beta\|\nabla f(x)-\nabla f(x^*)\|_2^2.
\]
\end{definition}

\begin{assumption}[RCG Condition]\label{RCG}
For each observed order $m$, the loss $\mathcal L^{(m)}$ satisfies the
$\mathrm{RCG}(\alpha_m,\beta_m,\mathcal C_m)$ condition relative to
$\mathcal X_J^{(m)*}=\Proj(\mathcal X^{(m)*})\in\mathcal C_m$.
\end{assumption}

Assumption~\ref{RCG} imposes a curvature requirement only on the restricted domains $\mathcal C_m$, and is verified for three specific types of hypernetworks introduced in Section~\ref{S4:Initialization}. If the true tensor $\mathcal X^{(m)*}$ remains a fixed positive distance inside the domain $\mathcal C_m$, then the projected reference tensors $\mathcal X_J^{(m)*}$ belong to these domains when the sieve dimensions $J_k$ are sufficiently large. More details are given in Propositions~\ref{Prop:logisticRCGLipz}--\ref{Prop:BetaRCGLipz} in Appendix~\ref{Ssec1:SHI}.

We now state the error bounds, first for a single hypernetwork and then for joint estimation. Let $\nabla\mathcal L^{(m)}$ denote the entrywise gradient of the loss $\mathcal L^{(m)}$. With $\Proj$ and $\mathcal X_J^{(m)*}$ as in~\eqref{eq:red:sieve-target}, define the sieve-restricted score as
\[
\xi_{m,P}:=\sup_{\substack{\|\mathcal T\|_\F\le1,\;\Proj(\mathcal T)=\mathcal T\\ \rank\{\mathcal M_k(\mathcal T)\}\le r_k,\;k\le m}}
\big|\langle\nabla \mathcal L^{(m)}(\mathcal X_J^{(m)*}),\mathcal T\rangle\big|,
\]
where the supremum is taken over tensors $\mathcal T\in\mathbb R^{n^m}$.

Both algorithms start from a balanced initial value in the sieve space,
\begin{equation}\label{eq:BalancedInit}
\mathbf P_k\mathbf A_k^{(0)}=\mathbf A_k^{(0)},\qquad
\mathbf A_k^{(0)\top}\mathbf A_k^{(0)}=b^2\mathbf I_{r_k},
\end{equation}
which is guaranteed by the initialization algorithms in Appendices~\ref{Ssec1:SHI} and~\ref{Ssec2:JHI}. The theorem below gives the error bound for the single hypernetwork estimator in Algorithm~\ref{alg:SievePGD1dim}.

\begin{theorem}[Error Bound for Single SORHA Estimation]
\label{Thm1:LocalConvergence}
Suppose Assumptions~\ref{as:SieveIdentify}--\ref{RCG} hold for an
order-$m$ hypernetwork and $C_{\mathrm{bias}}^2r_kJ_k^{-\tau}\le1/2$ for
$k\le m$. Assume that $\mathcal X^{(m,t)}\in\mathcal C_m$ for every $t\ge0$. Take $b=\bar\lambda_m^{1/(m+1)}$,
$a=4\alpha_m b^{2m-2}/(m\kappa_m^2)$ and $\eta=\eta_0\beta_m b^{-2m}$,
with $0<\eta_0\le c_\eta$. Suppose
$\bar\lambda_m^2\ge C_0\kappa_m^6\xi_{m,P}^2/(\alpha_m^3\beta_m)$,
the initialization satisfies~\eqref{eq:BalancedInit}, and
$\|\mathcal X^{(m,0)}-\mathcal X_J^{(m)*}\|_\F^2
\le c_{init}\alpha_m\beta_m\bar\lambda_m^2/\kappa_m^4$, where $c_{init},c_\eta,C_0>0$ are constants, and $\rho_m=(2^{m+1}+8m\cdot12^m)^{-1}$.
Then, for every $t\ge0$,
\begin{align*}
\|\mathcal X^{(m,t)}-\mathcal X^{(m)*}\|_\F^2
\le{}& C \Bigg[ \frac{\kappa_m^4}{\alpha_m^2}\xi_{m,P}^2
+\bar\lambda_m^2\sum_{k\le m}r_kJ_k^{-\tau}
+\kappa_m^2 q_m^t
\|\mathcal X^{(m,0)}-\mathcal X_J^{(m)*}\|_\F^2\Bigg],
\end{align*}
where $C>0$ is a constant, and $q_m=1- 2\rho_m\alpha_m\beta_m\eta_0/\kappa_m^2\in(0,1)$.
\end{theorem}

Theorem~\ref{Thm1:LocalConvergence} separates three sources of error. The first term is governed by the sieve-restricted score $\xi_{m,P}$ at the projected tensor and is not reduced by further iterations. The second term is the approximation error of the finite sieve space. The last term comes from the initial value and decays geometrically in $t$.
The gain from the attributes is in the first term. Since the supremum in $\xi_{m,P}$ is restricted to the sieve space, this term is of the order of the number of fitted parameters, $\prod_{k\le m}r_k+\sum_{k\le m}J_kr_k$, for the three models of Section~\ref{S4:Initialization}, with $J_k$ in place of the number of nodes $n$. The corresponding single hypernetwork initializers and error bounds are given in Appendix~\ref{Ssec1:SHI}.

\begin{remark}[Dyadic Case]
\label{rem:dyadic-case}
When $m=2$, the observed tensor reduces to an adjacency matrix $\mathbf Y$ for a directed dyadic network with $r_1=r_2$. Then the latent parameter matrix and its sieve projection become $\mathbf X^*=\mathbf A_1^*\mathbf S^*\mathbf A_2^{*\top}$ and $\mathbf X_J^*=\mathbf P_1\mathbf X^*\mathbf P_2$, where $\mathbf A_1^*$ and $\mathbf A_2^*$ describe attribute-dependent sender and receiver loadings, respectively. Under the conditions of Theorem~\ref{Thm1:LocalConvergence} with $m=2$,
\begin{align*}
\|\mathbf X^{(t)}-\mathbf X^*\|_\F^2
\le{}& C\Bigg[\frac{\kappa_2^4}{\alpha_2^2}\xi_{2,P}^2
+\bar\lambda_2^2r_1\bigl(J_1^{-\tau}+J_2^{-\tau}\bigr) +\kappa_2^2q_2^t
\|\mathbf X^{(0)}-\mathbf X_J^*\|_\F^2\Bigg],
\end{align*}
where $C>0$ is a constant, and $q_2=1-2\rho_2\alpha_2\beta_2\eta_0/\kappa_2^2\in(0,1)$.
\end{remark}

We now turn to the joint estimator in Algorithm~\ref{Alg:JointPGD}. For ease of presentation, we consider a representative case with two orders $\mathcal M=\{m_1,m_2\}$ and $2\le m_1<m_2$. Let $\kappa_{joint}=\max_{m\in\mathcal M}\bar\lambda_m/\underline\lambda_m$, $\alpha_{joint}=\min_m\alpha_m$, and $\beta_{joint}=\min_m\beta_m$. Because the loadings are shared, the two orders enter the analysis through pooled quantities. Define the pooled counterpart of the sieve-restricted score by $\Xi_P^2=\sum_{m\in\mathcal M}(\xi_{m,P})^2,$ and write the joint initialization error as $\mathcal E_{init}=\sum_{m\in\mathcal M} \|\mathcal X^{(m,0)}-\Proj(\mathcal X^{(m)*})\|_\F^2$. The theorem below gives the error bound for the joint estimator.

\begin{theorem}[Error Bound for Joint SORHA Estimation]
\label{Thm3:Joint_m1_m2}
Suppose Assumptions~\ref{as:SieveIdentify}--\ref{RCG} hold for two
hypernetworks with orders $2\le m_1<m_2$,
$\bar\lambda_{m_2}\ge\bar\lambda_{m_1}$, and
$C_{\mathrm{bias}}^2r_kJ_k^{-\tau}\le1/2$ for $k\le m_2$. Assume that $\mathcal X^{(m,t)}\in\mathcal C_m$ for every $m\in\mathcal M$ and $t\ge0$.
For any $b>0$, in Algorithm~\ref{Alg:JointPGD}, take
$a=4b^{-4}\sum_{m\in\mathcal M}\alpha_m\underline\lambda_m^2/m$, $\eta_A=\eta_0\beta_{joint}b^2/\bar\lambda_{m_2}^2$, and $\eta_{S,m}=\eta_0\beta_{joint}b^{-2m}$ for $m\in\mathcal M$, with $0<\eta_0\le c_\eta$.
Suppose $\bar\lambda_{m_2}^2\ge C_0\kappa_{joint}^6\Xi_P^2/(\alpha_{joint}^3\beta_{joint})$, the initialization satisfies~\eqref{eq:BalancedInit}, and $\mathcal E_{init}\le c_{init}\alpha_{joint}\beta_{joint}\bar\lambda_{m_2}^2/\kappa_{joint}^4$, where $c_\eta,c_{init},C_0>0$ are constants, and $\rho_{joint}=\{256m_2(m_2+1)^2\,9^{m_2}\}^{-1}$.
Then, for every $t\ge0$ and $m\in\mathcal M$,
\begin{align*}
\|\mathcal X^{(m,t)}-\mathcal X^{(m)*}\|_\F^2
\le{}& C \Bigg[ \frac{\kappa_{joint}^4}{\alpha_{joint}^2}\Xi_P^2
+\bar\lambda_m^2\sum_{k\le m}r_kJ_k^{-\tau}
+\kappa_{joint}^2 q_{joint}^t \mathcal E_{init}\Bigg],
\end{align*}
where $C>0$ is a constant, and $q_{joint}=1-2\rho_{joint}\alpha_{joint}\beta_{joint}\eta_0/\kappa_{joint}^2\in(0,1)$.
\end{theorem}

Theorem~\ref{Thm3:Joint_m1_m2} has the same three-part structure as Theorem~\ref{Thm1:LocalConvergence}, with the pooled score $\Xi_P$ in place of $\xi_{m,P}$. An important difference lies in the conditions. The theorem assumes $\bar\lambda_{m_2}\ge\bar\lambda_{m_1}$, which holds for all large $n$ when $\bar\lambda_m\asymp n^{m/2}$, as in the dense regime~\eqref{eq:ParameterSpace} below. The signal and initialization conditions are then stated in terms of $\bar\lambda_{m_2}$, and no lower bound on $\bar\lambda_{m_1}$ is required. Hence the lower-order hypernetwork need not satisfy the signal condition of Theorem~\ref{Thm1:LocalConvergence} on its own.
The joint initializers are introduced in Section~\ref{S4:Initialization} and detailed in Appendix~\ref{Ssec2:JHI}, and we show that their outputs satisfy the balancing condition~\eqref{eq:BalancedInit} and the initialization requirements of Theorem~\ref{Thm3:Joint_m1_m2}.

The shared loading spaces carry the coupling between the two orders. For each shared mode $k\le m_1$, define the true orthogonal projector by $\bm\Pi_k^*:=\mathbf A_k^*(\mathbf A_k^{*\top}\mathbf A_k^*)^{-1}\mathbf A_k^{*\top}$, and let $\widehat{\bm\Pi}_k^{(t)}=\mathbf A_k^{(t)}(\mathbf A_k^{(t)\top}\mathbf A_k^{(t)})^{-1}\mathbf A_k^{(t)\top}$. The following corollary bounds the recovery error of the shared loading spaces once the last term in Theorem~\ref{Thm3:Joint_m1_m2} is dominated by the first.

\begin{corollary}[Recovery of Shared Loading Spaces]
\label{Thm5:AdvantageOfJoint}
Under the conditions of Theorem~\ref{Thm3:Joint_m1_m2}, for every
\[
T\ge\frac{\kappa_{joint}^2}{2\rho_{joint}\alpha_{joint}\beta_{joint}\eta_0}
\log\frac{\alpha_{joint}^2\mathcal E_{init}}{\kappa_{joint}^2\Xi_P^2},
\]
the joint SORHA estimator satisfies
\begin{equation*}
\sum_{k\le m_1}\|\widehat{\bm\Pi}_k^{(T)}-\bm\Pi_k^*\|_\F^2
\le2C_{\mathrm{bias}}^2\sum_{k\le m_1}r_kJ_k^{-\tau}
+C\frac{\kappa_{joint}^4}{\alpha_{joint}^2\bar\lambda_{m_2}^2}
\Xi_P^2,
\end{equation*}
where $C>0$ is a constant.
\end{corollary}
The first term is the explicit approximation loss for the true loading spaces. The second term is the score term of Theorem~\ref{Thm3:Joint_m1_m2} divided by $\bar\lambda_{m_2}^2$. Thus the recovery of the shared loading spaces is governed by the signal strength of the higher-order hypernetwork. This is the first benefit of coupling. Theorem~\ref{prop:NG:single-lower} below shows that no estimator based on the lower-order hypernetwork alone can attain this accuracy.

\leavevmode\phantomsection\label{S3.3:Coupling}
A natural question is how much is gained by coupling the two orders. To answer it, we consider the lower-order tensor $\mathcal X^{(m_1)*}$ and the shared loading spaces. They can be estimated from $\mathcal Y^{(m_1)}$ alone, or from $\mathcal Y^{(m_1)}$ and $\mathcal Y^{(m_2)}$ jointly. Theorem~\ref{prop:NG:single-lower} gives a minimax lower bound for all estimators of the first kind. Theorem~\ref{cor:NG:separation} bounds the risk of the joint SORHA estimator, and Corollary~\ref{cor:CouplingBenefit} shows that this risk is negligible relative to the lower bound.

In the rest of this section, the orders and the ranks are fixed, and we condition on $\bm Z$, with the sieve spaces fixed. Let $J=\min_{k\le m_2}J_k$, and let $\{p_x:x\in\mathbb R\}$ be a family of distributions. Recall from Section~\ref{S2:ModelSettings} that $\Omega_m=[n]^m\setminus\{(i,\ldots,i):i\in[n]\}$. For $m\in\mathcal M$, the observations $\mathcal{Y}_\omega^{(m)}$, $\omega\in\Omega_m$, are independent within and across orders, with $\mathcal{Y}_\omega^{(m)}\sim p_{\mathcal X_\omega^{(m)*}}$. The unknown parameter is $\theta=(\mathcal S^{(m_1)*},\mathcal S^{(m_2)*},\bm G_1,\ldots,\bm G_{m_2})$, which determines $\mathcal X^{(m)*}$ and $\bm\Pi_k^*$ through model~\eqref{eq:FullModelSetting}. The probability $\mathbb P$ and the expectation $\mathbb E$ are taken under $\theta$. We consider the parameter space
\begin{equation}\label{eq:ParameterSpace}
\begin{aligned}
\Theta_n=\Bigl\{\theta:{}&\text{Assumptions~\ref{as:SieveIdentify} and~\ref{as:Smoothsieve} hold},\ \ \bar\lambda_m^*=c_mn^{m/2},\ \ \underline\lambda_m^*=c_mn^{m/2}/\kappa_m^*,\\
&\max\{\|\mathcal X^{(m)*}\|_\infty,\|\mathcal X_J^{(m)*}\|_\infty\}\le U_m,\ \ m\in\mathcal M\Bigr\},
\end{aligned}
\end{equation}
where $c_m,U_m>0$ and the condition numbers $\kappa_m^*$ are positive constants. Under Assumption~\ref{as:SieveIdentify}, the nonzero singular values of the unfoldings of the cores $\mathcal S^{(m)*}$ then lie in $[c_m/\kappa_m^*,c_m]$. Thus every tensor in $\Theta_n$ has bounded entries and signal strength proportional to $n^{m/2}$. This is the dense regime.

The following theorem gives the benchmark, a lower bound on the risk of every estimator based on the lower-order hypernetwork alone. Here and below, $\widetilde{\bm\Pi}_k$ and $\widetilde{\mathcal X}$ denote arbitrary estimators based on $\mathcal Y^{(m_1)}$, and $D_{\mathrm{KL}}$ denotes the Kullback--Leibler divergence.

\begin{theorem}[Single Hypernetwork Minimax Lower Bound]
\label{prop:NG:single-lower}
Suppose that there exist a constant $\nu\in(0,1)$ and a parameter $\theta_{0,n}\in\Theta_n$ whose tensors satisfy the entrywise bounds in~\eqref{eq:ParameterSpace} with $(1-\nu)U_m$ in place of $U_m$. Suppose that $J\to\infty$ as $n\to\infty$, and that $D_{\mathrm{KL}}(p_x\Vert p_{x'})\le(C_{\mathrm{KL}}/2)(x-x')^2$ for all $x,x'\in[-U_{m_1},U_{m_1}]$ and a fixed constant $C_{\mathrm{KL}}>0$. Then there is a constant $C>0$ such that for all sufficiently large $n$,
\begin{align*}
\inf_{\{\widetilde{\bm\Pi}_k\}_{k\le m_1}}\sup_{\theta\in\Theta_n}
\mathbb E\sum_{k\le m_1}
\|\widetilde{\bm\Pi}_k-\bm\Pi_k^*\|_\F^2
&\ge C\frac{J}{(\bar\lambda_{m_1}^*)^2},\\
\inf_{\widetilde{\mathcal X}}\sup_{\theta\in\Theta_n}
\mathbb E\|\widetilde{\mathcal X}-\mathcal X^{(m_1)*}\|_\F^2
&\ge C\frac{J}{(\kappa_{m_1}^*)^2}.
\end{align*}
\end{theorem}

Theorem~\ref{prop:NG:single-lower} describes the statistical limit of using the lower-order hypernetwork alone. Since $(\bar\lambda_{m_1}^*)^2=c_{m_1}^2n^{m_1}$ on $\Theta_n$, no such estimator can recover the shared loading spaces at a rate faster than $J/n^{m_1}$, or the tensor $\mathcal X^{(m_1)*}$ at a rate faster than $J$. For the Bernoulli, Poisson, and Beta hypernetworks introduced in Section~\ref{S4:Initialization}, Proposition~\suppref{prop:three-family-kl} in Section~\suppref{sec:proof-single-lower} of the Supplementary Material shows that the KL condition holds with an explicit constant $C_{\mathrm{KL}}$. The lower bound is also informative for a single hypernetwork. When $J_k\asymp J$, the error bounds of the single SORHA estimator for the three models of Section~\ref{S4:Initialization} are of order $J$, up to the sieve approximation error; see Appendix~\ref{Ssec1:SHI}. This is the order of the lower bound, so that the improvement established below is due to the coupling.

To derive risk bounds for the joint estimator, we impose the following regularity conditions on the losses, the initial value and the scores. Let $U=\max_{m\in\mathcal M}U_m$.

\begin{assumption}[Regularity Conditions]
\label{as:SamplingFamily}
The losses and the initialization procedure do not depend on $\theta$. There are constants $0<a_1\le a_2<\infty$ and $C_{\mathrm{init}},C_\xi<\infty$ such that, for all sufficiently large $n$, every $\theta\in\Theta_n$, $m\in\mathcal M$ and $u\ge1$, the following conditions hold.
\begin{enumerate}[label=(\roman*)]
\item (Curvature) $\mathcal L^{(m)}(\mathcal X)=\sum_{\omega\in[n]^m}\ell_{m,\omega}(\mathcal X_\omega)$, where each $\ell_{m,\omega}$ is twice continuously differentiable and $a_1\le\ell_{m,\omega}''(x)\le a_2$ for $|x|\le U+2$.
\item (Initialization) The initial value satisfies~\eqref{eq:BalancedInit}, and $\mathbb P\{\mathcal E_{init}>B_0(u)\}\le2e^{-u}$.
\item (Scores) $\mathbb P\{\xi_{m,P}^2>v_m(u)\}\le2e^{-u}$, and the core score $\zeta_{m_1,\mathrm{core}}$ satisfies~\eqref{eq:app:core} in Appendix~\ref{app:SamplingFamily}.
\end{enumerate}
The envelopes $B_0(u)$ and $v_m(u)$ and the core score $\zeta_{m_1,\mathrm{core}}$ are defined in Appendix~\ref{app:SamplingFamily}.
\end{assumption}

Assumption~\ref{as:SamplingFamily}(i) bounds the curvature of the losses and implies Assumption~\ref{RCG} on $\{\mathcal X:\|\mathcal X\|_\infty\le U+2\}$ with $\alpha_m=a_1a_2/(a_1+a_2)$ and $\beta_m=1/(a_1+a_2)$. Assumption~\ref{as:SamplingFamily}(ii) and (iii) require the initialization error and the scores to concentrate at the levels determined by the sieve dimensions and the approximation errors. The core score is the score of the lower-order loss restricted to the projected loading spaces, and its second moment is bounded by the dimension of the core up to the approximation error. Under the conditions of Theorem~\ref{cor:NG:separation} below, the envelopes reduce to $B_0(u)\le C\{J^{m_2}+n^{m_2}J^{-\tau}+u\}$ and $v_m(u)\le C\{J+u+(J/n)^m(J+u)^2+n^mJ^{-\tau}\}$. The Bernoulli, Poisson, and Beta hypernetworks with their corresponding losses and initializers introduced in Section~\ref{S4:Initialization} satisfy this assumption, which is verified by Proposition~\suppref{prop:three-family-assumption} in Section~\suppref{sec:formal-sampling-assumption} of the Supplementary Material.

For any $b>0$, take $a=4b^{-4}\sum_{m\in\mathcal M}\alpha_m2^{-m}(\underline\lambda_m^*)^2/m$, $\eta_A=\eta_0\beta_{joint}b^2/(\bar\lambda_{m_2}^*)^2$, and $\eta_{S,m}=\eta_0\beta_{joint}b^{-2m}$ for $m\in\mathcal M$, with a fixed sufficiently small $\eta_0>0$. This is the tuning of Theorem~\ref{Thm3:Joint_m1_m2} in Algorithm~\ref{Alg:JointPGD}, with $\underline\lambda_m$ and $\bar\lambda_{m_2}$ replaced by their bounds $2^{-m/2}\underline\lambda_m^*$ and $\bar\lambda_{m_2}^*$, which are common to all $\theta\in\Theta_n$. The joint SORHA estimators are the projectors $\widehat{\bm\Pi}_k^{(T)}$ defined before Corollary~\ref{Thm5:AdvantageOfJoint}, and $\widehat{\mathcal X}^{(m_1)}$, the entrywise truncation of $\mathcal X^{(m_1,T)}$ to $[-U_{m_1},U_{m_1}]$. We also need the sieve to retain its approximation accuracy after applying the function $h_m$ of Section~\ref{sec:init-implementation}, that is,
\begin{equation}\label{eq:app:mean-approx}
\|(\mathcal I-\Proj)h_m(\mathcal X_J^{(m)*})\|_\F^2
\le C_l n^m\sum_{k\le m}J_k^{-\tau}
\qquad\text{for every }\theta\in\Theta_n\text{ and }m\in\mathcal M,
\end{equation}
with a constant $C_l\ge0$, where $\mathcal I$ is the identity map. For histogram sieves and other partition-based sieves, the condition holds with $C_l=0$. The following theorem bounds the worst-case risks of the joint SORHA estimators.

\begin{theorem}[Risk Bounds for Joint SORHA Estimation]
\label{cor:NG:separation}
Suppose Assumption~\ref{as:SamplingFamily} and the approximation condition~\eqref{eq:app:mean-approx} hold for the two hypernetworks with orders $m_1<m_2$.
Assume $J_k\asymp J$ for every $k\le m_2$. Assume $\max_i(\mathbf P_k)_{ii}\le C_PJ_k/n$ with a constant $C_P$ for every $k\le m_2$ and $J^{m_1+m_2}/n^{m_1}+n^{m_2-m_1}J^{m_1-\tau}\to0$.
Then there is a constant $C_0>0$ such that for all sufficiently large $n$ and every $T\ge C_0\log n$,
\begin{align*}
\sup_{\theta\in \Theta_n}  \mathbb E
\sum_{k\le m_1}\|\widehat{\bm\Pi}_k^{(T)}-\bm\Pi_k^*\|_\F^2
&\le C\left( \frac{J}{n^{m_2}}
+C_{\mathrm{bias}}^2J^{-\tau}\right),\\
\sup_{\theta\in \Theta_n}\mathbb E
\|\widehat{\mathcal X}^{(m_1)}-\mathcal X^{(m_1)*}\|_\F^2
&\le C\left(\prod_{k\le m_1}r_k
+Jn^{-(m_2-m_1)}+J^2n^{-m_2}
+C_{\mathrm{bias}}^2n^{m_1}J^{-\tau}\right),
\end{align*}
where $C>0$ is a constant.
\end{theorem}

In Theorem~\ref{cor:NG:separation}, the shared loading spaces are estimated at the rate $J/n^{m_2}$. The two ideas of SORHA act together in this rate. The numerator $J$ is due to the attributes, which reduce the dimension of the loadings from $n$ to $J$, and the denominator $n^{m_2}$ is due to the coupling, which brings in the $n^{m_2}$ entries of the higher-order hypernetwork. For the lower-order tensor, the term $\prod_{k\le m_1}r_k$ accounts for estimating its order-specific core, whose estimation still relies on the lower-order observations. The term $Jn^{-(m_2-m_1)}$ represents the contribution from shared-loading estimation, while $J^2n^{-m_2}$ reflects the interaction between lower-order estimation noise and shared-loading estimation error. The terms with $C_{\mathrm{bias}}$ collect the sieve approximation errors. Condition~\eqref{eq:app:mean-approx} is a compatibility requirement between the sieve and the initialization. Comparing Theorems~\ref{prop:NG:single-lower} and~\ref{cor:NG:separation} gives the main message of this section.

\begin{corollary}[Benefit of Coupling]
\label{cor:CouplingBenefit}
Suppose the conditions of Theorems~\ref{prop:NG:single-lower} and~\ref{cor:NG:separation} hold and $n^{m_1}J^{-(\tau+1)}\to0$. Then, for every $T\ge C_0\log n$,
\begin{align*}
\frac{\displaystyle\sup_{\theta\in \Theta_n} \mathbb E
\sum_{k\le m_1}\|\widehat{\bm\Pi}_k^{(T)}-\bm\Pi_k^*\|_\F^2}
{\displaystyle\inf_{\{\widetilde{\bm\Pi}_k\}_{k\le m_1}}\sup_{\theta\in \Theta_n} \mathbb E
\sum_{k\le m_1}\|\widetilde{\bm\Pi}_k-\bm\Pi_k^*\|_\F^2}
&\longrightarrow0,\qquad
\frac{\displaystyle\sup_{\theta\in \Theta_n } \mathbb E
\|\widehat{\mathcal X}^{(m_1)}-\mathcal X^{(m_1)*}\|_\F^2}
{\displaystyle\inf_{\widetilde{\mathcal X}}\sup_{\theta\in\Theta_n}\mathbb E
\|\widetilde{\mathcal X}-\mathcal X^{(m_1)*}\|_\F^2}
\longrightarrow0,
\end{align*}
as $n\to\infty$.
\end{corollary}

Corollary~\ref{cor:CouplingBenefit} is the central result of this section. For both targets, the worst-case risk of the joint estimator is negligible relative to the minimax risk of estimators based on the lower-order hypernetwork alone. For the shared loading spaces, the rate improves from $J/n^{m_1}$ to $J/n^{m_2}$. This is a gain of the factor $n^{m_2-m_1}$, up to the approximation error. For the lower-order tensor, the rate improves from $J$ to $o(J)$. The reason is that the loadings, which account for the part of the risk proportional to $J$, are now estimated with the accuracy of the higher-order hypernetwork. Only the core, which has a fixed dimension, relies on the lower-order hypernetwork. Hence the gain comes entirely from the shared loadings, that is, from the coupling.

\FloatBarrier
\section{Applications to Bernoulli, Poisson, and Beta Hypernetworks}
\label{S4:Initialization}

Hyperedge weights can record whether an interaction occurs, how often it occurs, or its relative strength. We consider Bernoulli, Poisson, and Beta hypernetworks for binary, count-valued, and bounded continuous observations, respectively. The theory of Section~\ref{S3:ThroreticalResults} takes two ingredients as given: losses satisfying Assumption~\ref{RCG}, and an initial value satisfying the requirements of Theorem~\ref{Thm3:Joint_m1_m2}. This section supplies both for the three models and derives the resulting error bounds of the joint estimator in Algorithm~\ref{Alg:JointPGD}. As a consequence, the three models satisfy Assumption~\ref{as:SamplingFamily}, and the benefit of coupling in Corollary~\ref{cor:CouplingBenefit} applies to them.  All joint initialization algorithms are given in Appendix~\ref{Ssec2:JHI}, and the single hypernetwork initializers and their error bounds in Appendix~\ref{Ssec1:SHI}.

The losses are the negative log-likelihoods for the Bernoulli and Poisson models, and the logistic quasi-loss for the Beta model. They satisfy Assumption~\ref{RCG} on $\mathcal C_m=\{\mathcal X:\|\mathcal X\|_\infty\le U+2\}$, where $U>0$ is a constant bounding the entries of $\mathcal X^{(m)*}$ and $\mathcal X_J^{(m)*}$, and we use this domain throughout. The three initializers follow the four steps of Section~\ref{sec:init-implementation}, with JointHOSVD (Algorithm~\ref{Alg:JointHOSVD}) in the last step.

Two approximation errors appear in the initialization bounds. The first, $\|(\mathcal I-\Proj)\mathcal X^{(m)*}\|_\F$ with $\Proj$ the projection in~\eqref{eq:red:sieve-target} and $\mathcal I$ the identity map, is controlled by Assumption~\ref{as:Smoothsieve}. The second, $\|(\mathcal I-\Proj)h_m(\mathcal X_J^{(m)*})\|_\F$, arises because $h_m$ is nonlinear, so that $h_m(\mathcal X_J^{(m)*})$ need not lie in the sieve space although $\mathcal X_J^{(m)*}$ does. We control it by the approximation condition~\eqref{eq:app:mean-approx}; Lemma~\suppref{Prop:GlobalLinkSieveJackson} in Section~\suppref{Ssec2:TL} of the Supplementary Material gives a sufficient condition.

\subsection{Bernoulli Hypernetworks}
\label{sec:Initialization:Binary}

Binary weights record whether an interaction occurs. In e-mail data \citep{benson2018simplicial}, for example, $\mathcal Y^{(2)}_{ij}$ can indicate whether $i$ has sent a message to $j$, and $\mathcal Y^{(3)}_{ijk}$ whether $i$ has sent a message to $j$ with a copy to $k$. The sender and the recipient play the same roles in both hypernetworks, which is what the shared loadings $\mathbf A_1^*$ and $\mathbf A_2^*$ represent. We use a Bernoulli distribution with a logistic link to relate the probability of an interaction to the latent tensor. Specifically, the off-diagonal observations of the hypernetwork tensors satisfy \[\mathcal{Y}^{(m)}_\omega\sim\mathrm{Bernoulli}\{\sigma(\mathcal X^{(m)*}_\omega)\},\qquad\sigma(x)=e^x/(1+e^x).\] The pseudo-observation of the initializer equals $\log3$ if $\mathcal Y^{(m)}_\omega=1$ and $-\log3$ otherwise, so that $h_m=h_{\mathrm B}$ with $h_{\mathrm B}(x)=\log(3)\tanh(x/2)$. The following theorem bounds the error of the resulting joint initial value.

\begin{theorem}[Joint Bernoulli Initialization Error]
\label{Thm:JointInitBinary}
Consider the Bernoulli hypernetworks under model~\eqref{eq:FullModelSetting}.
For a positive constant $U$, assume $r_k\le J_k$ and
$\max\{\|\mathcal X^{(m)*}\|_\infty,\allowbreak\|\mathcal X_J^{(m)*}\|_\infty\}\le U$
for $m\in\{m_1,m_2\}$.
For every $u\ge0$, with probability at least $1-2e^{-u}$, the initial values $\mathcal X^{(m,0)}$ returned by Algorithm~\ref{Alg:JointInitBinary} satisfy
\begin{align*}
&\max\Big\{\sum\nolimits_{m\in\{m_1,m_2\}}\|\mathcal X^{(m,0)}-\mathcal X^{(m)*}\|_\F^2,\ \sum\nolimits_{m\in\{m_1,m_2\}}\|\mathcal X^{(m,0)}-\Proj(\mathcal X^{(m)*})\|_\F^2\Big\}\\*
&\le C_{m_1,m_2,U}\sum\nolimits_{m\in\{m_1,m_2\}}
\Big\{\prod_{k\le m}J_k+u+\|(\mathcal I-\Proj)h_{\mathrm B}(\mathcal X_J^{(m)*})\|_\F^2+\|(\mathcal I-\Proj)\mathcal X^{(m)*}\|_\F^2\Big\},
\end{align*}
where $C_{m_1,m_2,U}$ is a constant depending only on $m_1$, $m_2$, $U$. Moreover, the factors satisfy~\eqref{eq:BalancedInit}.

\end{theorem}

Here $\prod_{k\le m}J_k$ is the dimension of the sieve space of order $m$, which bounds the projected noise. The second sum in the maximum is $\mathcal E_{init}$. The following corollary shows when this bound meets the initialization requirement of Theorem~\ref{Thm3:Joint_m1_m2}.

\begin{corollary}[Sufficiency of Joint Bernoulli Initialization]
\label{Cor:JointBinarySuff}
Under the conditions of Theorem~\ref{Thm:JointInitBinary}, suppose the two hypernetworks are independent, Assumptions~\ref{as:SieveIdentify}--\ref{as:Smoothsieve} hold with $C_{\mathrm{bias}}^2r_kJ_k^{-\tau}\le1/2$, and the inequality in~\eqref{eq:app:mean-approx} holds with $h_m=h_{\mathrm B}$ for $m\in\{m_1,m_2\}$. Suppose $\kappa_{joint}$ is bounded and $\bar\lambda_{m_2}\ge\bar\lambda_{m_1}$. Then, whenever
\begin{equation}
\sum_{m\in\{m_1,m_2\}}\Big\{\prod_{k\le m}J_k
+n^m\sum_{k\le m}J_k^{-\tau}
+C_{\mathrm{bias}}^2\bar\lambda_m^2\sum_{k\le m}r_kJ_k^{-\tau}\Big\} \le c\,\frac{\alpha_{joint}\beta_{joint}\bar\lambda_{m_2}^2}{\kappa_{joint}^4}
\label{eq:joint_binary_suff}
\end{equation}
for a sufficiently small constant $c>0$, the output of Algorithm~\ref{Alg:JointInitBinary} satisfies the initialization requirements of Theorem~\ref{Thm3:Joint_m1_m2} with probability at least $1-2\exp(-\prod_{k\le m_2}J_k)$.
\end{corollary}

Condition~\eqref{eq:joint_binary_suff} shows how the coupling helps the initialization. On its right-hand side, the signal strength enters only through $\bar\lambda_{m_2}$, that of the higher-order hypernetwork, and no lower bound on $\bar\lambda_{m_1}$ is required. By contrast, the single hypernetwork initialization in Corollary~\ref{rmk:binary_init} of Appendix~\ref{Ssec1:SHI} requires the terms of order $m_1$ to be small relative to $\bar\lambda_{m_1}^2$. Hence the joint initial value remains valid when the lower-order hypernetwork is too weak to be initialized on its own. For illustration, consider the balanced case of the dense regime in Section~\ref{S3.3:Coupling}, with fixed ranks, $\bar\lambda_m^2\asymp n^m$, $J_k\asymp n^\varsigma$ and $\max_i(\mathbf P_k)_{ii}\lesssim J_k/n$. The two sides of~\eqref{eq:joint_binary_suff} then scale as $n^{m_2\varsigma}+n^{m_2-\tau\varsigma}$ and $n^{m_2}$, so that~\eqref{eq:joint_binary_suff} holds for all sufficiently large $n$ whenever $0<\varsigma<1$.

The following theorem gives the error bound for the joint estimator.

\begin{theorem}[Joint Bernoulli Estimation Error]
\label{Thm:JointFinalBinary}
Suppose the conditions of Corollary~\ref{Cor:JointBinarySuff} hold, including~\eqref{eq:joint_binary_suff}. Run Algorithm~\ref{Alg:JointPGD} from the output of Algorithm~\ref{Alg:JointInitBinary} with the tuning of Theorem~\ref{Thm3:Joint_m1_m2}. Then, with probability at least $1-6\exp(-\min_{k\le m_2}J_k)$, the following holds. If $\mathcal X^{(m,t)}\in\mathcal C_m$ for $m\in\{m_1,m_2\}$ and all $t\ge0$, then, for all $T\ge C_0\frac{\kappa_{joint}^2}{\eta_0\alpha_{joint}\beta_{joint}}\log(2+\kappa_{joint}^2\bar\lambda_{m_2}^2)$,
\begin{align*}
\sum_{m\in\{m_1,m_2\}}\|\mathcal X^{(m,T)}-\mathcal X^{(m)*}\|_\F^2 \le{}& C\sum_{m\in\{m_1,m_2\}}\Bigg\{\prod_{k\le m}r_k+\sum_{k\le m}J_kr_k
+C_{\mathrm{bias}}^2\bar\lambda_m^2\sum_{k\le m}r_kJ_k^{-\tau}\Bigg\},
\end{align*}
where $C,C_0>0$ are constants.
\end{theorem}

Theorem~\ref{Thm:JointFinalBinary} is the main result for Bernoulli hypernetworks. The joint estimator started from Algorithm~\ref{Alg:JointInitBinary} attains an error proportional to the number of fitted parameters, $\prod_{k\le m}r_k+\sum_{k\le m}J_kr_k$, plus the sieve approximation error of the loadings. The iterations thus improve on the initial value, for which Theorem~\ref{Thm:JointInitBinary} gives a bound proportional to $\prod_{k\le m}J_k$.

The condition on the iterates is that of Theorem~\ref{Thm3:Joint_m1_m2}. Since $\mathcal C_m$ is defined through the entrywise maximum norm and the iterates are controlled in the Frobenius norm, it requires a separate argument. Proposition~\suppref{prop:application-feasibility} in Section~\suppref{Ssec4:PA} of the Supplementary Material gives an explicit condition under which it holds on the event of the theorem. In the balanced case, this condition is satisfied for all sufficiently large $n$ when $(m_2-m_1)/(\tau-m_1)<\varsigma<m_1/(m_1+m_2)$, which is the condition on $J$ in Theorem~\ref{cor:NG:separation} and requires $\tau>m_2^2/m_1$. This requirement serves only to keep the iterates in $\mathcal C_m$, and it is driven by the lower-order hypernetwork. The bound in Theorem~\ref{Thm:JointFinalBinary} then scales as $n^\varsigma+n^{m_2-\tau\varsigma}=o(n^{m_1})$ for $T\ge C\log n$, so that the average squared entrywise error vanishes for both orders.

Moreover, by Theorem~\ref{cor:NG:separation} and Corollary~\ref{cor:CouplingBenefit}, the joint estimator started from Algorithm~\ref{Alg:JointInitBinary} recovers the shared loading spaces at a rate that no estimator based on the lower-order hypernetwork alone can attain.

\subsection{Poisson Hypernetworks}
\label{sec:Initialization:Poisson}
Count weights record how often an interaction occurs. In air travel, for example, $\mathcal Y^{(2)}_{ij}$ can be the number of passengers flying nonstop from airport $i$ to airport $j$, and $\mathcal Y^{(3)}_{ijk}$ the number traveling from $i$ to $j$ with a connection at $k$. The connecting itineraries share the origin and destination effects and provide $n$ times as many entries. We model the off-diagonal entries of multi-order hypernetworks by
\[\mathcal{Y}^{(m)}_\omega\sim\mathrm{Poisson}\{I\exp(\mathcal X^{(m)*}_\omega)\},\]
where $I>0$ is a fixed intensity parameter, and the exponential link maps the entries of the latent tensor to positive mean counts.

The initializer uses the bounded pseudo-observation $1-\exp(-\mathcal Y^{(m)}_\omega/I)$, so that $h_m=h_{\mathrm P,I}$ with $h_{\mathrm P,I}(x)=1-\exp\{-I(1-e^{-1/I})e^x\}$. The following theorem is the Poisson counterpart of Theorem~\ref{Thm:JointInitBinary}.

\begin{theorem}[Joint Poisson Initialization Error]
\label{Thm:JointInitPoisson}
Consider the Poisson hypernetworks under model~\eqref{eq:FullModelSetting} with fixed intensity $I>0$.
For a positive constant $U$, assume $r_k\le J_k$ and
$\max\{\|\mathcal X^{(m)*}\|_\infty,\allowbreak\|\mathcal X_J^{(m)*}\|_\infty\}\le U$
for $m\in\{m_1,m_2\}$.
For every $u\ge0$, with probability at least $1-2e^{-u}$, the initial values $\mathcal X^{(m,0)}$ returned by Algorithm~\ref{Alg:JointInitPoisson} satisfy
\begin{align*}
&\max\Big\{\sum\nolimits_{m\in\{m_1,m_2\}}\|\mathcal X^{(m,0)}-\mathcal X^{(m)*}\|_\F^2,\ \sum\nolimits_{m\in\{m_1,m_2\}}\|\mathcal X^{(m,0)}-\Proj(\mathcal X^{(m)*})\|_\F^2\Big\}\\*
&\le C_{m_1,m_2,U,I}\sum\nolimits_{m\in\{m_1,m_2\}}
\Big\{\prod_{k\le m}J_k+u+\|(\mathcal I-\Proj)h_{\mathrm P,I}(\mathcal X_J^{(m)*})\|_\F^2+\|(\mathcal I-\Proj)\mathcal X^{(m)*}\|_\F^2\Big\},
\end{align*}
where $C_{m_1,m_2,U,I}$ is a constant depending on $m_1$, $m_2$, $U$ and $I$. Moreover, the factors satisfy~\eqref{eq:BalancedInit}.
\end{theorem}

The following corollary shows when this bound meets the initialization requirement of Theorem~\ref{Thm3:Joint_m1_m2}.

\begin{corollary}[Sufficiency of Joint Poisson Initialization]
\label{Cor:JointPoissonSuff}
Under the conditions of Theorem~\ref{Thm:JointInitPoisson}, suppose the two hypernetworks are independent, Assumptions~\ref{as:SieveIdentify}--\ref{as:Smoothsieve} hold with $C_{\mathrm{bias}}^2r_kJ_k^{-\tau}\le1/2$, and the inequality in~\eqref{eq:app:mean-approx} holds with $h_m=h_{\mathrm P,I}$ for $m\in\{m_1,m_2\}$. Suppose $\kappa_{joint}$ is bounded and $\bar\lambda_{m_2}\ge\bar\lambda_{m_1}$. Then, whenever
\begin{equation}
\sum_{m\in\{m_1,m_2\}}\Big\{\prod_{k\le m}J_k
+n^m\sum_{k\le m}J_k^{-\tau}
+C_{\mathrm{bias}}^2\bar\lambda_m^2\sum_{k\le m}r_kJ_k^{-\tau}\Big\} \le c_I\frac{\alpha_{joint}\beta_{joint}\bar\lambda_{m_2}^2}{\kappa_{joint}^4}
\label{eq:joint_poisson_suff}
\end{equation}
for a sufficiently small constant $c_I>0$, the output of Algorithm~\ref{Alg:JointInitPoisson} satisfies the initialization requirements of Theorem~\ref{Thm3:Joint_m1_m2} with probability at least $1-2\exp(-\prod_{k\le m_2}J_k)$.
\end{corollary}

The following theorem gives the error bound for the joint estimator.

\begin{theorem}[Joint Poisson Estimation Error]
\label{Thm:JointFinalPoisson}
Suppose the conditions of Corollary~\ref{Cor:JointPoissonSuff} hold, including~\eqref{eq:joint_poisson_suff}, and $\pi_m(\prod_{k\le m}r_k+\sum_{k\le m}J_kr_k)^2\le c_I\bar\lambda_{m_2}^2$ for $m\in\{m_1,m_2\}$, where $\pi_m=\prod_{k\le m}\max_{i\le n}(\mathbf P_k)_{ii}$. Then the statement of Theorem~\ref{Thm:JointFinalBinary} remains valid for Algorithm~\ref{Alg:JointPGD} started from the output of Algorithm~\ref{Alg:JointInitPoisson}, with the bound
\begin{align*}
\sum_{m\in\{m_1,m_2\}}\|\mathcal X^{(m,T)}-\mathcal X^{(m)*}\|_\F^2\le{}& C\sum_{m\in\{m_1,m_2\}}\Bigg\{\left(1+\frac1I\right)\prod_{k\le m}r_k
+\frac1I\sum_{k\le m}J_kr_k\\*
&+\frac{\pi_m}{I^2}
\left(\prod_{k\le m}r_k+\sum_{k\le m}J_kr_k\right)^2
+C_{\mathrm{bias}}^2\bar\lambda_m^2\sum_{k\le m}r_kJ_k^{-\tau}\Bigg\},
\end{align*}
where $C>0$ is a constant.
\end{theorem}

The interpretation is the same as in Section~\ref{sec:Initialization:Binary}. The new feature is the intensity $I$: the terms involving the sieve dimensions decrease as $I$ grows. The term $\prod_{k\le m}r_k$ that is not divided by $I$ comes from the entries with $i_1=\cdots=i_m$, which are set to zero, and is not reduced by $I$. The term with $\pi_m$ is due to the unbounded Poisson counts, and it is dominated by the first two terms when $\pi_m(\prod_{k\le m}r_k+\sum_{k\le m}J_kr_k)\le cI$. The additional condition in Theorem~\ref{Thm:JointFinalPoisson} keeps this term small relative to the signal, which~\eqref{eq:joint_poisson_suff} alone does not ensure. In the balanced case of Section~\ref{sec:Initialization:Binary} with fixed $I$, the bound scales as $1+n^\varsigma/I+n^{m_2-\tau\varsigma}=o(n^{m_1})$, and Theorem~\ref{cor:NG:separation} and Corollary~\ref{cor:CouplingBenefit} apply as before.

\subsection{Beta Hypernetworks}
\label{sec:Initialization:Beta}
Weights in $(0,1)$ record the relative strength of an interaction, such as a rate or a share. In international trade, for example, $\mathcal Y^{(2)}_{ij}$ can be the share of the exports of country $i$ that goes to country $j$, and $\mathcal Y^{(3)}_{ijk}$ the share of the value of these exports that originates in country $k$. The Beta distribution accommodates these bounded continuous weights through a mean and a precision parameter, where the mean describes the interaction strength, while the precision controls the variation around that mean. With a logistic link for the mean and a common precision parameter, we model the off-diagonal observations of multi-order hypernetworks by
\begin{equation*}
\mathcal{Y}^{(m)}_\omega\sim\mathrm{Beta}\{\phi\mu_\omega,\phi(1-\mu_\omega)\},\qquad
\mu_\omega=\sigma(\mathcal X^{(m)*}_\omega),\qquad\phi>0.
\end{equation*}
To estimate the latent tensor, we use the logistic quasi-loss $\mathcal L_Q(\mathcal X)=\sum_\omega\{\log(1+e^{\mathcal X_\omega})-\mathcal{Y}_\omega\mathcal X_\omega\}$. When two Beta hypernetworks of orders $m_1$ and $m_2$ are available, Algorithm~\ref{Alg:JointInitBeta} constructs their joint initial values from the bounded raw observations followed by a clipped logit calibration, so that $h_m=\sigma$ with \mbox{$\sigma(x)=e^x/(1+e^x)$}.

The following theorem is the Beta counterpart of Theorem~\ref{Thm:JointInitBinary}.

\begin{theorem}[Joint Beta Initialization Error]
\label{Thm:JointInitBeta}
Consider the Beta hypernetworks under model~\eqref{eq:FullModelSetting} with fixed precision $\phi>0$.
For a positive constant $U$, assume $r_k\le J_k$ and
$\max\{\|\mathcal X^{(m)*}\|_\infty,\allowbreak\|\mathcal X_J^{(m)*}\|_\infty\}\le U$ for $m\in\{m_1,m_2\}$.
For every $u\ge0$, with probability at least $1-2e^{-u}$, the initial values $\mathcal X^{(m,0)}$ returned by Algorithm~\ref{Alg:JointInitBeta} satisfy
\begin{align*}
&\max\Big\{\sum\nolimits_{m\in\{m_1,m_2\}}\|\mathcal X^{(m,0)}-\mathcal X^{(m)*}\|_\F^2,\ \sum\nolimits_{m\in\{m_1,m_2\}}\|\mathcal X^{(m,0)}-\Proj(\mathcal X^{(m)*})\|_\F^2\Big\}\\*
&\le C_{m_1,m_2,U}\sum\nolimits_{m\in\{m_1,m_2\}}
\Big\{\frac{\prod_{k\le m}J_k+u}{\phi+1}+\min_{k\le m}J_k\\*
&\qquad\qquad{}+\|(\mathcal I-\Proj)\sigma(\mathcal X_J^{(m)*})\|_\F^2+\|(\mathcal I-\Proj)\mathcal X^{(m)*}\|_\F^2\Big\},
\end{align*}
where $C_{m_1,m_2,U}$ is a constant depending only on $m_1$, $m_2$ and $U$. Moreover, the factors satisfy~\eqref{eq:BalancedInit}.
\end{theorem}

The term $\min_{k\le m}J_k$ comes from the entries with $i_1=\cdots=i_m$, which are set to zero, and is not reduced by $\phi$. The following corollary shows when this bound meets the initialization requirement of Theorem~\ref{Thm3:Joint_m1_m2}.

\begin{corollary}[Sufficiency of Joint Beta Initialization]
\label{Cor:JointBetaSuff}
Under the conditions of Theorem~\ref{Thm:JointInitBeta}, suppose the two hypernetworks are independent, Assumptions~\ref{as:SieveIdentify}--\ref{as:Smoothsieve} hold with $C_{\mathrm{bias}}^2r_kJ_k^{-\tau}\le1/2$, and the inequality in~\eqref{eq:app:mean-approx} holds with $h_m=\sigma$ for $m\in\{m_1,m_2\}$. Suppose $\kappa_{joint}$ is bounded and $\bar\lambda_{m_2}\ge\bar\lambda_{m_1}$. Then, whenever
\begin{equation}
\begin{aligned}
&\sum_{m\in\{m_1,m_2\}}\Big\{\frac{\prod_{k\le m}J_k}{\phi+1}+\min_{k\le m}J_k
 +n^m\sum_{k\le m}J_k^{-\tau}
+C_{\mathrm{bias}}^2\bar\lambda_m^2\sum_{k\le m}r_kJ_k^{-\tau}\Big\}
\le c\,\frac{\alpha_{joint}\beta_{joint}\bar\lambda_{m_2}^2}{\kappa_{joint}^4}
\end{aligned}
\label{eq:joint_beta_suff}
\end{equation}
for a sufficiently small constant $c>0$, the output of Algorithm~\ref{Alg:JointInitBeta} satisfies the initialization requirements of Theorem~\ref{Thm3:Joint_m1_m2} with probability at least $1-2\exp(-\prod_{k\le m_2}J_k)$.
\end{corollary}

The following theorem gives the error bound for the joint estimator.

\begin{theorem}[Joint Beta Estimation Error]
\label{Thm:JointFinalBeta}
Suppose the conditions of Corollary~\ref{Cor:JointBetaSuff} hold, including~\eqref{eq:joint_beta_suff}, where the constant $c$ may now depend on $\phi$. Then the statement of Theorem~\ref{Thm:JointFinalBinary} remains valid for Algorithm~\ref{Alg:JointPGD} started from the output of Algorithm~\ref{Alg:JointInitBeta}, with the bound
\begin{align*}
\sum_{m\in\{m_1,m_2\}}\|\mathcal X^{(m,T)}-\mathcal X^{(m)*}\|_\F^2\le{}& C\sum_{m\in\{m_1,m_2\}}\Bigg\{\left(1+\frac1\phi\right)\prod_{k\le m}r_k
+\frac1\phi\sum_{k\le m}J_kr_k\\*
&\qquad{}+C_{\mathrm{bias}}^2\bar\lambda_m^2\sum_{k\le m}r_kJ_k^{-\tau}\Bigg\},
\end{align*}
where $C>0$ is a constant.
\end{theorem}

The interpretation is again the same, with the precision $\phi$ in the role of the intensity $I$. In the balanced case of Section~\ref{sec:Initialization:Binary} with fixed $\phi$, the bound scales as $1+n^\varsigma/\phi+n^{m_2-\tau\varsigma}=o(n^{m_1})$, and Theorem~\ref{cor:NG:separation} and Corollary~\ref{cor:CouplingBenefit} apply as before.

\FloatBarrier
\section{Simulation Studies}
\label{S5:Simulation}

We examine the finite-sample performance of SORHA on Bernoulli, Poisson, and Beta hypernetworks through three experiments on the joint estimation of a second-order and a third-order hypernetwork that share their first two loadings. Experiment~1 compares the accuracy of the estimators for $n\in\{50,75,100\}$. Experiment~2 examines the convergence of the algorithms at $n=100$, and Experiment~3 examines the benefit of coupling for the second-order hypernetwork, again with $n\in\{50,75,100\}$. Each setting uses $100$ replications. The simulation settings are given in Appendix~\ref{subsec:sim_settings}, and the corresponding experiments for a single third-order hypernetwork, Experiments~S1 and~S2, are reported in Appendix~\ref{app:sim-single}.

We compare seven estimators.
The element-wise estimator estimates each entry of the latent tensor from its own observation, and uses neither the low-rank structure nor the attributes.
Joint PGD is a projected gradient descent (PGD) estimator that uses the Tucker structure and the shared loadings but not the attributes.
Joint SORHA uses all three, through Algorithm~\ref{Alg:JointPGD} with the initializers of Section~\ref{S4:Initialization}.
A sieve GLM uses the attributes through the tensor-product sieve basis but imposes no low-rank constraint, as in sieve estimation.
HLW is the supervised tensor decomposition of \citet{hu2022generalized}, whose loadings are linear in given features. We use the sieve basis as the features and the same Tucker ranks as SORHA, and fit each order separately by their alternating algorithm.
Single SORHA applies Algorithm~\ref{alg:SievePGD1dim}, with the initializers of Appendix~\ref{Ssec1:SHI}, to each order separately, without exploiting the shared loading structure across orders; it fits the same model as HLW.
The two-step method first estimates the shared loading spaces from only the third-order hypernetwork using Algorithm~\ref{alg:SievePGD1dim} and then estimates the second-order core tensor with these loading spaces held fixed.
We measure the accuracy of an estimator $\widehat{\mathcal X}$ of a single latent tensor by the relative Frobenius error $\mathrm{RFE}(\widehat{\mathcal X},\mathcal X^*)=\|\widehat{\mathcal X}-\mathcal X^*\|_\F/\|\mathcal X^*\|_\F$, and the accuracy of joint estimation with $\mathcal M=\{m_1,m_2\}$ by the sum $\mathrm{RFE}(\widehat{\mathcal X}^{(m_1)},\mathcal{X}^{(m_1)*})+\mathrm{RFE}(\widehat{\mathcal X}^{(m_2)},\mathcal X^{(m_2)*})$.

\begin{figure}[htbp]
    \centering
    \simlegend{\simkey{A093A6}{Element-wise}\quad
        \simkey{CD9B9B}{Joint PGD}\quad
        \simkey{DCAF5D}{GLM}\quad
        \simkey{538AB4}{HLW}\quad
        \simkey{B18BCD}{Single SORHA}\quad
        \simkey{47A7A2}{Two-step}\quad
        \simkey{6B8E6B}{Joint SORHA}}
    \begin{minipage}{0.32\textwidth}
        \centering
        \includegraphics[width=\linewidth]{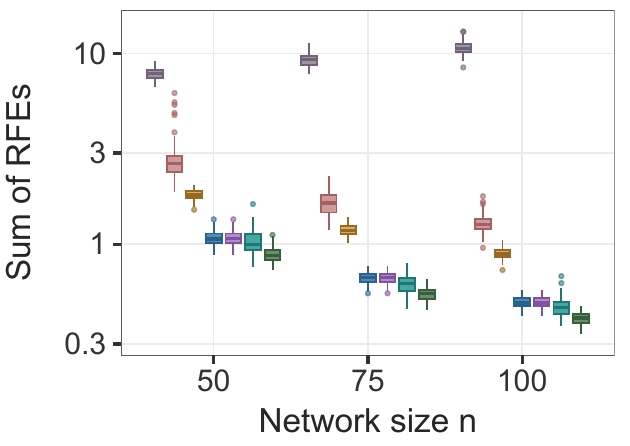}
        \subcaption{Bernoulli hypernetwork}
    \end{minipage}
    \hfill
    \begin{minipage}{0.32\textwidth}
        \centering
        \includegraphics[width=\linewidth]{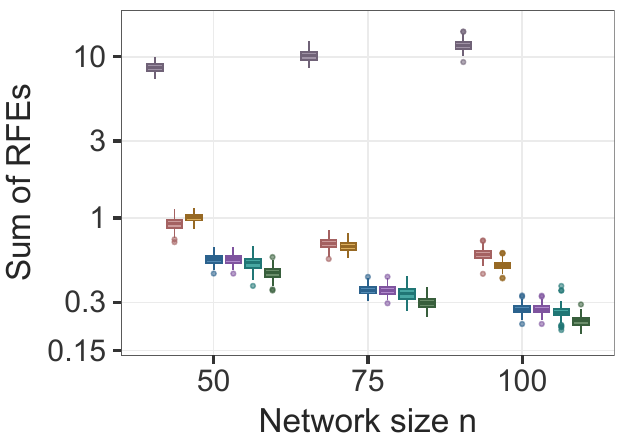}
        \subcaption{Poisson hypernetwork}
    \end{minipage}
    \hfill
    \begin{minipage}{0.32\textwidth}
        \centering
        \includegraphics[width=\linewidth]{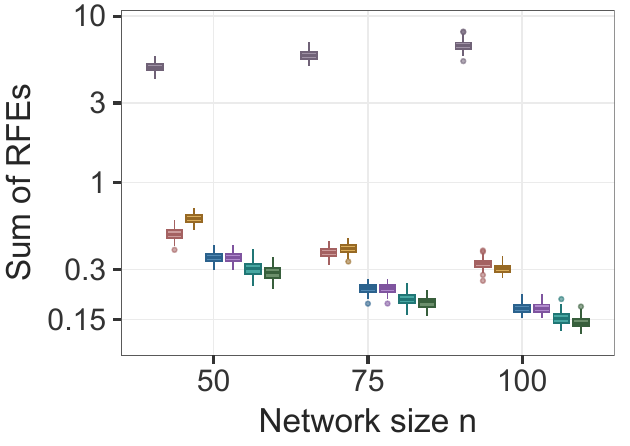}
        \subcaption{Beta hypernetwork}
    \end{minipage}
    \caption{Experiment~1: Sums of the second- and third-order relative Frobenius errors.}
    \label{fig:exp3}
\end{figure}

\begin{figure}[htbp]
    \centering
    \simlegend{\simline{B96E6E}{Joint PGD}\quad
        \simline{487749}{Joint SORHA}}
    \begin{minipage}{0.32\textwidth}
        \centering
        \includegraphics[width=\linewidth]{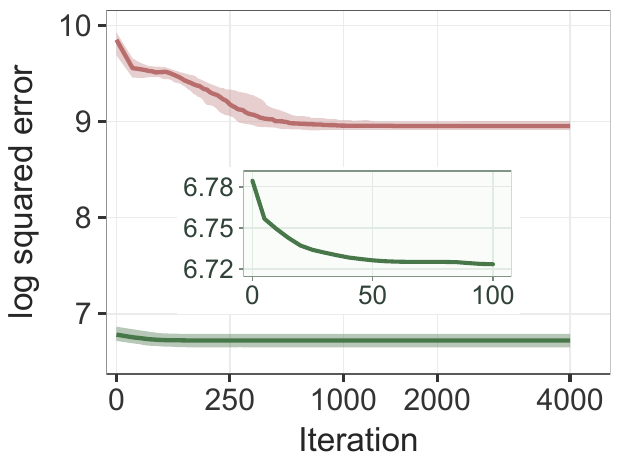}
        \subcaption{Bernoulli hypernetwork}
    \end{minipage}
    \hfill
    \begin{minipage}{0.32\textwidth}
        \centering
        \includegraphics[width=\linewidth]{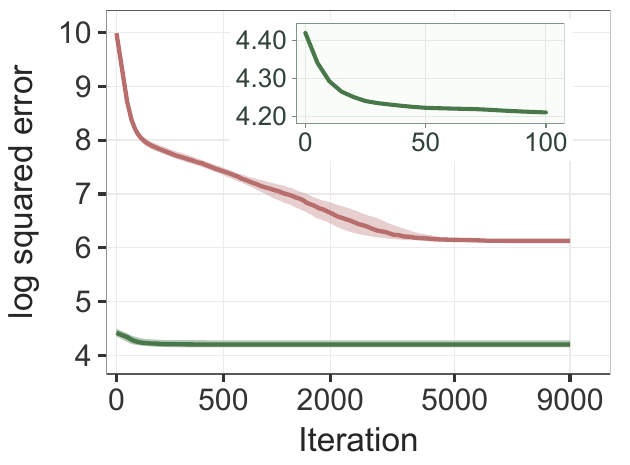}
        \subcaption{Poisson hypernetwork}
    \end{minipage}
    \hfill
    \begin{minipage}{0.32\textwidth}
        \centering
        \includegraphics[width=\linewidth]{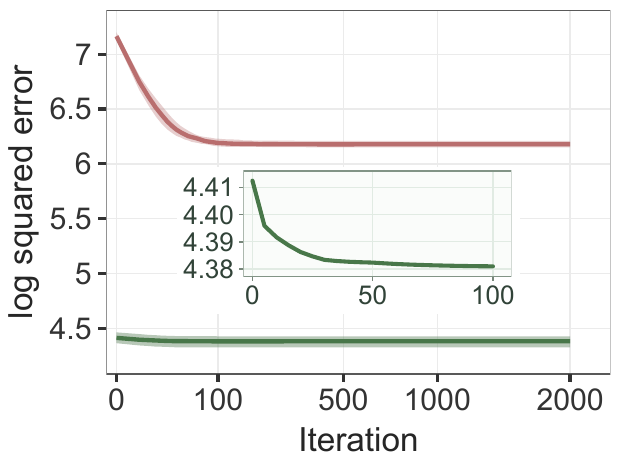}
        \subcaption{Beta hypernetwork}
    \end{minipage}
    \caption{Experiment~2: Joint convergence at $n=100$, measured by the third-order tensor error. Lines and bands show medians and interquartile ranges of the squared error on the natural logarithmic scale. The horizontal axes are on the square-root scale, and the insets magnify the first 100 iterations of Joint SORHA.}
    \label{fig:exp4}
\end{figure}

\begin{figure}[htbp]
    \centering
    \simlegend{\simkey{CD9B9B}{Joint PGD}\quad
        \simkey{538AB4}{HLW}\quad
        \simkey{B18BCD}{Single SORHA}\quad
        \simkey{47A7A2}{Two-step}\quad
        \simkey{6B8E6B}{Joint SORHA}}
    \begin{minipage}{0.32\textwidth}
        \centering
        \includegraphics[width=\linewidth]{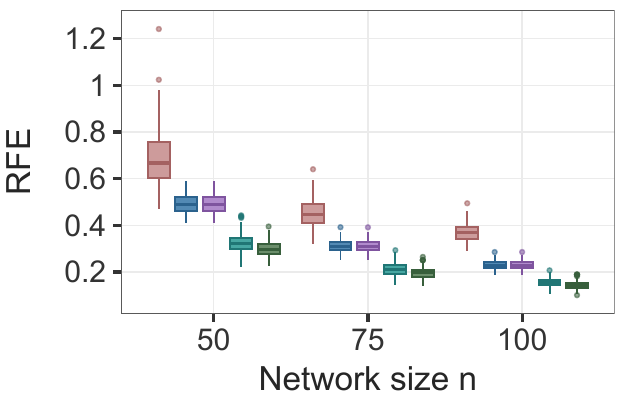}
        \subcaption{Bernoulli hypernetwork}
    \end{minipage}
    \hfill
    \begin{minipage}{0.32\textwidth}
        \centering
        \includegraphics[width=\linewidth]{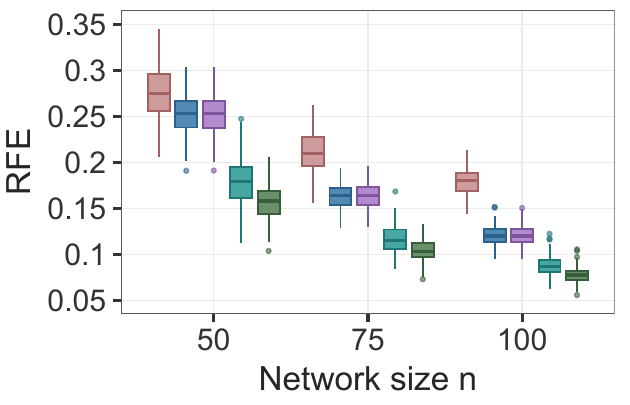}
        \subcaption{Poisson hypernetwork}
    \end{minipage}
    \hfill
    \begin{minipage}{0.32\textwidth}
        \centering
        \includegraphics[width=\linewidth]{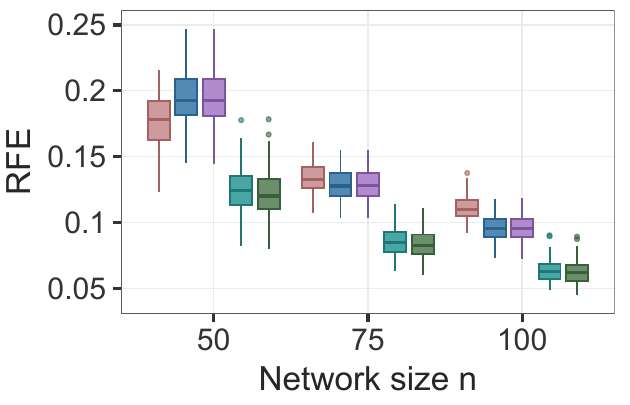}
        \subcaption{Beta hypernetwork}
    \end{minipage}

    \medskip
    \begin{minipage}{0.32\textwidth}
        \centering
        \includegraphics[width=\linewidth]{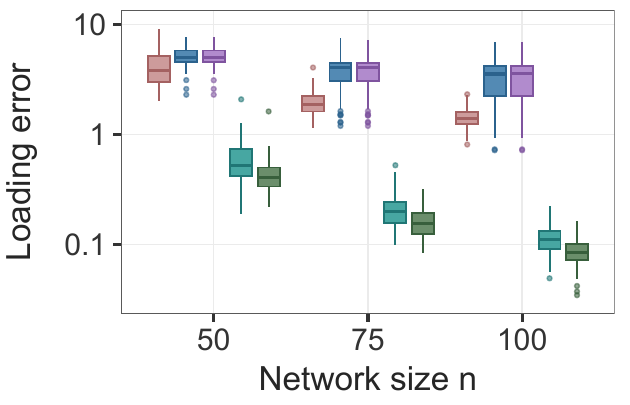}
        \subcaption{Bernoulli hypernetwork}
    \end{minipage}
    \hfill
    \begin{minipage}{0.32\textwidth}
        \centering
        \includegraphics[width=\linewidth]{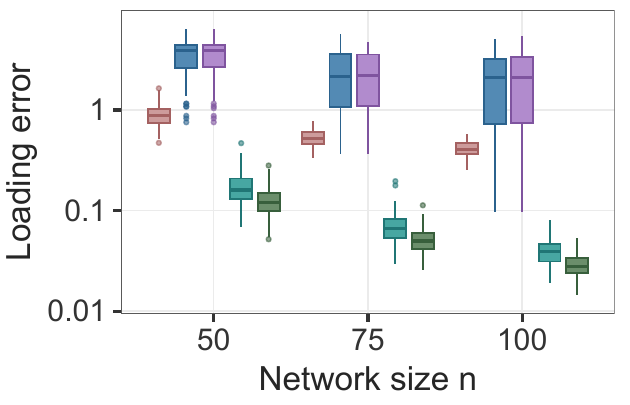}
        \subcaption{Poisson hypernetwork}
    \end{minipage}
    \hfill
    \begin{minipage}{0.32\textwidth}
        \centering
        \includegraphics[width=\linewidth]{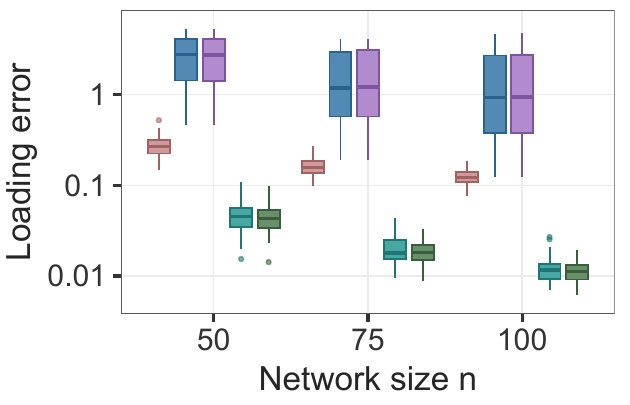}
        \subcaption{Beta hypernetwork}
    \end{minipage}
    \caption{Experiment~3: Estimation of a second-order hypernetwork from its own observations (HLW, Single SORHA) or together with a third-order hypernetwork (Joint PGD, Two-step, Joint SORHA). (a)--(c) Relative Frobenius errors of the second-order tensor. (d)--(f) Loading-space errors $\sum_{k=1}^{2}\|\widehat{\bm\Pi}_k-\bm\Pi_k^*\|_\F^2$ on logarithmic vertical axes.}
    \label{fig:exp5}
\end{figure}

For Experiment~1, Figure~\ref{fig:exp3} reports the summed relative Frobenius errors of the second- and third-order parameter tensors under joint estimation. Joint SORHA has the smallest average error in all nine settings (Table~\ref{tab:boxplot-exp3} in Appendix~\ref{sec:simulation-boxplot-summaries}). Its average error is 41\% to 68\% smaller than that of Joint PGD, which shows the gain from the attributes. HLW and Single SORHA, whose errors are nearly identical, reduce the error of the sieve GLM by 40\% to 47\% through the low-rank structure. Joint SORHA reduces their error by a further 16\% to 19\% through the coupling, and it improves on the two-step method by 5\% to 15\%. These gains agree with Theorem~\ref{Thm3:Joint_m1_m2} and Corollary~\ref{cor:CouplingBenefit}.

For Experiment~2, Figure~\ref{fig:exp4} tracks the third-order tensor error under joint estimation with $n=100$. Joint SORHA starts from a much smaller error, owing to its sieve-projected initial value, and stabilizes within about 100 iterations. Joint PGD needs up to several thousand iterations, and its final squared error is several times larger. This agrees with the geometric decay of the optimization error in Theorem~\ref{Thm3:Joint_m1_m2}.

Experiment~3 concerns the main message of Section~\ref{S3.3:Coupling}, the benefit of cross-order coupling. Figures~\ref{fig:exp5}(a)--(c) show that Joint SORHA reduces the relative Frobenius error of HLW and Single SORHA, which use the second-order hypernetwork alone, by 35\% to 39\%. The gain for the shared loading spaces in Figures~\ref{fig:exp5}(d)--(f) is much larger. The error of Joint SORHA is smaller than that of Single SORHA by a factor of 12 to 139, which increases with $n$ (Tables~\ref{tab:boxplot-exp5-tensor} and~\ref{tab:boxplot-exp5-loading}). This agrees with Corollary~\ref{Thm5:AdvantageOfJoint} and Theorem~\ref{cor:NG:separation}, by which the shared loading spaces are estimated with the accuracy of the higher-order hypernetwork, and with the improvement for the lower-order tensor in Corollary~\ref{cor:CouplingBenefit}. The two-step method recovers most of this gain, and Joint SORHA improves on it in all settings.

\FloatBarrier
\Needspace{10\baselineskip}
\section{Empirical Analysis: Forecasting Scoring Partnerships in the NHL}
\label{sec:nhl-forecast}

An assisted goal in ice hockey reflects a collaboration among teammates.
We model these collaborations in the National Hockey League (NHL) as
directed hypernetworks of different orders, with each skater on a team
as a node. When $i$ scores with a single assist from $j$, we record the
second-order directed edge $(i,j)$. When $i$ scores with assists credited
to $j$ and $k$, in that order, we record the third-order directed
hyperedge $(i,j,k)$. Can two-assist goals help us predict which pairs will combine for
a one-assist goal later in the season? We examine how much we gain
by retaining all three roles when we fit the model.

We use three SportsDataverse datasets, namely the \href{https://github.com/sportsdataverse/sportsdataverse-data/releases/tag/nhl_scoring}{NHL scoring summaries},
the \href{https://github.com/sportsdataverse/sportsdataverse-data/releases/tag/nhl_skater_boxscores}{skater box scores} and
the \href{https://github.com/sportsdataverse/sportsdataverse-data/releases/tag/nhl_goalie_boxscores}{goaltender box scores}, together with
the \href{https://www.nhl.com/gamecenter/edm-vs-van/2023/10/11/2023020009}{NHL Gamecenter} and player game logs from \href{https://moneypuck.com/data.htm}{MoneyPuck.com}.
Our main sample covers all 32 teams and 2,624 regular-season games
in 2024--25 and 2025--26, that is, 64 team-seasons of 82 games each. Of the 15,987 goals scored in regulation
or overtime, 2,885 had one assist and 12,083 had two.
Appendices~\ref{app:nhl-data} and~\ref{app:nhl-opportunities} describe the source files, rosters and nodal attributes.
We fit each method separately to the first 41 regular-season games of each team-season, its first half, and predict the ordered pairs for one-assist goals in games 42--82, its second half.

The skaters with positive ice time in the first half form the node set $\mathcal V$ for both halves. Since up to two teammates can earn assists on a goal, we construct two binary directed hypernetworks on $\mathcal V$ for each half $w\in\{1,2\}$. For distinct skaters, $\mathcal Y^{(2)}_{ij,w}$ indicates whether $i$ scored at least once with the sole assist credited to $j$, and $\mathcal Y^{(3)}_{ijk,w}$ whether $i$ scored at least once with primary and secondary assists credited to $j$ and $k$, respectively. For $m=2,3$, the observation set is
$
 \Omega_m^{\mathrm{NHL}}=
 \{(i_1,\ldots,i_m)\in\mathcal V^m:
 i_a\ne i_b\ \text{for every }a<b\}.
$
We use these sets to compute densities, likelihoods and gradients.
For $n=|\mathcal V|$, they contain $n(n-1)$ pairs and $n(n-1)(n-2)$
triples. Roster sizes range from 21 to 34, with a median of 26.
In the first halves of the 64 team-seasons, 2.95\% of eligible pairs and 0.52\% of
eligible triples were observed. We study finite-sample prediction
in these small, sparse networks.

We fit the Bernoulli model of Section~\ref{sec:Initialization:Binary}
to the first-half networks. For $\mathcal M=\{2,3\}$, the fitted
tensors in~\eqref{eq:FullModelSetting} take the form
$
 \mathcal X^{(2)}=\mathbf A_1\mathcal S^{(2)}\mathbf A_2^\top,
$
and
$
 \mathcal X^{(3)}=\mathcal S^{(3)}\times_1\mathbf A_1
                \times_2\mathbf A_2\times_3\mathbf A_3 .
$
Two-assist goals inform the scorer and first-assist loadings shared
by both orders. For $(i,j)\in\Omega_2^{\mathrm{NHL}}$, we predict
$\mathcal Y^{(2)}_{ij,2}$ by
$\widehat p^{(2)}_{ij}=\sigma(\mathcal X^{(2,T)}_{ij})$.
The attributes $\bm Z$ record each skater's position, ice time and shooting opportunities; see Appendix~\ref{app:nhl-opportunities}.

Table~\ref{tab:nhl-results} compares eight methods, with the orders used in parentheses. SORHA (2) applies Algorithm~\ref{alg:SievePGD1dim} to the dyadic network, and Joint SORHA (2+3) applies Algorithm~\ref{Alg:JointPGD} to both orders. To fully separate the benefits of hypernetwork modeling, we consider a binary projection (BP), which records whether
$i$ scored with primary assister $j$ on any first-half two-assist goal,
$
 \widetilde Y_{ij}=\max_{k\in\mathcal V\setminus\{i,j\}}
 \mathcal Y^{(3)}_{ijk,1}$, $ i\ne j.$
SORHA (2) with BP fits the one-assist matrix and $\widetilde{\mathbf Y}$ jointly by sieve-projected gradient descent with shared loadings, and thus ignores the second assister.

The other five methods are benchmarks. Element-wise shrinks each first-half pair indicator toward the team's pair density. PGD (2) and Joint PGD (2+3) have unrestricted loadings and fit the dyadic network alone and both orders, respectively. HLW (2) fits the dyadic network by the method of \citet{hu2022generalized}, with the attributes as features and bounded logits. JLE (2+3) is the joint link embedding of \citet{yuan2023high}, which uses both orders but no attributes; we adapt it to ordered roles. All tuning parameters are selected on the three preceding seasons; see Appendix~\ref{app:nhl-tuning}.

To evaluate the methods, we average four scores over the 64 main team-seasons: the log loss and the Brier score, for which lower is better, and the average precision (AP) and ROC-AUC, for which higher is better (Appendix~\ref{app:nhl-scores}). To assess whether the gains are statistically significant, we average the difference between two methods over both seasons within each team and apply a two-sided paired $t$ test across the 32 teams.

\begin{table}[H] 
\centering
\caption{Pair forecasts for one-assist goals in 2024--25 and 2025--26.}
\label{tab:nhl-results}
\footnotesize\renewcommand{\arraystretch}{1.18}\setlength{\tabcolsep}{2pt}
\begin{tabular*}{\linewidth}{@{\extracolsep{\fill}}lrrrr@{}}
\toprule
Method & Log loss $\downarrow$ & Brier $\downarrow$ & AP (\%) $\uparrow$ & ROC-AUC $\uparrow$ \\
\midrule
\multicolumn{5}{@{}l}{\textit{A. Mean scores across 64 team-seasons}}\\
Element-wise & 125.996 & 27.282 & 4.60 & 0.5521 \\
PGD (2) & 121.961 & 26.928 & 10.08 & 0.7117 \\
JLE (2+3) & 120.277 & 26.835 & 12.78 & 0.7290 \\
Joint PGD (2+3) & 114.977 & 26.916 & 14.90 & 0.7796 \\
HLW (2) & 111.247 & 26.060 & 16.56 & 0.7972 \\
SORHA (2) & 110.262 & 25.956 & 16.84 & 0.8029 \\
SORHA (2) with BP & 109.204 & 25.956 & 17.74 & 0.8123 \\
\textbf{Joint SORHA (2+3)} & \textbf{107.966} & \textbf{25.781} & \textbf{18.06} & \textbf{0.8199} \\
\midrule
\multicolumn{5}{@{}l}{\textit{B. Mean paired gains of the second method over the first (standard errors in parentheses)}}\\
Element-wise to PGD (2) & 4.034 (0.565)\textsuperscript{***} & 0.354 (0.080)\textsuperscript{***} & 5.48 (0.64)\textsuperscript{***} & 0.1597 (0.0061)\textsuperscript{***} \\
PGD (2) to SORHA (2) & 11.699 (1.015)\textsuperscript{***} & 0.972 (0.144)\textsuperscript{***} & 6.76 (0.73)\textsuperscript{***} & 0.0911 (0.0072)\textsuperscript{***} \\
SORHA (2) to Joint SORHA & 2.296 (0.439)\textsuperscript{***} & 0.175 (0.062)\textsuperscript{**\phantom{*}} & 1.21 (0.43)\textsuperscript{**\phantom{*}} & 0.0171 (0.0032)\textsuperscript{***} \\
SORHA (2) with BP to Joint SORHA & 1.239 (0.291)\textsuperscript{***} & 0.175 (0.048)\textsuperscript{***} & 0.32 (0.28)\textsuperscript{\phantom{***}} & 0.0077 (0.0018)\textsuperscript{***} \\
\bottomrule
\end{tabular*}
\par\smallskip
\begin{minipage}{\linewidth}\footnotesize
The two losses are multiplied by $10^3$. A positive gain favors the second method. Stars denote the significance of the two-sided paired $t$ tests of each score with 31 degrees of freedom ($^{*}p<0.05$, $^{**}p<0.01$, $^{***}p<0.001$).
\end{minipage}
\end{table}

Table~\ref{tab:nhl-results} leads to three findings, which mirror the simulations. First, PGD (2) improves on element-wise estimation by exploiting the low-rank factor structure. Second, SORHA (2) improves on PGD (2) by restricting the loading spaces to the sieve constructed from the skaters' positions, ice time and shooting opportunities. HLW (2), which uses the same attributes, performs similarly, and both outperform Joint PGD and JLE, which use both orders without attributes. Third, Joint SORHA uses two-assist goals to estimate the scorer and first-assist loadings shared by both orders, and attains the best value of all four scores. By Panel~B, its gains over SORHA (2) are significant for all four scores. Although the binary projection recovers part of this gain from higher-order interactions, the joint modeling of hypernetworks retains the full information from triples, and its further gains are significant except for AP.

\section{Discussion}
\label{S6:Conclusion&Discussion}
This paper introduces SORHA, a semi-parametric model for weighted directed hypernetworks of multiple orders on a common set of nodes. Nodal heterogeneity is captured by loadings that are smooth functions of the nodal attributes, and hypernetworks of different orders are coupled through shared loadings. The key message is that these two ingredients provide distinct and complementary gains. The attributes reduce the dimension of the loadings from the number of nodes to the sieve dimension, even for a single hypernetwork. The coupling lets the higher-order hypernetwork improve the estimation of the lower-order one beyond what the lower-order observations alone allow. The Bernoulli, Poisson, and Beta hypernetworks illustrate the generality of the framework. A new type of weights requires only a loss that satisfies Assumption~\ref{RCG} and an initial value that meets the requirements of Theorem~\ref{Thm3:Joint_m1_m2}.

Several directions warrant further study. First, the current theory works in a dense regime, with signal strengths that may vary across the hypernetworks and can be viewed, to some extent, as sparsity parameters. A more direct extension to sparse hypernetworks is of interest. Second, the ranks and the sieve dimensions are treated as given, and data-driven choices are needed in practice. Third, it is important to quantify the uncertainty of the estimated loadings and latent tensors, and to extend SORHA to hypernetworks that evolve over time or are only partially observed. We leave these problems for future research.

\FloatBarrier

\clearpage
\appendix
\titleformat{\section}{\normalfont\fontsize{14}{17.5}\selectfont\bfseries\raggedright}{Appendix~\thesection}{.6em}{}
\setcounter{algorithm}{0}
\setcounter{equation}{0}
\setcounter{figure}{0}
\setcounter{table}{0}
\setcounter{proposition}{0}
\renewcommand{\thealgorithm}{S\arabic{algorithm}}
\renewcommand{\theequation}{S\arabic{equation}}
\renewcommand{\thefigure}{S\arabic{figure}}
\renewcommand{\thetable}{S\arabic{table}}
\renewcommand{\theproposition}{S\arabic{proposition}}
\bibpunct{(}{)}{,}{a}{}{,}

\phantomsection
\section*{Appendices}
\addcontentsline{toc}{section}{Appendices}

\noindent{\textbf{Notation.}}
For a random variable $X$, the sub-exponential norm and the sub-Gaussian norm are $\|X\|_{\psi_1} = \inf \{ t > 0 : \mathbb{E}\exp(|X|/t) \le 2 \}$ and $\|X\|_{\psi_2} = \inf \{ t > 0 : \mathbb{E}\exp(X^2/t^2) \le 2 \}$, respectively. We write $a\wedge b=\min(a,b)$ and $a\vee b=\max(a,b)$. The norm $\|\cdot\|_2$ denotes the Euclidean norm of a vector and the spectral norm of a matrix; in the RCG condition it is applied to tensors and coincides with $\|\cdot\|_\F$. For a function $f$, $\|f\|_\infty$ denotes its supremum norm. For a matrix $\mathbf A$, $\|\mathbf A\|_*=\sum_k\sigma_k(\mathbf A)$ is the nuclear norm, $\sigma_{\min}(\mathbf A)$ the smallest singular value, $\operatorname{tr}(\mathbf A)$ the trace, and $\col(\mathbf A)$ the column space. For symmetric matrices $\mathbf A$ and $\mathbf B$, $\mathbf A\preceq\mathbf B$ means that $\mathbf B-\mathbf A$ is positive semidefinite. Let $\mathbb{O}_{p,r} = \{\mathbf{A} \in \mathbb{R}^{p \times r} : \mathbf{A}^\top \mathbf{A} = \mathbf{I}_r \}$ be the set of $p\times r$ matrices with orthonormal columns, where $\mathbf{I}_r$ is the $r\times r$ identity matrix. We also write $\mathbb O_{r\times r}$ or $\mathbb O(r)$ for $\mathbb O_{r,r}$. We use $\otimes$ for the Kronecker product of matrices, and write $\bigotimes_{j\ne k}\mathbf A_j=\mathbf A_m\otimes\cdots\otimes\mathbf A_{k+1}\otimes\mathbf A_{k-1}\otimes\cdots\otimes\mathbf A_1$. For a tensor $\mathcal T$ of order $m$, let $\rank_k(\mathcal T)=\rank\{\mathcal M_k(\mathcal T)\}$. The constraint $\rank_{\mathrm{tc}}(\mathcal T)\preceq(r_1,\ldots,r_m)$, also written with $\le$, means that $\rank_k(\mathcal T)\le r_k$ for all $k\le m$.

\section{Details of the Regularity Conditions}
\label{app:SamplingFamily}
This appendix defines the quantities in Assumption~\ref{as:SamplingFamily} and Theorem~\ref{cor:NG:separation} of the main paper. For $m\in\mathcal M$, let
\[
D_{m,P}=\prod_{k\le m}r_k+\sum_{k\le m}J_kr_k,\qquad
\pi_m=\prod_{k\le m}\max_{i\le n}(\mathbf P_k)_{ii}.
\]
Here $D_{m,P}$ is the number of parameters of the fitted order-$m$ model, that is, the entries of the core and of the sieve coefficients, and $\pi_m$ is the product of the largest leverage scores of the sieve projections. Let $h_m(x)$ denote the mean of the initialization pseudo-observation of order $m$ when the latent parameter equals $x$. For the Bernoulli, Poisson, and Beta hypernetworks of Section~\ref{S4:Initialization} of the main paper, $h_m$ equals $h_{\mathrm B}$, $h_{\mathrm P,I}$ and $\sigma$, respectively. With the constants $C_{\mathrm{init}}$ and $C_\xi$ of Assumption~\ref{as:SamplingFamily}, the envelopes are
\begin{align}
B_0(u)&=C_{\mathrm{init}}\sum_{m\in\mathcal M}\Bigl\{\prod_{k\le m}J_k+u
+\|(\mathcal I-\Proj)h_m(\mathcal X_J^{(m)*})\|_\F^2
+\|\mathcal X_J^{(m)*}-\mathcal X^{(m)*}\|_\F^2\Bigr\},\label{eq:app:B0}\\
v_m(u)&=C_\xi\bigl\{D_{m,P}+u+\pi_m(D_{m,P}+u)^2
+\|\mathcal X_J^{(m)*}-\mathcal X^{(m)*}\|_\F^2\bigr\}.\label{eq:app:vm}
\end{align}
The core score is the score of the lower-order loss restricted to the projected loading spaces,
\[
\zeta_{m_1,\mathrm{core}}
=\bigl\|\nabla\mathcal L^{(m_1)}(\mathcal X_J^{(m_1)*})
\times_1\mathbf U_1^{*\top}\cdots\times_{m_1}\mathbf U_{m_1}^{*\top}\bigr\|_\F,
\]
where the columns of $\mathbf U_k^*\in \mathbb R^{n\times r_k}$ form an orthonormal basis of the column space of $\mathbf P_k\mathbf A_k^*$. Assumption~\ref{as:SamplingFamily}(iii) requires
\begin{equation}\label{eq:app:core}
\mathbb E\,\zeta_{m_1,\mathrm{core}}^2
\le C_\xi\Bigl\{\prod_{k\le m_1}r_k
+\|\mathcal X_J^{(m_1)*}-\mathcal X^{(m_1)*}\|_\F^2\Bigr\}.
\end{equation}
Since the loading spaces are fixed in $\zeta_{m_1,\mathrm{core}}$, this bound involves the dimension $\prod_{k\le m_1}r_k$ of the core in place of $D_{m_1,P}$. Under the conditions of Theorem~\ref{cor:NG:separation} of the main paper, we have $D_{m,P}\asymp J$ and $\pi_m\le C(J/n)^m$, so that the envelopes reduce to $B_0(u)\le C\{J^{m_2}+n^{m_2}J^{-\tau}+u\}$ and $v_m(u)\le C\{J+u+(J/n)^m(J+u)^2+n^mJ^{-\tau}\}$.

\FloatBarrier
\section{Single Hypernetwork Initializations}
\label{Ssec1:SHI}
This appendix gives the single hypernetwork counterparts of the results in Section~\ref{S4:Initialization} of the main paper. For Bernoulli, Poisson, and Beta hypernetworks under model~\eqref{eq:FullModelSetting}, we verify Assumption~\ref{RCG}, construct initial values that satisfy the requirements of Theorem~\ref{Thm1:LocalConvergence}, and derive the resulting error bounds of the estimator in Algorithm~\ref{alg:SievePGD1dim}. We consider one hypernetwork of order $m$ and suppress the order index, as in Algorithm~\ref{alg:SievePGD1dim}. Thus $\mathcal X_J^*=\Proj(\mathcal X^*)$, and $\bar\lambda$, $\kappa$, $\alpha$ and $\beta$ stand for $\bar\lambda_m$, $\kappa_m$, $\alpha_m$ and $\beta_m$. As in the main paper, probabilities are conditional on the nodal attributes and the latent parameters, and the entries of the observed tensor with $i_1=\cdots=i_m$ are set to zero.

The losses are those of Section~\ref{S4:Initialization} of the main paper, namely the negative log-likelihoods for the Bernoulli and Poisson models and the logistic quasi-loss for the Beta model. By Propositions~\ref{Prop:logisticRCGLipz}--\ref{Prop:BetaRCGLipz} below with $r=2$, they satisfy Assumption~\ref{RCG} on $\mathcal C=\{\mathcal X:\|\mathcal X\|_\infty\le U+2\}$, where $U>0$ is a constant bounding the entries of $\mathcal X^*$ and $\mathcal X_J^*$. This is the domain $\mathcal C_m$ of the main paper, and we use it throughout. The three initializers follow the steps of the joint initializers. The observations are transformed into bounded pseudo-observations with mean $h(\mathcal X^*_\omega)$, $\omega\in\Omega_m$, where $h$ equals $h_{\mathrm B}$, $h_{\mathrm P,I}$ and $\sigma$ for the three models. The resulting tensor is projected onto the sieve space, $h^{-1}$ is applied entrywise after truncation, and the result is projected again. The only difference lies in the last step, where JointHOSVD is replaced by the Higher-order Singular Value Decomposition (HOSVD) in Algorithm~\ref{Alg:HOSVD}. It extracts the leading left singular vectors of each mode unfolding and then projects the input tensor onto the resulting loading spaces to obtain its core. If fewer than $r_k$ singular values of an unfolding are nonzero, the remaining singular vectors are chosen in the column space of $\mathbf P_k$, which is possible since $r_k\le J_k$. We refer to this convention as the SVD completion. The rescaled initial value then satisfies~\eqref{eq:BalancedInit} for every realization of the data.

\begin{algorithm}[H]
\caption{Higher-order Singular Value Decomposition (HOSVD)}
\label{Alg:HOSVD}
\begin{algorithmic}
\Require Input tensor $\mathcal{Y} \in \mathbb{R}^{p_1 \times \cdots \times p_m}$, Tucker rank $(r_1, \cdots, r_m)$
\State $\mathbf{A}_k = \mathrm{SVD}_{r_k} (\mathcal{M}_k(\mathcal{Y})), \quad \text{for } k = 1,\cdots, m$
\State $\mathcal{S} = \llbracket \mathcal{Y}; \mathbf{A}_1^\top, \cdots, \mathbf{A}_m^\top \rrbracket$
\State \textbf{return} $(\mathcal{S}, \mathbf{A}_1, \cdots, \mathbf{A}_m)$
\end{algorithmic}
\end{algorithm}

As in the main paper, two approximation errors appear in the initialization bounds. The first, $\|(\mathcal I-\Proj)\mathcal X^*\|_\F$, is controlled by Assumption~\ref{as:Smoothsieve}. The second, $\|(\mathcal I-\Proj)h(\mathcal X_J^*)\|_\F$, is controlled by the approximation condition~\eqref{eq:app:mean-approx} of the main paper.

\subsection{Bernoulli Hypernetworks}
For binary hyperedge weights, the off-diagonal observations satisfy
\[
\mathcal{Y}_\omega\sim\mathrm{Bernoulli}\{\sigma(\mathcal X_\omega^*)\},\qquad
\sigma(x)=e^x/(1+e^x).
\]
The loss is the negative log-likelihood. The following proposition gives its curvature constants.

\begin{proposition}[RCG and Lipschitz Conditions for Bernoulli Hypernetworks]
\label{Prop:logisticRCGLipz}
Let the true parameter tensor $\mathcal X^*$ satisfy $\|\mathcal X^*\|_\infty\le U$ and let $B=U+r$ for a constant $r>0$. On the bounded domain $\mathcal C=\{\mathcal X:\|\mathcal X\|_\infty\le B\}$, the Bernoulli negative log-likelihood $\mathcal L(\mathcal X)=\sum_\omega[-\mathcal{Y}_\omega\mathcal X_\omega +\log(1+e^{\mathcal X_\omega})]$ satisfies $\mathrm{RCG}(\alpha,\beta,\mathcal C)$ with
\[
m_{\mathrm{sc}}=\frac{e^{-B}}{(1+e^{-B})^2},\qquad
M_{\mathrm{sm}}=\frac14,\qquad
\alpha=\frac{m_{\mathrm{sc}}M_{\mathrm{sm}}}
{m_{\mathrm{sc}}+M_{\mathrm{sm}}},\qquad
\beta=\frac1{m_{\mathrm{sc}}+M_{\mathrm{sm}}}.
\]
Its gradient is Lipschitz on $\mathcal C$ with $\gamma=1/4$.
\end{proposition}

Algorithm~\ref{Alg:InitializationBinary} is the single hypernetwork version of Algorithm~\ref{Alg:JointInitBinary} in Appendix~\ref{Ssec2:JHI}. The pseudo-observation equals $\log 3$ if $\mathcal Y_\omega=1$ and $-\log 3$ otherwise, so that $h=h_{\mathrm B}$ with $h_{\mathrm B}(x)=\log(3)\tanh(x/2)$.

\begin{algorithm}[H]
\caption{Initialization for Bernoulli Hypernetworks}
\label{Alg:InitializationBinary}
\begin{algorithmic}[1]
\Require  Binary observation tensor $\mathcal{Y} \in \{0, 1\}^{n^m}$,  $\{\mathbf{P}_k\}_{k=1}^m$,  $(r_1, \dots, r_m)$ with $r_k\le J_k$, $b$,  $U$.
\State Construct the pseudo-observation tensor $\tilde{\mathcal{X}}$ with entries:
$$ \tilde{\mathcal X}_{\omega} = \log \left( \frac{\mathcal{Y}_{\omega} + 0.5}{1.5 - \mathcal{Y}_{\omega}} \right), \quad \text{for all } \omega\in[n]^m.$$
\State Project onto the sieve space:
$$ \tilde{\mathcal{X}}_{\mathrm{proj}} = \tilde{\mathcal{X}} \times_1 \mathbf{P}_1 \times_2 \mathbf{P}_2 \cdots \times_m \mathbf{P}_m $$
\State  Compute $\check{\mathcal X}_{\mathrm{proj}}=f_U(\tilde{\mathcal X}_{\mathrm{proj}})\times_1\mathbf P_1\cdots\times_m\mathbf P_m$, where $f_U(u)=\log\!\left\{\frac{\log(3)+\bar u}{\log(3)-\bar u}\right\}$ and $\bar u=\max\{-\log(3)\tanh(U/2),\min\{u,\log(3)\tanh(U/2)\}\}$.
\State Perform HOSVD (Algorithm~\ref{Alg:HOSVD}):
$$ (\tilde{\mathcal{S}}, \tilde{\mathbf{A}}_1, \dots, \tilde{\mathbf{A}}_m) = \operatorname{HOSVD} \left( \check{\mathcal{X}}_{\mathrm{proj}}, (r_1, \dots, r_m) \right). $$
\State  Align factors: $\mathbf{A}_k^{(0)} = b\tilde{\mathbf{A}}_k$ for all $k \in[m]$; $\mathcal{S}^{(0)} = \tilde{\mathcal{S}} / b^m$
\State \textbf{return} $\mathcal{X}^{(0)} = \llbracket \mathcal{S}^{(0)}; \mathbf{A}_1^{(0)}, \dots, \mathbf{A}_m^{(0)} \rrbracket$, along with components $(\mathcal{S}^{(0)}, \{\mathbf{A}_k^{(0)}\}_{k=1}^m)$.
\end{algorithmic}
\end{algorithm}

The following theorem bounds the error of this initial value.

\begin{theorem}[Single Bernoulli Initialization Error]
\label{Thm:InitializationBinary}
Consider the Bernoulli hypernetwork above under model~\eqref{eq:FullModelSetting}. For a positive constant $U$, assume $r_k\le J_k$ and
$\max\{\|\mathcal X^*\|_\infty,\allowbreak\|\mathcal X_J^*\|_\infty\}\le U$.
For every $u\ge0$, the initial value $\mathcal X^{(0)}$ returned by Algorithm~\ref{Alg:InitializationBinary} satisfies, with probability at least $1-e^{-u}$,
\begin{align*}
&\max\Big\{\|\mathcal X^{(0)}-\mathcal X^*\|_\F^2,\ \|\mathcal X^{(0)}-\Proj(\mathcal X^*)\|_\F^2\Big\}\\*
&\le C_{m,U}\Big\{\prod_{k\le m}J_k+u +\|(\mathcal I-\Proj)h_{\mathrm B}(\mathcal X_J^*)\|_\F^2
+\|(\mathcal I-\Proj)\mathcal X^*\|_\F^2\Big\},
\end{align*}
where $C_{m,U}$ is a constant depending only on $m$ and $U$. Moreover, the factors satisfy~\eqref{eq:BalancedInit}.
\end{theorem}

As in Theorem~\ref{Thm:JointInitBinary} of the main paper, $\prod_{k\le m}J_k$ is the dimension of the sieve space, which bounds the projected noise. The following corollary shows when this bound meets the initialization requirement of Theorem~\ref{Thm1:LocalConvergence}.

\begin{corollary}[Sufficiency of Single Bernoulli Initialization]
\label{rmk:binary_init}
Under the conditions of Theorem~\ref{Thm:InitializationBinary}, suppose Assumptions~\ref{as:SieveIdentify}--\ref{as:Smoothsieve} hold with $C_{\mathrm{bias}}^2r_kJ_k^{-\tau}\le1/2$, and the inequality in~\eqref{eq:app:mean-approx} of the main paper holds with $h_m=h_{\mathrm B}$. Suppose $\kappa$ is bounded. Then, whenever
\begin{equation}
\prod_{k\le m}J_k+n^m\sum_{k\le m}J_k^{-\tau} +C_{\mathrm{bias}}^2\bar\lambda^2\sum_{k\le m}r_kJ_k^{-\tau}
\le c\,\frac{\alpha\beta\bar\lambda^2}{\kappa^4}
\label{eq:binary_suff_updated}
\end{equation}
for a sufficiently small constant $c>0$, the output of Algorithm~\ref{Alg:InitializationBinary} with $b=\bar\lambda^{1/(m+1)}$ satisfies the initialization requirements of Theorem~\ref{Thm1:LocalConvergence} with probability at least $1-\exp(-\prod_{k\le m}J_k)$.
\end{corollary}

In contrast to condition~\eqref{eq:joint_binary_suff} of the main paper, the right-hand side of~\eqref{eq:binary_suff_updated} involves the signal strength $\bar\lambda$ of the hypernetwork itself. For illustration, consider the balanced case of Section~\ref{sec:Initialization:Binary} of the main paper, with fixed ranks, $\bar\lambda^2\asymp n^m$, $J_k\asymp n^\varsigma$ and $\max_i(\mathbf P_k)_{ii}\lesssim J_k/n$. The two sides of~\eqref{eq:binary_suff_updated} are then of order $n^{m\varsigma}+n^{m-\tau\varsigma}$ and $n^m$, so that~\eqref{eq:binary_suff_updated} holds for all sufficiently large $n$ whenever $0<\varsigma<1$.

The following theorem gives the error bound for the single hypernetwork estimator.

\begin{theorem}[Single Bernoulli Estimation Error]
\label{thm:bernoulli_final}
Suppose the conditions of Corollary~\ref{rmk:binary_init} hold, including~\eqref{eq:binary_suff_updated}. Run Algorithm~\ref{alg:SievePGD1dim} from the output of Algorithm~\ref{Alg:InitializationBinary} with the tuning of Theorem~\ref{Thm1:LocalConvergence}. Then, with probability at least $1-3\exp(-\min_{k\le m}J_k)$, the following holds. If $\mathcal X^{(t)}\in\mathcal C$ for all $t\ge0$, then for all $T\ge C_0\frac{\kappa^2}{\eta_0\alpha\beta}\log(2+\kappa^2\bar\lambda^2)$,
\begin{align*}
\|\mathcal X^{(T)}-\mathcal X^*\|_\F^2
\le C\Big\{\prod_{k\le m}r_k+\sum_{k\le m}J_kr_k+C_{\mathrm{bias}}^2\bar\lambda^2\sum_{k\le m}r_kJ_k^{-\tau}\Big\},
\end{align*}
where $C,C_0>0$ are constants.
\end{theorem}

Theorem~\ref{thm:bernoulli_final} is the single hypernetwork counterpart of Theorem~\ref{Thm:JointFinalBinary} of the main paper. The error is of the order of the number of fitted parameters, $\prod_{k\le m}r_k+\sum_{k\le m}J_kr_k$, plus the sieve approximation error of the loadings. No separate signal condition is needed, since~\eqref{eq:binary_suff_updated} implies that of Theorem~\ref{Thm1:LocalConvergence} on the event of the theorem. The condition on the iterates is that of Theorem~\ref{Thm1:LocalConvergence}. The proof gives an explicit condition under which it holds on the event of the theorem. In the balanced case, this condition is satisfied for all sufficiently large $n$ when $\tau>m$ and $0<\varsigma<1/2$. The bound is then of order $n^\varsigma+n^{m-\tau\varsigma}=o(n^m)$ for $T\ge C\log n$, so that the average squared entrywise error vanishes.

\subsection{Poisson Hypernetworks}
For count-valued hyperedge weights, the off-diagonal observations satisfy
\[
\mathcal{Y}_\omega\sim\mathrm{Poisson}\{I\exp(\mathcal X_\omega^*)\},
\]
where $I>0$ is a fixed intensity parameter. The loss is the negative log-likelihood, with the following curvature constants.

\begin{proposition}[RCG and Lipschitz Conditions for Poisson Hypernetworks]
\label{Prop:PoissonRCGLipz}
Let the true parameter tensor $\mathcal{X}^*$ satisfy $\|\mathcal{X}^*\|_\infty \leq U$ for a constant $U > 0$, and let $B=U+r$ for a constant $r>0$. For a given intensity $I > 0$ on the domain $\mathcal{C} = \{\mathcal{X} : \|\mathcal{X}\|_\infty \leq B\}$, the negative log-likelihood loss $\mathcal{L}(\mathcal{X})=\sum_\omega\bigl(-\mathcal{Y}_\omega\mathcal{X}_\omega+I\,\exp(\mathcal{X}_\omega)\bigr)$ of Poisson hypernetworks satisfies the $\mathrm{RCG}(\alpha, \beta, \mathcal{C})$ condition with
    \[
    \alpha = \frac{I}{e^{-B} + e^{B}}, \qquad \beta = \frac{1}{I(e^{-B} + e^{B})}.
    \]
The gradient $\nabla\mathcal{L}$ is Lipschitz continuous on $\mathcal C$ with Lipschitz constant $\gamma=Ie^{B}$.
\end{proposition}

Algorithm~\ref{Alg:PoissonInitialization} uses the bounded transform $1-e^{-\mathcal{Y}_\omega/I}$, whose conditional mean is $h_{\mathrm P,I}(x)=1-\exp(-c_Ie^x)$ with $c_I=I(1-e^{-1/I})$. Thus $h=h_{\mathrm P,I}$.

\begin{algorithm}[H]
\caption{Initialization for Poisson Hypernetworks}
\label{Alg:PoissonInitialization}
\begin{algorithmic}[1]
\Require Count observation tensor $\mathcal{Y} \in \mathbb{N}^{n^m}$, $\{\mathbf{P}_k\}_{k=1}^m$,  $(r_1, \dots, r_m)$ with $r_k\le J_k$, $b$, $U$, and $I>0$.
\State Construct the pseudo-observation tensor $\tilde{\mathcal X}$ with entries $\tilde{\mathcal X}_{\omega}=1-\exp(-\mathcal{Y}_\omega/I)$ for all $\omega\in[n]^m$.
\State Project onto the sieve space:
$$ \tilde{\mathcal{X}}_{\mathrm{proj}} = \tilde{\mathcal{X}} \times_1 \mathbf{P}_1 \times_2 \mathbf{P}_2 \cdots \times_m \mathbf{P}_m $$
\State Compute $\check{\mathcal X}_{\mathrm{proj}}=h_{\mathrm P,I}^{-1}(\bar{\mathcal X}_{\mathrm{proj}})\times_1\mathbf P_1\cdots\times_m\mathbf P_m$, where $\bar{\mathcal X}_{\mathrm{proj},\omega}=\max\{h_{\mathrm P,I}(-U),\min\{\tilde{\mathcal X}_{\mathrm{proj},\omega},h_{\mathrm P,I}(U)\}\}$ and $h_{\mathrm P,I}^{-1}(u)=\log\!\left\{\frac{-\log(1-u)}{c_I}\right\}$.
\State Perform HOSVD (Algorithm~\ref{Alg:HOSVD}):
$$ (\tilde{\mathcal{S}}, \tilde{\mathbf{A}}_1, \dots, \tilde{\mathbf{A}}_m) = \operatorname{HOSVD} \left( \check{\mathcal{X}}_{\mathrm{proj}}, (r_1, \dots, r_m) \right). $$
\State  Align factors: $\mathbf{A}_k^{(0)} = b\tilde{\mathbf{A}}_k$ for all $k \in[m]$; $\mathcal{S}^{(0)} = \tilde{\mathcal{S}} / b^m$
\State \textbf{return} $\mathcal{X}^{(0)} = \llbracket \mathcal{S}^{(0)}; \mathbf{A}_1^{(0)}, \dots, \mathbf{A}_m^{(0)} \rrbracket$, along with components $(\mathcal{S}^{(0)}, \{\mathbf{A}_k^{(0)}\}_{k=1}^m)$.
\end{algorithmic}
\end{algorithm}

The following theorem is the Poisson counterpart of Theorem~\ref{Thm:InitializationBinary}.

\begin{theorem}[Single Poisson Initialization Error]
\label{Thm:PoissonInitializationBound}
Consider the Poisson hypernetwork above under model~\eqref{eq:FullModelSetting} with fixed intensity $I>0$. For a positive constant $U$, assume $r_k\le J_k$ and
$\max\{\|\mathcal X^*\|_\infty,\allowbreak\|\mathcal X_J^*\|_\infty\}\le U$.
For every $u\ge0$, the initial value $\mathcal X^{(0)}$ returned by Algorithm~\ref{Alg:PoissonInitialization} satisfies, with probability at least $1-e^{-u}$,
\begin{align*}
&\max\Big\{\|\mathcal X^{(0)}-\mathcal X^*\|_\F^2,\ \|\mathcal X^{(0)}-\Proj(\mathcal X^*)\|_\F^2\Big\}\\*
&\le C_{m,U,I}\Big\{\prod_{k\le m}J_k+u  + \|(\mathcal I-\Proj)h_{\mathrm P,I}(\mathcal X_J^*)\|_\F^2 + \|(\mathcal I-\Proj)\mathcal X^*\|_\F^2\Big\},
\end{align*}
where $C_{m,U,I}$ is a constant depending only on $m$, $U$ and $I$. Moreover, the factors satisfy~\eqref{eq:BalancedInit}.
\end{theorem}

The following corollary shows when this bound meets the initialization requirement of Theorem~\ref{Thm1:LocalConvergence}.

\begin{corollary}[Sufficiency of Single Poisson Initialization]
\label{rmk:poisson_init}
Under the conditions of Theorem~\ref{Thm:PoissonInitializationBound}, suppose Assumptions~\ref{as:SieveIdentify}--\ref{as:Smoothsieve} hold with $C_{\mathrm{bias}}^2r_kJ_k^{-\tau}\le1/2$, and the inequality in~\eqref{eq:app:mean-approx} of the main paper holds with $h_m=h_{\mathrm P,I}$. Suppose $\kappa$ is bounded. Then, whenever
\begin{equation}
\prod_{k\le m}J_k+n^m\sum_{k\le m}J_k^{-\tau} + C_{\mathrm{bias}}^2\bar\lambda^2\sum_{k\le m}r_kJ_k^{-\tau}
\le c_I\frac{\alpha\beta\bar\lambda^2}{\kappa^4}
\label{eq:poisson_suff_updated}
\end{equation}
for a sufficiently small constant $c_I>0$, the output of Algorithm~\ref{Alg:PoissonInitialization} with $b=\bar\lambda^{1/(m+1)}$ satisfies the initialization requirements of Theorem~\ref{Thm1:LocalConvergence} with probability at least $1-\exp(-\prod_{k\le m}J_k)$.
\end{corollary}

\begin{theorem}[Single Poisson Estimation Error]
\label{thm:poisson_final}
Suppose the conditions of Corollary~\ref{rmk:poisson_init} hold, including~\eqref{eq:poisson_suff_updated}, and $\pi_m(\prod_{k\le m}r_k+\sum_{k\le m}J_kr_k)^2\le c_I\bar\lambda^2$, where $\pi_m=\prod_{k\le m}\max_{i\le n}(\mathbf P_k)_{ii}$. Then the statement of Theorem~\ref{thm:bernoulli_final} remains valid for Algorithm~\ref{alg:SievePGD1dim} started from the output of Algorithm~\ref{Alg:PoissonInitialization}, with the bound
\begin{align*}
\|\mathcal X^{(T)}-\mathcal X^*\|_\F^2
\le{}&C\Bigg\{\left(1+\frac1I\right)\prod_{k\le m}r_k+\frac1I\sum_{k\le m}J_kr_k\\*
&\quad+\frac{\pi_m}{I^2}\left(\prod_{k\le m}r_k+\sum_{k\le m}J_kr_k\right)^2 +C_{\mathrm{bias}}^2\bar\lambda^2\sum_{k\le m}r_kJ_k^{-\tau}\Bigg\},
\end{align*}
where $C>0$ is a constant.
\end{theorem}

The interpretation is the same as in Theorem~\ref{Thm:JointFinalPoisson} of the main paper. The terms involving the sieve dimensions decrease as $I$ grows. The term with $\pi_m$ is due to the unbounded Poisson counts, and the additional condition keeps it small relative to the signal. In the balanced case with fixed $I$, the bound is of order $1+n^\varsigma/I+n^{m-\tau\varsigma}=o(n^m)$.

\subsection{Beta Hypernetworks}
For continuous hyperedge weights in $(0,1)$, the off-diagonal observations satisfy
\[
\mathcal{Y}_\omega\sim\mathrm{Beta}\{\phi\mu_\omega,\phi(1-\mu_\omega)\},\qquad
\mu_\omega=\sigma(\mathcal X_\omega^*),\qquad \phi>0.
\]
As in Section~\ref{sec:Initialization:Beta} of the main paper, we use the logistic quasi-loss
$\mathcal L_Q(\mathcal X)=\sum_\omega\{\log(1+e^{\mathcal X_\omega})-\mathcal{Y}_\omega\mathcal X_\omega\}$, with the following curvature constants.

\begin{proposition} [RCG and Lipschitz Conditions for Beta Hypernetworks]
\label{Prop:BetaRCGLipz}
Let $\|\mathcal X^*\|_\infty\le U$. On the bounded domain $\mathcal C=\{\mathcal X:\|\mathcal X\|_\infty\le U+r\}$ with a constant $r>0$, the logistic quasi-loss defined in Section~\ref{sec:Initialization:Beta} of the main paper satisfies $\mathrm{RCG}(\alpha,\beta,\mathcal C)$ for positive constants $\alpha$ and $\beta$ depending only on $U+r$. Moreover,
\[
\nabla\mathcal L_Q(\mathcal X)=\sigma(\mathcal X)-\mathcal Y,
\qquad
\|\nabla\mathcal L_Q(\mathcal X_1)-\nabla\mathcal L_Q(\mathcal X_2)\|_\F
\le\frac14\|\mathcal X_1-\mathcal X_2\|_\F.
\]
\end{proposition}

Algorithm~\ref{Alg:BetaInitialization} projects the raw observations and applies a clipped logit calibration before HOSVD, so that $h=\sigma$.

\begin{algorithm}[H]
\caption{Initialization for Beta Hypernetworks}
\label{Alg:BetaInitialization}
\begin{algorithmic}[1]
\Require Weighted observation tensor $\mathcal{Y}$, $\{\mathbf{P}_k\}_{k=1}^m$,  $(r_1, \dots, r_m)$ with $r_k\le J_k$, $b$, $U$.
\State  Construct the bounded pseudo-observation tensor $\tilde{\mathcal X}$ with entries $\tilde{\mathcal X}_\omega=\mathcal{Y}_\omega$ for all $\omega\in[n]^m$.
\State Project onto the sieve space:
$$\tilde{\mathcal{X}}_{\mathrm{proj}} = \tilde{\mathcal{X}} \times_1 \mathbf{P}_1 \times_2 \cdots \times_m \mathbf{P}_m.$$
\State Compute $\check{\mathcal X}_{\mathrm{proj}}=g_U(\tilde{\mathcal X}_{\mathrm{proj}})\times_1\mathbf P_1\cdots\times_m\mathbf P_m$, where $g_U(u)=\log\{\bar u/(1-\bar u)\}$ and $\bar u=\max\{\sigma(-U),\min\{u,\sigma(U)\}\}$.
\State Perform HOSVD (Algorithm~\ref{Alg:HOSVD}):
$$(\tilde{\mathcal{S}}, \tilde{\mathbf{A}}_1, \dots, \tilde{\mathbf{A}}_m) = \operatorname{HOSVD}\!\left(\check{\mathcal{X}}_{\mathrm{proj}},\, (r_1, \dots, r_m)\right).$$
\State Align factors: $\mathbf{A}_k^{(0)} = b\,\tilde{\mathbf{A}}_k$ for all $k \in [m]$; $\mathcal{S}^{(0)} = \tilde{\mathcal{S}} / b^m$.
\State \textbf{return} $\mathcal{X}^{(0)} = \llbracket \mathcal{S}^{(0)}; \mathbf{A}_1^{(0)}, \dots, \mathbf{A}_m^{(0)} \rrbracket$, along with components $(\mathcal{S}^{(0)}, \{\mathbf{A}_k^{(0)}\}_{k=1}^m)$.
\end{algorithmic}
\end{algorithm}

The following theorem is the Beta counterpart of Theorem~\ref{Thm:InitializationBinary}.

\begin{theorem}[Single Beta Initialization Error]
\label{Thm:BetaInitializationBound}
Consider the Beta hypernetwork above under model~\eqref{eq:FullModelSetting} with fixed precision $\phi>0$. For a positive constant $U$, assume $r_k\le J_k$ and
$\max\{\|\mathcal X^*\|_\infty,\allowbreak\|\mathcal X_J^*\|_\infty\}\le U$.
For every $u\ge0$, the initial value $\mathcal X^{(0)}$ returned by Algorithm~\ref{Alg:BetaInitialization} satisfies, with probability at least $1-e^{-u}$,
\begin{align*}
&\max\Big\{\|\mathcal X^{(0)}-\mathcal X^*\|_\F^2,\ \|\mathcal X^{(0)}-\Proj(\mathcal X^*)\|_\F^2\Big\}\\*
&\le C_{m,U}\Big\{\frac{\prod_{k\le m}J_k+u}{\phi+1}+\min_{k\le m}J_k +\|(\mathcal I-\Proj)\sigma(\mathcal X_J^*)\|_\F^2
+\|(\mathcal I-\Proj)\mathcal X^*\|_\F^2\Big\},
\end{align*}
where $C_{m,U}$ is a constant depending only on $m$ and $U$. Moreover, the factors satisfy~\eqref{eq:BalancedInit}.
\end{theorem}

As in Theorem~\ref{Thm:JointInitBeta} of the main paper, the term $\min_{k\le m}J_k$ comes from the entries with $i_1=\cdots=i_m$, which are set to zero, and is not reduced by $\phi$. The following corollary shows when this bound meets the initialization requirement of Theorem~\ref{Thm1:LocalConvergence}.

\begin{corollary}[Sufficiency of Single Beta Initialization]
\label{Coro:beta_init}
Under the conditions of Theorem~\ref{Thm:BetaInitializationBound}, suppose Assumptions~\ref{as:SieveIdentify}--\ref{as:Smoothsieve} hold with $C_{\mathrm{bias}}^2r_kJ_k^{-\tau}\le1/2$, and the inequality in~\eqref{eq:app:mean-approx} of the main paper holds with $h_m=\sigma$. Suppose $\kappa$ is bounded. Then, whenever
\begin{equation}
\frac{\prod_{k\le m}J_k}{\phi+1}+\min_{k\le m}J_k+n^m\sum_{k\le m}J_k^{-\tau} +C_{\mathrm{bias}}^2\bar\lambda^2\sum_{k\le m}r_kJ_k^{-\tau}
\le c\,\frac{\alpha\beta\bar\lambda^2}{\kappa^4}
\label{eq:beta_suff_updated}
\end{equation}
for a sufficiently small constant $c>0$, the output of Algorithm~\ref{Alg:BetaInitialization} with $b=\bar\lambda^{1/(m+1)}$ satisfies the initialization requirements of Theorem~\ref{Thm1:LocalConvergence} with probability at least $1-\exp(-\prod_{k\le m}J_k)$.
\end{corollary}

\Needspace{8\baselineskip}
\begin{theorem}[Single Beta Estimation Error]
\label{thm:beta_final}
Suppose the conditions of Corollary~\ref{Coro:beta_init} hold, including~\eqref{eq:beta_suff_updated}, where the constant $c$ may now depend on $\phi$. Then the statement of Theorem~\ref{thm:bernoulli_final} remains valid for Algorithm~\ref{alg:SievePGD1dim} started from the output of Algorithm~\ref{Alg:BetaInitialization}, with the bound
\begin{align*}
\|\mathcal X^{(T)}-\mathcal X^*\|_\F^2
\le C\Bigg\{\left(1+\frac1\phi\right)\prod_{k\le m}r_k+\frac1\phi\sum_{k\le m}J_kr_k+C_{\mathrm{bias}}^2\bar\lambda^2\sum_{k\le m}r_kJ_k^{-\tau}\Bigg\},
\end{align*}
where $C>0$ is a constant.
\end{theorem}

The interpretation is again the same, with the precision $\phi$ in the role of the intensity $I$. In the balanced case with fixed $\phi$, the bound is of order $1+n^\varsigma/\phi+n^{m-\tau\varsigma}=o(n^m)$.

\FloatBarrier
\Needspace{16\baselineskip}
\section{Joint Hypernetwork Initializations}
\label{Ssec2:JHI}
This appendix presents the joint initialization algorithms of Section~\ref{S4:Initialization} of the main paper, namely JointHOSVD (Algorithm~\ref{Alg:JointHOSVD}) and the joint initializers for Bernoulli, Poisson, and Beta hypernetworks (Algorithms~\ref{Alg:JointInitBinary}--\ref{Alg:JointInitBeta}). Their error bounds are given in Theorems~\ref{Thm:JointInitBinary}, \ref{Thm:JointInitPoisson} and~\ref{Thm:JointInitBeta} of the main paper. The outputs of Algorithms~\ref{Alg:JointInitBinary}--\ref{Alg:JointInitBeta} are the initial values of Algorithm~\ref{Alg:JointPGD} of the main paper.

\begin{algorithm}[H]
\caption{Joint Higher-order Singular Value Decomposition (JointHOSVD)}
\label{Alg:JointHOSVD}
\begin{algorithmic}[1]
\Require $\mathcal{Y}^{(m_1)} \in \mathbb{R}^{n^{m_1}}$, $\mathcal{Y}^{(m_2)} \in \mathbb{R}^{n^{m_2}}$, $(r_1, \ldots, r_{m_2})$
\For{$k = 1, \ldots, m_1$}
    \State $\mathbf{M}_k^{\mathrm{joint}} = \left[\mathcal{M}_k(\mathcal{Y}^{(m_1)}),\; \mathcal{M}_k(\mathcal{Y}^{(m_2)})\right]$
    \State $\mathbf{A}_k = \mathrm{SVD}_{r_k}\!\left(\mathbf{M}_k^{\mathrm{joint}}\right)$
\EndFor
\For{$k = m_1 + 1, \ldots, m_2$}
    \State $\mathbf{A}_k = \mathrm{SVD}_{r_k}\!\left(\mathcal{M}_k(\mathcal{Y}^{(m_2)})\right)$
\EndFor
\For{$m \in \{m_1, m_2\}$}
    \State $\mathcal{S}^{(m)} = \tucker{\mathcal{Y}^{(m)};\, \mathbf{A}_1^\top, \ldots, \mathbf{A}_m^\top}$
\EndFor
\State \textbf{return} $\{(\mathcal{S}^{(m)}, \mathbf{A}_1, \ldots, \mathbf{A}_m)\}_{m \in \{m_1, m_2\}}$
\end{algorithmic}
\end{algorithm}

The coupling enters the initialization through JointHOSVD. For each shared mode $k\le m_1$, it extracts the leading left singular vectors from the concatenated unfoldings of the two input tensors, so that the shared loadings are initialized from both hypernetworks. The remaining modes use the higher-order hypernetwork alone, and the core tensors are obtained by projection onto the estimated loading spaces. Here $\mathrm{SVD}_{r_k}(\mathbf M)$ denotes the matrix of the $r_k$ leading left singular vectors of $\mathbf M$. When $\mathbf M$ has fewer than $r_k$ nonzero singular values, the remaining vectors are chosen in the column space of $\mathbf P_k$, which is possible since $r_k\le J_k$. Since JointHOSVD is applied to tensors in the sieve space, the rescaled initial value then satisfies~\eqref{eq:BalancedInit} for every realization of the data.

\begin{algorithm}[H]
\caption{Joint Initialization for Bernoulli Hypernetworks}
\label{Alg:JointInitBinary}
\begin{algorithmic}[1]
\Require  $\mathcal{Y}^{(m)} \in \{0,1\}^{n^m}$ for $m \in \{m_1, m_2\}$, $\{\mathbf{P}_k\}_{k=1}^{m_2}$, $(r_1, \ldots, r_{m_2})$ with $r_k\le J_k$, $b$, $U$.
\For{$m \in \{m_1, m_2\}$}
    \State Construct the pseudo-observation tensor with entries:
    $\tilde{\mathcal X}^{(m)}_\omega = \log\!\left(\frac{\mathcal{Y}^{(m)}_\omega + 0.5}{1.5 - \mathcal{Y}^{(m)}_\omega}\right)$ for all $\omega\in[n]^m$.
    \State Project onto the sieve space:
    $\tilde{\mathcal{X}}^{(m)}_{\mathrm{proj}} = \tilde{\mathcal{X}}^{(m)} \times_1 \mathbf{P}_1 \cdots \times_m \mathbf{P}_m$
    \State  Compute $\check{\mathcal X}^{(m)}_{\mathrm{proj}} = f_U\!\left( \tilde{\mathcal X}^{(m)}_{\mathrm{proj}} \right) \times_1\mathbf P_1\cdots\times_m\mathbf P_m$, where $f_U(u) = \log\left(\frac{\log(3) + \bar{u}}{\log(3) - \bar{u}}\right)$ and
    $\bar{u} = \max\{-\log(3)\tanh(U/2),\min\{u,\log(3)\tanh(U/2)\}\}$.
\EndFor
\State Perform JointHOSVD (Algorithm~\ref{Alg:JointHOSVD}):
$$\{(\tilde{\mathcal{S}}^{(m)}, \tilde{\mathbf{A}}_1, \ldots, \tilde{\mathbf{A}}_m)\}_{m \in \{m_1, m_2\}} = \operatorname{JointHOSVD}\!\left(\check{\mathcal{X}}^{(m_1)}_{\mathrm{proj}},\, \check{\mathcal{X}}^{(m_2)}_{\mathrm{proj}},\, (r_1, \ldots, r_{m_2})\right).$$
\For{$m \in \{m_1, m_2\}$}
    \State Align factors: $\mathbf{A}_k^{(0)} = b\,\tilde{\mathbf{A}}_k$ for $k \in [m]$; $\mathcal{S}^{(m,0)} = \tilde{\mathcal{S}}^{(m)} / b^m$
\EndFor
\State \textbf{return} $\{\mathcal{X}^{(m,0)} = \tucker{\mathcal{S}^{(m,0)};\, \mathbf{A}_1^{(0)}, \ldots, \mathbf{A}_m^{(0)}}\}_{m \in \{m_1, m_2\}}$, along with components $(\{\mathcal{S}^{(m,0)}\}_{m \in \{m_1, m_2\}}, \{\mathbf{A}_k^{(0)}\}_{k=1}^{m_2})$.
\end{algorithmic}
\end{algorithm}
In Algorithm~\ref{Alg:JointInitBinary}, the pseudo-observation equals $\log 3$ if $\mathcal Y^{(m)}_\omega=1$ and $-\log 3$ otherwise, so that $h_m=h_{\mathrm B}$ with $h_{\mathrm B}(x)=\log(3)\tanh(x/2)$.

\begin{algorithm}[H]
\caption{Joint Initialization for Poisson Hypernetworks}
\label{Alg:JointInitPoisson}
\begin{algorithmic}[1]
\Require  $\mathcal{Y}^{(m)} \in \mathbb{N}^{n^m}$ for $m \in \{m_1, m_2\}$, $\{\mathbf{P}_k\}_{k=1}^{m_2}$, $(r_1, \ldots, r_{m_2})$ with $r_k\le J_k$, $b$, $U$, $I$.
\For{$m \in \{m_1, m_2\}$}
    \State Construct bounded pseudo-observations: $\tilde{\mathcal X}^{(m)}_\omega=1-\exp(-\mathcal{Y}^{(m)}_\omega/I)$ for all $\omega\in[n]^m$.
    \State Project: $\tilde{\mathcal{X}}^{(m)}_{\mathrm{proj}} = \tilde{\mathcal{X}}^{(m)} \times_1 \mathbf{P}_1 \cdots \times_m \mathbf{P}_m$
    \State Compute $\check{\mathcal X}^{(m)}_{\mathrm{proj}} = h_{\mathrm P,I}^{-1}(\bar{\mathcal X}^{(m)}_{\mathrm{proj}})\times_1\mathbf P_1\cdots\times_m\mathbf P_m$, where $\bar{\mathcal X}^{(m)}_{\mathrm{proj},\omega}=\max\{h_{\mathrm P,I}(-U), \min\{\tilde{\mathcal X}^{(m)}_{\mathrm{proj},\omega},h_{\mathrm P,I}(U)\}\}$,
    $h_{\mathrm P,I}^{-1}(u)=\log\!\left\{\frac{-\log(1-u)}{c_I}\right\}$.
\EndFor
\State Perform JointHOSVD (Algorithm~\ref{Alg:JointHOSVD}):
$$\{(\tilde{\mathcal{S}}^{(m)}, \tilde{\mathbf{A}}_1, \ldots, \tilde{\mathbf{A}}_m)\}_{m \in \{m_1, m_2\}} = \operatorname{JointHOSVD}\!\left(\check{\mathcal{X}}^{(m_1)}_{\mathrm{proj}},\, \check{\mathcal{X}}^{(m_2)}_{\mathrm{proj}},\, (r_1, \ldots, r_{m_2})\right).$$
\For{$m \in \{m_1, m_2\}$}
    \State Align factors: $\mathbf{A}_k^{(0)} = b\,\tilde{\mathbf{A}}_k$ for $k \in [m]$; $\mathcal{S}^{(m,0)} = \tilde{\mathcal{S}}^{(m)} / b^m$
\EndFor
\State \textbf{return} $\{\mathcal{X}^{(m,0)} = \tucker{\mathcal{S}^{(m,0)};\, \mathbf{A}_1^{(0)}, \ldots, \mathbf{A}_m^{(0)}}\}_{m \in \{m_1, m_2\}}$, along with components $(\{\mathcal{S}^{(m,0)}\}_{m \in \{m_1, m_2\}}, \{\mathbf{A}_k^{(0)}\}_{k=1}^{m_2})$.
\end{algorithmic}
\end{algorithm}
For joint initialization, Algorithm~\ref{Alg:JointInitPoisson} uses the bounded transform $1-e^{-\mathcal{Y}^{(m)}_\omega/I}$, whose conditional mean is $h_{\mathrm P,I}(x)=1-\exp(-c_Ie^x)$, where $c_I=I(1-e^{-1/I})$. Thus $h_m=h_{\mathrm P,I}$.

\begin{algorithm}[H]
\caption{Joint Initialization for Beta Hypernetworks}
\label{Alg:JointInitBeta}
\begin{algorithmic}[1]
\Require $\mathcal{Y}^{(m)}$, $m \in \{m_1, m_2\}$, $\{\mathbf{P}_k\}_{k=1}^{m_2}$, $(r_1, \ldots, r_{m_2})$ with $r_k\le J_k$, $b$, and $U$.
\For{$m \in \{m_1, m_2\}$}
    \State Construct bounded pseudo-observations: $\tilde{\mathcal X}^{(m)}_\omega=\mathcal{Y}^{(m)}_\omega$ for all $\omega\in[n]^m$.
    \State Project: $\tilde{\mathcal{X}}^{(m)}_{\mathrm{proj}} = \tilde{\mathcal{X}}^{(m)} \times_1 \mathbf{P}_1 \cdots \times_m \mathbf{P}_m$
    \State Compute $\check{\mathcal X}^{(m)}_{\mathrm{proj}}=g_U(\tilde{\mathcal X}^{(m)}_{\mathrm{proj}})\times_1\mathbf P_1\cdots\times_m\mathbf P_m$, where $g_U(u)=\log\{\bar u/(1-\bar u)\}$ and $\bar u=\max\{\sigma(-U),\min\{u,\sigma(U)\}\}$.
\EndFor
\State Perform JointHOSVD (Algorithm~\ref{Alg:JointHOSVD}):
$$\{(\tilde{\mathcal{S}}^{(m)}, \tilde{\mathbf{A}}_1, \ldots, \tilde{\mathbf{A}}_m)\}_{m \in \{m_1, m_2\}} = \operatorname{JointHOSVD}\!\left(\check{\mathcal{X}}^{(m_1)}_{\mathrm{proj}},\, \check{\mathcal{X}}^{(m_2)}_{\mathrm{proj}},\, (r_1, \ldots, r_{m_2})\right).$$
\For{$m \in \{m_1, m_2\}$}
    \State Align factors: $\mathbf{A}_k^{(0)} = b\,\tilde{\mathbf{A}}_k$ for $k \in [m]$; $\mathcal{S}^{(m,0)} = \tilde{\mathcal{S}}^{(m)} / b^m$
\EndFor
\State \textbf{return} $\{\mathcal{X}^{(m,0)} = \tucker{\mathcal{S}^{(m,0)};\, \mathbf{A}_1^{(0)}, \ldots, \mathbf{A}_m^{(0)}}\}_{m \in \{m_1, m_2\}}$, along with components $(\{\mathcal{S}^{(m,0)}\}_{m \in \{m_1, m_2\}}, \{\mathbf{A}_k^{(0)}\}_{k=1}^{m_2})$.
\end{algorithmic}
\end{algorithm}

Algorithm~\ref{Alg:JointInitBeta} projects the raw observations and applies a clipped logit calibration before JointHOSVD, so that $h_m=\sigma$.

\FloatBarrier
\section{Simulation Details}
\label{app:simulation}
\subsection{Data-Generating Process and Simulation Settings}

We generate $p=50$ nodal attributes independently from $\mathrm{Uniform}(0,1)$ and take Tucker ranks $r_k=5$.\label{subsec:sim_settings} The loading functions are
\begin{equation*}
g_{k,r}(\bm z_{i\cdot})=\sqrt2\left\{\cos\omega_{k,r}\cos(\pi z_{ir})+\sin\omega_{k,r}\cos(2\pi z_{ir})+\delta s_{k,r}\cos(3\pi z_{ir})\right\},
\end{equation*}
where $\omega_{k,r}\sim\mathrm{Uniform}(0,2\pi)$, $s_{k,r}$ takes the values $\pm1$ with equal probabilities, independently, and $\delta=0.01$. The sieve consists of a constant and the first two cosine harmonics of the first five attributes, so that $J_k=11$, and the third harmonic generates the approximation residual $\bm O_k$. The core tensors have independent standard normal entries. The latent tensors are assembled by~\eqref{eq:FullModelSetting}, with signal magnitudes that are kept fixed as $n$ varies. In the joint designs, the two hypernetworks share the first two loading matrices. We use $I=3$ for the Poisson and $\phi=10$ for the Beta hypernetworks. The signal magnitudes and the means and standard deviations underlying all boxplots are reported in Appendix~\ref{sec:simulation-boxplot-summaries}.

The estimators are those of Section~\ref{S5:Simulation} of the main paper, with the following implementation. The element-wise estimates for Bernoulli and Poisson responses are $\log\{(y+0.5)/(1.5-y)\}$ and $\log\{(y+0.5)/3\}$, respectively, and that for Beta responses is the logit of the response. The GLM fits all $11^m$ coefficients of the tensor-product sieve. HLW fits the same sieve model with the Tucker ranks of SORHA by the alternating generalized linear model updates of \citet{hu2022generalized}. Element-wise, GLM, HLW and Single SORHA fit each order separately, whereas Joint PGD and Joint SORHA share the first two loading matrices across orders. Two-step first fits SORHA at order three. With orthonormal bases $\mathbf Q_1$ and $\mathbf Q_2$ of the estimated loading spaces held fixed, it then fits $\mathcal Y^{(2)}$ by a GLM with design $\mathbf Q_2\otimes\mathbf Q_1$ and $25$ core coefficients.

\subsection{Experiments for a Single Hypernetwork}
\label{app:sim-single}
Experiments~S1 and~S2 are the counterparts of Experiments~1 and~2 of the main paper for a single third-order hypernetwork. They concern the accuracy for $n\in\{50,75,100\}$ and the convergence at $n=100$, respectively.

\begin{figure}[tp]
    \centering
    \simlegend{\simkey{A093A6}{Element-wise}\quad
        \simkey{CD9B9B}{PGD}\quad
        \simkey{DCAF5D}{GLM}\quad
        \simkey{538AB4}{HLW}\quad
        \simkey{6B8E6B}{SORHA}}
    \begin{minipage}{0.32\textwidth}
        \centering
        \includegraphics[width=\linewidth]{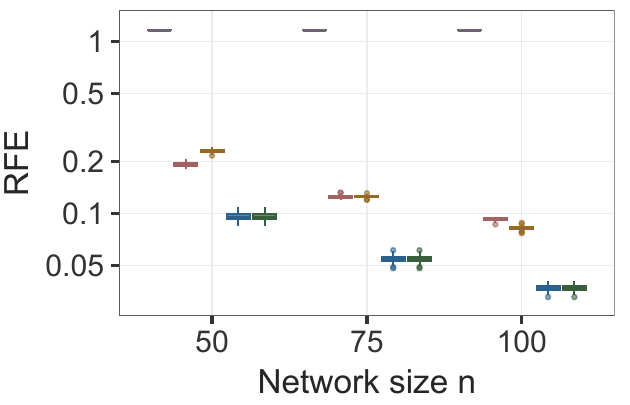}
        \subcaption{Bernoulli hypernetwork}
    \end{minipage}
    \hfill
    \begin{minipage}{0.32\textwidth}
        \centering
        \includegraphics[width=\linewidth]{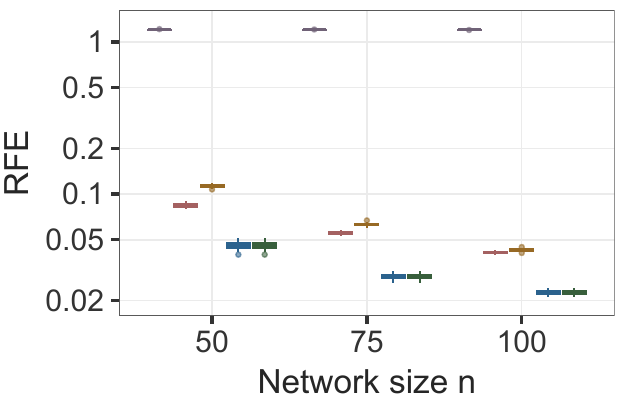}
        \subcaption{Poisson hypernetwork}
    \end{minipage}
    \hfill
    \begin{minipage}{0.32\textwidth}
        \centering
        \includegraphics[width=\linewidth]{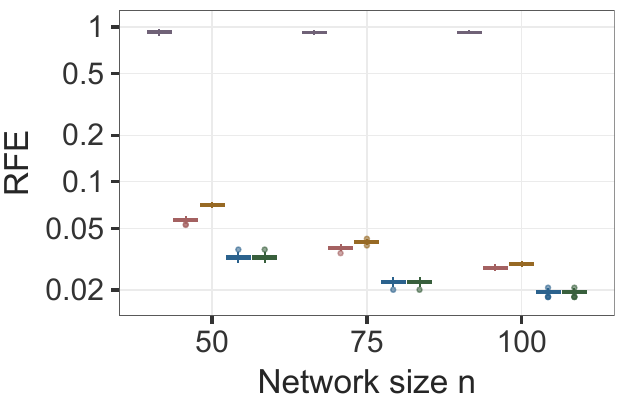}
        \subcaption{Beta hypernetwork}
    \end{minipage}
    \caption{Experiment~S1: Relative Frobenius errors for a single third-order hypernetwork.}
    \label{fig:exp1}
\end{figure}

\begin{figure}[hbp]
    \centering
    \simlegend{\simline{B96E6E}{PGD}\quad
        \simline{487749}{SORHA}}
    \begin{minipage}{0.32\textwidth}
        \centering
        \includegraphics[width=\linewidth]{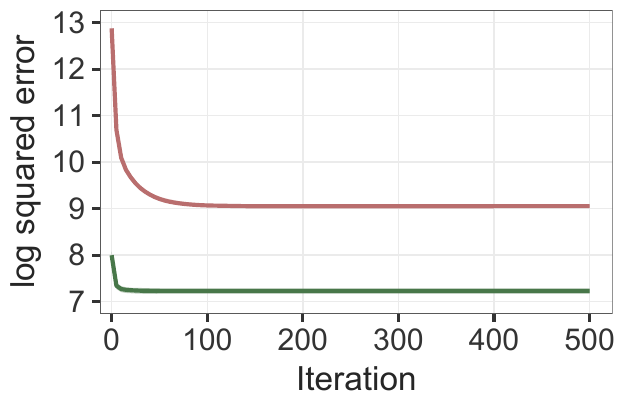}
        \subcaption{Bernoulli hypernetwork}
    \end{minipage}
    \hfill
    \begin{minipage}{0.32\textwidth}
        \centering
        \includegraphics[width=\linewidth]{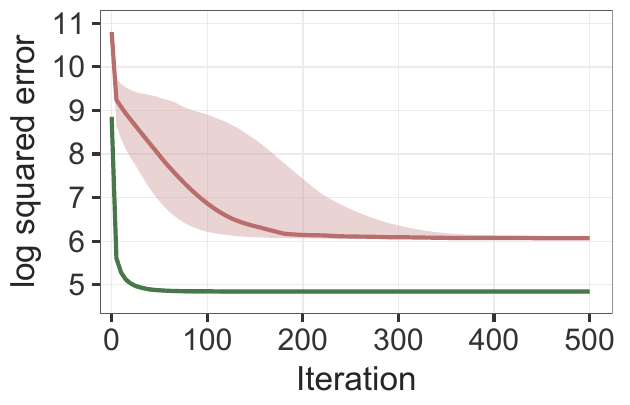}
        \subcaption{Poisson hypernetwork}
    \end{minipage}
    \hfill
    \begin{minipage}{0.32\textwidth}
        \centering
        \includegraphics[width=\linewidth]{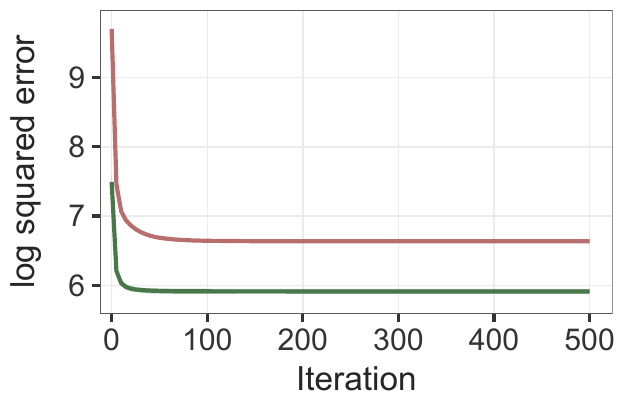}
        \subcaption{Beta hypernetwork}
    \end{minipage}
    \caption{Experiment~S2: Single hypernetwork convergence with $n=100$ via PGD and SORHA. Lines and bands show medians and interquartile ranges of the squared error on the natural logarithmic scale over the first 500 iterations.}
    \label{fig:exp2}
\end{figure}

For Experiment~S1, Figure~\ref{fig:exp1} plots the relative Frobenius errors (RFEs) for a single third-order hypernetwork. The estimators are the single hypernetwork versions of those of Section~\ref{S5:Simulation} of the main paper, and Table~\ref{tab:boxplot-exp1} gives the means and standard deviations. The element-wise estimator has an error near one for all $n$. PGD reduces the error substantially by using the low-rank structure, and SORHA further reduces the average error by 31\%--60\% relative to PGD, with its error decreasing as $n$ increases. The sieve GLM, which uses the attributes without the low-rank structure, has errors comparable to those of PGD, and SORHA reduces its average error by 34\%--59\%. HLW fits the same model as SORHA by the algorithm of \citet{hu2022generalized}, and the two have nearly identical errors. The gain due to the attributes agrees with Theorem~\ref{Thm1:LocalConvergence}, since the attributes reduce the dimension of the mode-$k$ loading from $nr_k$ to $J_kr_k$.

For Experiment~S2, Figure~\ref{fig:exp2} displays the error trajectories of PGD and SORHA for a single third-order hypernetwork with $n=100$. The error of SORHA decreases rapidly in the first iterations and then stabilizes at a level below that of PGD. This agrees with Theorem~\ref{Thm1:LocalConvergence}, in which the effect of the initial value decays geometrically.

\subsection{Numerical Summaries of Simulation Boxplots}
\label{sec:simulation-boxplot-summaries}

Tables~\ref{tab:boxplot-exp1}--\ref{tab:boxplot-exp5-loading} report the mean and sample standard deviation for every boxplot in Figure~\ref{fig:exp1} and in Figures~\ref{fig:exp3} and~\ref{fig:exp5} of the main paper. Each entry gives the mean and, in parentheses, the sample standard deviation over the same 100 replications as the corresponding boxplot.

In Experiment~S1, the error is $\|\widehat{\mathcal X}-\mathcal X^*\|_\F/\|\mathcal X^*\|_\F$. In Experiment~1, the two order-specific relative errors are added within each replication before computing the mean and standard deviation. Experiment~3 reports this relative error for the second-order tensor and the shared-loading-space error $\sum_{k=1}^2\|\widehat{\bm\Pi}_k-\bm\Pi_k^*\|_\F^2$ separately. The methods and settings are those of Section~\ref{S5:Simulation} of the main paper and of Appendix~\ref{subsec:sim_settings}. In Experiment~3, HLW and Single SORHA use only the second-order hypernetwork, Two-step estimates both loading spaces from the third-order hypernetwork alone, and Joint PGD and Joint SORHA use both orders. Joint SORHA has the smallest mean error in all nine settings of Experiments~1 and~3, for all three measures.
The latent-tensor standard deviations in Experiments~S1--S2 and~1--2 are $1$, $0.5$, and $1$ for Bernoulli, Poisson, and Beta hypernetworks, respectively. In Experiment~3, the corresponding second-order standard deviations are $0.3$, $0.15$, and $0.25$, and the third-order standard deviations are $2.5$, $0.5$, and $1.5$. For the Beta simulations, both shape parameters are bounded below by $10^{-3}$ when generating observations; the element-wise estimator clips responses to $[10^{-6},1-10^{-6}]$ before applying the logit.

\begin{table}[H]
\centering
\footnotesize
\renewcommand{\arraystretch}{1.06}\setlength{\tabcolsep}{3pt}
\caption{Experiment~S1. Third-order RFEs for Figure~\ref{fig:exp1}.}
\label{tab:boxplot-exp1}
\begin{tabular*}{\linewidth}{@{\extracolsep{\fill}}llrrr@{}}
\toprule
Distribution & Estimator & $n=50$ & $n=75$ & $n=100$ \\
\midrule
Bernoulli & Element-wise & 1.1619 (0.0055) & 1.1612 (0.0040) & 1.1615 (0.0038) \\
 & PGD & 0.1936 (0.0058) & 0.1252 (0.0026) & 0.0924 (0.0017) \\
 & GLM & 0.2308 (0.0053) & 0.1255 (0.0021) & 0.0824 (0.0018) \\
 & HLW & 0.0960 (0.0050) & 0.0544 (0.0025) & 0.0372 (0.0015) \\
 & SORHA & 0.0960 (0.0050) & 0.0544 (0.0025) & 0.0372 (0.0015) \\
\addlinespace[3pt]
Poisson & Element-wise & 1.2045 (0.0032) & 1.2046 (0.0016) & 1.2047 (0.0013) \\
 & PGD & 0.0844 (0.0024) & 0.0555 (0.0011) & 0.0413 (0.0008) \\
 & GLM & 0.1132 (0.0022) & 0.0631 (0.0011) & 0.0428 (0.0007) \\
 & HLW & 0.0460 (0.0021) & 0.0286 (0.0011) & 0.0224 (0.0006) \\
 & SORHA & 0.0460 (0.0021) & 0.0286 (0.0011) & 0.0225 (0.0006) \\
\addlinespace[3pt]
Beta & Element-wise & 0.9233 (0.0192) & 0.9193 (0.0147) & 0.9216 (0.0132) \\
 & PGD & 0.0564 (0.0014) & 0.0373 (0.0008) & 0.0278 (0.0006) \\
 & GLM & 0.0709 (0.0014) & 0.0408 (0.0008) & 0.0294 (0.0005) \\
 & HLW & 0.0325 (0.0013) & 0.0225 (0.0007) & 0.0193 (0.0005) \\
 & SORHA & 0.0325 (0.0013) & 0.0225 (0.0007) & 0.0193 (0.0005) \\
\bottomrule
\end{tabular*}
\end{table}

\begin{table}[H]
\centering
\footnotesize
\renewcommand{\arraystretch}{1.06}\setlength{\tabcolsep}{3pt}
\caption{Experiment~1. Sums of second- and third-order RFEs for Figure~\ref{fig:exp3} of the main paper.}
\label{tab:boxplot-exp3}
\begin{tabular*}{\linewidth}{@{\extracolsep{\fill}}llrrr@{}}
\toprule
Distribution & Estimator & $n=50$ & $n=75$ & $n=100$ \\
\midrule
Bernoulli & Element-wise & 7.8158 (0.5611) & 9.2741 (0.7282) & 10.6815 (0.8183) \\
 & Joint PGD & 2.7751 (0.7020) & 1.6633 (0.2487) & 1.2843 (0.1441) \\
 & GLM & 1.8107 (0.1133) & 1.1843 (0.0809) & 0.8940 (0.0600) \\
 & HLW & 1.0806 (0.0866) & 0.6688 (0.0454) & 0.4943 (0.0333) \\
 & Single SORHA & 1.0807 (0.0866) & 0.6690 (0.0455) & 0.4945 (0.0333) \\
 & Two-step & 1.0278 (0.1556) & 0.6197 (0.0680) & 0.4660 (0.0530) \\
 & Joint SORHA & 0.8775 (0.0797) & 0.5469 (0.0432) & 0.4096 (0.0330) \\
\addlinespace[3pt]
Poisson & Element-wise & 8.6025 (0.6305) & 10.2179 (0.8113) & 11.7804 (0.9114) \\
 & Joint PGD & 0.9230 (0.0855) & 0.6948 (0.0550) & 0.5935 (0.0481) \\
 & GLM & 1.0103 (0.0668) & 0.6685 (0.0486) & 0.5076 (0.0332) \\
 & HLW & 0.5541 (0.0396) & 0.3568 (0.0251) & 0.2714 (0.0185) \\
 & Single SORHA & 0.5540 (0.0397) & 0.3565 (0.0252) & 0.2714 (0.0186) \\
 & Two-step & 0.5272 (0.0561) & 0.3401 (0.0340) & 0.2613 (0.0272) \\
 & Joint SORHA & 0.4585 (0.0397) & 0.2979 (0.0247) & 0.2285 (0.0183) \\
\addlinespace[3pt]
Beta & Element-wise & 4.9422 (0.3334) & 5.8270 (0.4342) & 6.6689 (0.4882) \\
 & Joint PGD & 0.4912 (0.0376) & 0.3804 (0.0274) & 0.3255 (0.0227) \\
 & GLM & 0.6057 (0.0398) & 0.4012 (0.0264) & 0.3039 (0.0196) \\
 & HLW & 0.3541 (0.0249) & 0.2320 (0.0161) & 0.1760 (0.0121) \\
 & Single SORHA & 0.3541 (0.0251) & 0.2320 (0.0162) & 0.1761 (0.0123) \\
 & Two-step & 0.3048 (0.0295) & 0.1999 (0.0193) & 0.1537 (0.0140) \\
 & Joint SORHA & 0.2889 (0.0262) & 0.1907 (0.0156) & 0.1446 (0.0123) \\
\bottomrule
\end{tabular*}
\end{table}

\begin{table}[H]
\centering
\footnotesize
\renewcommand{\arraystretch}{1.18}\setlength{\tabcolsep}{3pt}
\caption{Experiment~3. Second-order RFEs for Figure~\ref{fig:exp5}(a)--(c) of the main paper.}
\label{tab:boxplot-exp5-tensor}
\begin{tabular*}{\linewidth}{@{\extracolsep{\fill}}llrrr@{}}
\toprule
Distribution & Estimator & $n=50$ & $n=75$ & $n=100$ \\
\midrule
Bernoulli & Joint PGD & 0.6888 (0.1288) & 0.4543 (0.0624) & 0.3711 (0.0389) \\
 & HLW & 0.4921 (0.0394) & 0.3125 (0.0257) & 0.2296 (0.0187) \\
 & Single SORHA & 0.4922 (0.0394) & 0.3126 (0.0258) & 0.2297 (0.0187) \\
 & Two-step & 0.3258 (0.0432) & 0.2131 (0.0300) & 0.1566 (0.0192) \\
 & Joint SORHA & 0.3011 (0.0341) & 0.1961 (0.0254) & 0.1437 (0.0193) \\
\addlinespace[2pt]
Poisson & Joint PGD & 0.2764 (0.0296) & 0.2113 (0.0208) & 0.1790 (0.0157) \\
 & HLW & 0.2527 (0.0223) & 0.1635 (0.0139) & 0.1210 (0.0104) \\
 & Single SORHA & 0.2527 (0.0225) & 0.1637 (0.0139) & 0.1206 (0.0105) \\
 & Two-step & 0.1781 (0.0260) & 0.1162 (0.0158) & 0.0883 (0.0110) \\
 & Joint SORHA & 0.1561 (0.0195) & 0.1041 (0.0128) & 0.0779 (0.0091) \\
\addlinespace[2pt]
Beta & Joint PGD & 0.1770 (0.0189) & 0.1334 (0.0127) & 0.1110 (0.0089) \\
 & HLW & 0.1953 (0.0204) & 0.1285 (0.0119) & 0.0961 (0.0105) \\
 & Single SORHA & 0.1953 (0.0205) & 0.1287 (0.0118) & 0.0961 (0.0105) \\
 & Two-step & 0.1249 (0.0189) & 0.0861 (0.0112) & 0.0639 (0.0083) \\
 & Joint SORHA & 0.1223 (0.0183) & 0.0839 (0.0109) & 0.0626 (0.0086) \\
\bottomrule
\end{tabular*}
\end{table}

\begin{table}[H]
\centering
\footnotesize
\renewcommand{\arraystretch}{1.18}\setlength{\tabcolsep}{3pt}
\caption{Experiment~3. Shared loading-space errors for Figure~\ref{fig:exp5}(d)--(f) of the main paper.}
\label{tab:boxplot-exp5-loading}
\begin{tabular*}{\linewidth}{@{\extracolsep{\fill}}llrrr@{}}
\toprule
Distribution & Estimator & $n=50$ & $n=75$ & $n=100$ \\
\midrule
Bernoulli & Joint PGD & 4.28610 (1.73259) & 1.96049 (0.48937) & 1.42558 (0.27083) \\
 & HLW & 5.16072 (1.04635) & 3.76672 (1.24206) & 3.27536 (1.35688) \\
 & Single SORHA & 5.16299 (1.04570) & 3.77375 (1.24009) & 3.29256 (1.36022) \\
 & Two-step & 0.60232 (0.28144) & 0.21817 (0.08187) & 0.11434 (0.03176) \\
 & Joint SORHA & 0.43917 (0.17318) & 0.16318 (0.04799) & 0.08847 (0.02399) \\
\addlinespace[2pt]
Poisson & Joint PGD & 0.90207 (0.22529) & 0.54089 (0.10210) & 0.41135 (0.07003) \\
 & HLW & 3.56149 (1.26797) & 2.30534 (1.32104) & 2.04537 (1.33370) \\
 & Single SORHA & 3.57253 (1.27573) & 2.33395 (1.28559) & 2.07524 (1.33916) \\
 & Two-step & 0.17946 (0.06995) & 0.07062 (0.02692) & 0.04036 (0.01308) \\
 & Joint SORHA & 0.12934 (0.04535) & 0.05171 (0.01478) & 0.02927 (0.00829) \\
\addlinespace[2pt]
Beta & Joint PGD & 0.27478 (0.06547) & 0.16254 (0.03494) & 0.12400 (0.02161) \\
 & HLW & 2.76730 (1.44631) & 1.72259 (1.29601) & 1.58035 (1.38365) \\
 & Single SORHA & 2.76852 (1.44204) & 1.76643 (1.31754) & 1.60022 (1.38984) \\
 & Two-step & 0.04767 (0.01668) & 0.02046 (0.00710) & 0.01214 (0.00380) \\
 & Joint SORHA & 0.04540 (0.01483) & 0.01857 (0.00520) & 0.01149 (0.00294) \\
\bottomrule
\end{tabular*}
\end{table}

\FloatBarrier
\section{Data and Implementation for the NHL Application}
\label{app:nhl}

\subsection{Data Sources and Scoring Hypernetworks}
\label{app:nhl-data}

The three SportsDataverse datasets come from the NHL's public API. Saiem Gilani publishes the season files through SportsDataverse at \url{https://github.com/sportsdataverse/sportsdataverse-data/releases}. We used the RDS files available in December 2026. Ben Howell and Saiem Gilani document the data in their R package \texttt{fastRhockey} at \mbox{\url{https://fastrhockey.sportsdataverse.org/}}.

The scoring summaries (\texttt{nhl\_scoring}) give the scorer and the
ordered list of assisting players for each goal. Each box score file
contains one record per player per game. We obtained game dates,
skater positions and time on ice from \texttt{nhl\_skater\_boxscores}
and verified goaltender participation using \texttt{nhl\_goalie\_boxscores}. We matched the scoring and box score records by game, team and player
and retained regular-season goals scored in regulation or overtime.
The main sample contains 15,987 goals, 94,456 skater records and
10,495 goaltender records. For each team-season, we fixed the node
set $\mathcal V$ at the end of game~41 and included an assisted goal
only if all credited players belonged to $\mathcal V$.

For $n=|\mathcal V|$, the second- and third-order arrays have dimensions
$n\times n$ and $n\times n\times n$, respectively. The scorer and the assisting players
must be distinct. The eligible index sets are therefore
\[
 \Omega_m^{\mathrm{NHL}}
 =\{(i_1,\ldots,i_m)\in\mathcal V^m:
       i_a\ne i_b\ \text{for all }1\le a<b\le m\}, \qquad m=2,3.
\]
For pairs, $\Omega_2^{\mathrm{NHL}}=\Omega_2$. For triples, the
distinctness requirement gives $\Omega_3^{\mathrm{NHL}}\subsetneq\Omega_3$.
Each team-season thus contributes $n(n-1)$ eligible pairs and
$n(n-1)(n-2)$ eligible triples to Table~\ref{tab:nhl-sources}. We used the same observation sets in the empirical densities, likelihoods,
gradient updates and evaluation. In particular, an entry with $i=j\ne k$
contributes no residual. Among the 5,493 distinct first-half triples in
the main sample, projecting onto the scorer and primary assister gives
4,223 distinct ordered pairs.

\begin{table}[H]
\centering
\caption{Regular-season games, skaters and eligible scoring combinations.}
\label{tab:nhl-sources}
\small\renewcommand{\arraystretch}{1.12}
\setlength{\tabcolsep}{3pt}
\begin{tabular*}{\linewidth}{@{\extracolsep{\fill}}lrrr@{}}
\toprule
& Main sample & Tuning sample & Earlier seasons\\
\midrule
Seasons & 2 & 3 & 7\\
Teams per season & 32 & 32 & 30--31\\
Regular-season games & 2,624 & 3,936 & 8,692\\
Team-seasons & 64 & 96 & 212\\
Distinct skaters & 971 & 1,142 & 1,645\\
Skater--team--season records & 1,680 & 2,631 & 5,676\\
Roster size, median (range) & 26 (21--34) & 27 (20--35) & 27 (22--33)\\
\midrule
Eligible ordered pairs & 42,870 & 70,318 & 147,556\\
Eligible ordered triples & 1,063,446 & 1,832,658 & 3,722,856\\
Pairs observed in games 1--41 & 1,265 & 1,907 & 3,746\\
Triples observed in games 1--41 & 5,493 & 8,483 & 16,850\\
Pairs observed in games 42--82 & 1,165 & 1,725 & 3,364\\
Triples observed in games 42--82 & 4,551 & 6,899 & 14,227\\
\bottomrule
\end{tabular*}
\par\smallskip
\begin{minipage}{\linewidth}\footnotesize
The main sample covers 2024--25 and 2025--26. We tuned on 2021--22 through 2023--24. The earlier seasons are 2011--12, 2013--14, 2014--15, 2015--16, 2016--17, 2017--18, and 2018--19. We omitted 2012--13 because of its different schedule of 48 games.
\end{minipage}
\end{table}

\subsection{Nodal Attributes}
\label{app:nhl-opportunities}

We computed position and ice time from the team's first 41 games. Let $G_i$ be skater $i$'s number of appearances with positive ice time, $D_i$ the share of these appearances on defense and $M_i$ the total minutes played. Write $I_i=M_i/G_i$ and let $R_i$ be the minutes played in team games 32--41. We take \(J_1=J_2=J_3=5\) with basis $D_i$, $\log(1+M_i/60)$, $I_i$ and $\log(1+R_i/30)$ and an intercept.

We obtained player game logs from MoneyPuck.com at \mbox{\url{https://moneypuck.com/data.htm}}. We matched the two sources by game and skater, then verified the team and date. All 47,230 first-half skater appearances in the main sample matched. We filled 25 missing records among 70,817 tuning appearances and 100 among 156,447 earlier-season appearances using the skater's rate per minute in available first-half games, or the team's rate if none were available.

Let $s_{it}$ count skater $i$'s shot attempts in team game $t$, and let $a_{it}$ count unblocked attempts by teammates while $i$ was on the ice, obtained by subtracting $i$'s own unblocked attempts from the on-ice team total. Both counts are zero when $i$ did not play. We give recent games more weight while retaining the scale of a 41-game total. For $v=s,a$, define
\[
 W_i(v;w)=\frac{41}{41+10w}\left\{\sum_{t=1}^{41}v_{it}
                  +w\sum_{t=32}^{41}v_{it}\right\}.
\]
From the preceding regular season's SportsDataverse box scores,
let $g_i^-,s_i^-,a_i^-,m_i^-$ denote goals, shots on goal, assists
and minutes across all clubs. We set these totals to zero for a
skater without a record. The two opportunity variables are
\begin{align*}
 L_i(w)&=\log\left[1+\frac{W_i(s;w)}{5}
            \left\{\frac{10(g_i^-+3)}{s_i^-+30}\right\}^{1/4}\right],\\
 H_i(w)&=\log\left[1+\frac{W_i(a;w)}{12}
            \left\{\frac{60(a_i^-+5)}{m_i^-+300}\right\}^{1/4}\right].
\end{align*}

For the SORHA fits in Table~\ref{tab:nhl-results} of the main paper, the $i$th row of $\bm Z$ is
$\bm z_{i\cdot}=(D_i,I_i,L_i(4),H_i(4))$. The corresponding rows
of the basis matrices before standardization are
\begin{align*}
 (\bm\Phi_1)_{i\cdot}&=(1,D_i,L_i(4),I_i),\\
 (\bm\Phi_2)_{i\cdot}=(\bm\Phi_3)_{i\cdot}
   &=(1,D_i,H_i(4),\log(1+I_i/10)).
\end{align*}
We center and scale each nonconstant column within the team-season.
The two assist roles use separate loading matrices.

\begin{table}[H]
\centering
\caption{Attributes before standardization for 1,680 skater--team--season records.}
\label{tab:nhl-attributes}
\small\renewcommand{\arraystretch}{1.12}\setlength{\tabcolsep}{3pt}
\begin{tabular*}{\linewidth}{@{\extracolsep{\fill}}llrr@{}}
\toprule
Attribute & Description & Mean & SD\\
\midrule
$D_i$ & Share of games played on defense & 0.348 & 0.476\\
$I_i$ & Minutes per appearance & 15.354 & 4.348\\
$\log(1+I_i/10)$ & Transformed minutes per appearance & 0.915 & 0.175\\
$L_i(4)$ & Individual shooting opportunities & 2.557 & 1.046\\
$H_i(4)$ & Teammates' shooting opportunities & 2.744 & 1.062\\
$\log(1+M_i/60)$ & Transformed total minutes & 1.944 & 0.762\\
$\log(1+R_i/30)$ & Transformed minutes in games 32--41 & 1.341 & 0.753\\
\bottomrule
\end{tabular*}
\end{table}

\Needspace{19\baselineskip}
\subsection{Fitting and Tuning}
\label{app:nhl-tuning}
Each of the 96 tuning team-seasons in Table~\ref{tab:nhl-sources} provided a separate first-half fit and a second-half forecast. We minimized mean log loss over these 96 forecasts with equal weights. Then we kept these settings fixed and refitted each model for each team-season in the two main seasons (2024--25 and 2025--26) and the seven earlier seasons (2011--12 and 2013--14 through 2018--19). The earlier seasons provide a retrospective comparison because they precede the tuning period.

We first compared bases incorporating past production, deployment, shot volume and on-ice opportunities. We then varied recency weights, smoothing, basis dimension, ranks from one to three, initialization, gradient step sizes, balancing penalties and stopping times.
We selected the tuning parameters separately for SORHA (2), SORHA (2) with the binary projection, Joint SORHA and each other method.
We adapt Algorithm~\ref{Alg:JointInitBinary} to the distinct-skater mask. For each fitted network, called a layer below, with observations $Y$ and training density $\delta$, we form $V=\delta+\rho(Y-\delta)$ on eligible entries, with a smoothing weight $\rho\in(0,1]$, and set $V=\delta$ elsewhere. Thus an excluded entry contributes zero centered deviation. For the binary projection layer, $Y$ is $\widetilde Y_{ij}$. We then project $\log(3)(2V-1)$ onto the sieve space and apply the truncated inverse link in Algorithm~\ref{Alg:JointInitBinary}.

Write $\mathbf K_{k,m}$ for the Gram matrix of the rows of the mode-$k$ unfolding of the resulting tensor. For the two-assist network we let the assist roles inform each other's initial directions. The three starting spaces are the leading eigenspaces of
$\mathbf K_{1,2}+\mathbf K_{1,3}$, $\mathbf K_{2,2}+\mathbf K_{2,3}+\mathbf K_{3,3}$ and $\mathbf K_{3,3}+\mathbf K_{2,3}$.
This pooling is confined to initialization. We scale the eigenvectors to length $\sqrt n$, project the tensors onto the initial loading spaces to obtain the cores, and update the two assist loadings separately in Algorithm~\ref{Alg:JointPGD}.

\Needspace{30\baselineskip}
\subsection{Forecast Evaluation and Paired Comparisons}
\label{app:nhl-scores}
For each team-season, let $\Omega=\Omega_2^{\mathrm{NHL}}$,
$y_\omega=\mathcal Y^{(2)}_{\omega,2}$ and
$p_\omega=\widehat p^{(2)}_\omega$. We evaluate the probability forecasts
directly with two losses:
\begin{align*}
 \mathrm{LogLoss}
 &=-\frac{1}{|\Omega|}\sum_{\omega\in\Omega}
 \{y_\omega\log p_\omega+(1-y_\omega)\log(1-p_\omega)\},\\
 \mathrm{Brier}
 &=\frac{1}{|\Omega|}\sum_{\omega\in\Omega}(y_\omega-p_\omega)^2.
\end{align*}
For both losses, lower is better.
Let $\Omega_+=\{\omega\in\Omega:y_\omega=1\}$ and
$\Omega_-=\Omega\setminus\Omega_+$. We evaluate precision at each
distinct score threshold and calculate the AP and ROC-AUC as
\begin{align*}
 \mathrm{AP}
 &=\frac1{|\Omega_+|}\sum_{\omega\in\Omega_+}
 \frac{\sum_{\nu\in\Omega_+}\mathbf 1\{p_\nu\geq p_\omega\}}
      {\sum_{\nu\in\Omega}\mathbf 1\{p_\nu\geq p_\omega\}},\\
 \text{ROC-AUC}
 &=\frac{1}{|\Omega_+|\,|\Omega_-|}
 \sum_{\omega\in\Omega_+}\sum_{\nu\in\Omega_-}
 \left(\mathbf 1\{p_\omega>p_\nu\}
       +\tfrac12\mathbf 1\{p_\omega=p_\nu\}\right).
\end{align*}
For AP and ROC-AUC, higher is better. Table~\ref{tab:nhl-results} of the main paper reports the two losses multiplied by $10^3$ and AP in percent.

Paired $t$ tests on forecast scores are widely used to assess whether one method improves on another \citep{kleiber2011geostatistical, beyeler2026comparing, yuan2025inferring, skripnikov2025leveraging, lam2023learning, demvsar2006statistical}. We follow this practice to test whether the gains in Table~\ref{tab:nhl-results} of the main paper are statistically significant.
Specifically, we compute the gain on the same outcomes for the same roster. We subtract the second method's score from the first for both losses and reverse the subtraction for AP and ROC-AUC, so that a positive gain means that the second method is better. For the main sample, $d_c$ is team $c$'s mean gain across the two seasons, which gives $N=32$ observations. For each metric and comparison, we test the null hypothesis of zero mean gain using
\[
 \bar d=\frac1N\sum_{c=1}^N d_c,\qquad
 \widehat{\mathrm{SE}}(\bar d)=
 \left\{\frac{\sum_{c=1}^N(d_c-\bar d)^2}{N(N-1)}\right\}^{1/2},
 \qquad t_{\rm obs}=\frac{\bar d}{\widehat{\mathrm{SE}}(\bar d)} .
\]
The stars in Table~\ref{tab:nhl-results} of the main paper are based on two-sided $p$-values from a $t_{N-1}$ reference distribution.

\end{document}